\documentclass[leqno,12pt]{article}
\usepackage[margin=1in]{geometry}

\usepackage{dutchcal}

\usepackage{lmodern,microtype,mathtools,enumitem,needspace}

\usepackage{amsthm,amsfonts,amsbsy,amssymb,amsmath,amscd}

\usepackage[all]{xy}
\usepackage{xr-hyper}
\usepackage{tikz-cd}
\usepackage[colorlinks=true,linkcolor=blue,urlcolor=blue,citecolor=blue]{hyperref}

\usepackage[T1]{fontenc}

\usepackage{verbatim}
\usepackage{lscape}

\newcommand{\BA}{{\mathbb {A}}}

\newcommand{\BC}{{\mathbb {C}}}

\newcommand{\BF}{{\mathbb {F}}}

\newcommand{\BP}{{\mathbb {P}}}
\newcommand{\BQ}{{\mathbb {Q}}}
\newcommand{\BR}{{\mathbb {R}}}

\newcommand{\BZ}{{\mathbb {Z}}}

\newcommand{\CA}{{\mathcal {A}}}

\newcommand{\CE}{{\mathcal {E}}}

\newcommand{\CH}{{\mathcal {H}}}

\newcommand{\CM}{{\mathcal {M}}}

\newcommand{\CO}{{\mathcal {O}}}

\newcommand{\CQ}{{\mathcal {Q}}}

\newcommand{\CX}{{\mathcal {X}}}

\newcommand{\RE}{{\mathrm {E}}}
\newcommand{\RF}{{\mathrm {F}}}
\newcommand{\RG}{{\mathrm {G}}}

\newcommand{\RI}{{\mathrm {I}}}
\newcommand{\RJ}{{\mathrm {J}}}

\newcommand{\Alb}{{\mathrm{Alb}}}
\newcommand{\an}{{\mathrm{an}}}

\renewcommand{\div}{{\operatorname{div}}}

\newcommand{\GL}{{\operatorname{GL}}}

\newcommand{\one}{\mathbf1}

\newcommand{\Pic}{\operatorname{Pic}}
\newcommand{\Prob}{\operatorname{Prob}}

\newcommand{\Spec}{{\operatorname{Spec}}}

\newcommand{\vol}{{\operatorname{vol}}}

\newcommand{\wt}{\widetilde}
\newcommand{\wh}{\widehat}

\newcommand{\pair}[1]{\langle {#1} \rangle}

\newcommand{\lra}{\longrightarrow}

\newtheorem{thm}{Theorem}[subsection]
\newtheorem{maintheorem}{Theorem}

\newtheorem{lem}[thm]{Lemma}
\newtheorem{prop}[thm]{Proposition}
\newtheorem {conj}[thm]{Conjecture}
\newtheorem{defn}[thm]{Definition}

\newtheorem{theorem}[thm]{Theorem}
\newtheorem{proposition}[thm]{Proposition}
\newtheorem{lemma}[thm]{Lemma}
\newtheorem{corollary}[thm]{Corollary}
\newtheorem*{introconjecture}{Conjecture~\ref{conj:continuous-polarization}}
\newtheorem*{lemma*}{Lemma}

\theoremstyle{definition}
\newtheorem{definition}[thm]{Definition}
\newtheorem*{definition*}{Definition}
\newtheorem{example}[thm]{Example}
\newtheorem*{example*}{Example}

\theoremstyle{remark}
\newtheorem{remark}[thm]{Remark}

\numberwithin{equation}{subsection}

\begin{document}

\hypersetup{pdftitle={Heights and energies of nef line bundles. I. Arithmetic measures and Monge--Amp\`ere equations},pdfauthor={Shou-Wu Zhang}}
\title{Heights and energies of nef line bundles\\[3pt]
\large I. Arithmetic measures and Monge--Amp\`ere equations}

\author{Shou-Wu Zhang}
\date{December 30, 2026}

\maketitle

\begin{abstract}
We study the height functional of a nef line bundle and the associated
Monge--Amp\`ere equation. We characterize arithmetic measures by heights
of sections and prove that the functional is bounded below at almost
every embedding in an arithmetic family. For ample line bundles we prove that the existence
of a H\"older continuous solution is independent of the polarization.
For a nef and big line bundle
with a continuous semipositive metric, we prove under local hypotheses
that the equation has a solution of finite energy if and only if the
measure has finite Monge--Amp\`ere dual energy, and we characterize these
measures by domination.
\end{abstract}

\begingroup\small
\setlength{\baselineskip}{12pt}
\tableofcontents
\endgroup

\section*{Introduction}
\addcontentsline{toc}{section}{Introduction}

For an arithmetic surface, the Hodge index theorem of Faltings
\cite{Fa84} and Hriljac \cite{Hr85} expresses the self-intersection of a
suitably metrized line bundle of degree zero on the generic fiber in
terms of the N\'eron--Tate height. In our earlier work on semistable
reduction \cite{Zh96}, we used heights to study metrics on a family.
In these three papers we return to the following question. How should
we define the height of a line bundle, and when is it nonnegative
as the metric varies?

In this first paper we vary the metric of a nef line bundle at one
place. The change in height defines a local functional. We study
when this functional is bounded below and when its minimum is attained
by a solution of the Monge--Amp\`ere equation. In Part~II \cite{PartII}
we consider a fibration $f:X\to C$ over a curve and require the
metrics to be nef only relative to $f$. If $\dim X\ge2$ and $L$ is
relatively ample, the height is bounded below as the metric varies
if and only if $L$ is nef. In Part~III \cite{PartIII} we consider a
fibration over a polarized variety $Y$ and test nefness on the inverse
image of a geometric generic complete-intersection curve in $Y$.

\subsection*{The height functional}
Let $X$ be a projective variety of dimension $d$ over a number field
$K$ or the function field $K=k(T)$ of a regular integral projective
curve over a field $k$. Write $g:X\to\Spec K$ for the structure
morphism. A nef curve class
$\bar A$ on $X$ is a continuous linear functional on the integrable
adelic line bundles which is nonnegative on effective bundles
(\hyperref[par:dual-nef-classes]{\S\ref*{ss:nef-bundles-classes}}).
We normalize it by $\bar A\cdot g^*\bar U=\widehat{\deg}\bar U$ for
every adelic line $\bar U$ on $\Spec K$. For an integrable adelic
line bundle $\bar L$ on $X$ put
\[
 I_{\bar A}(\bar L)=L^d(\bar A\cdot\bar L)-\frac{\bar L^{d+1}}{d+1}.
\]
If $L$ is nef with nef metrics at all places, then $I_{\bar A}(\bar L)\ge0$.
Equivalently, if $\bar L\cdot\bar A=0$, then $\bar L^{d+1}\le0$.
Indeed, replacing $\bar L$ by $\bar L-g^*\bar U$ with
$\widehat{\deg}\bar U=\bar L\cdot\bar A$ makes the pairing zero and
leaves $I_{\bar A}$ unchanged.

The inequality follows by ample approximation from the adelic form of
Siu's inequality \cite{Yu08,YZ26} (see the
\hyperref[par:height-inequality]{end of \S\ref*{ss:nef-bundles-classes}}).
In particular, $\bar L^{d+1}\le0$ if $L^d=0$.

At each place $v$ the class $\bar A$ defines a probability measure
$\mu_{\bar A,v}$ on $X_v^{\rm an}$ by
\[
 \bar A\cdot\overline{\CO}_{X,v}(\varphi)=\int\varphi\,d\mu_{\bar A,v},
\]
where the trivial bundle on the left has weight $\varphi$ at $v$ and
zero elsewhere. We call such a measure \emph{arithmetic}.
For two integrable metrics $h_0,h_1$ on $L_v$ put
$\varphi=-\log(|\cdot|_{h_1}/|\cdot|_{h_0})$ and
$\alpha_i=c_1(L_v,h_i)$. The change of $I_{\bar A}$ on replacing
$h_0$ by $h_1$ at $v$ is
\[
 \Phi_\mu(h_0,h_1)=L^d\int\varphi\,d\mu-
 \frac1{d+1}\sum_{i=0}^d\int\varphi\,\alpha_0^i\alpha_1^{d-i},
 \qquad \mu=\mu_{\bar A,v}.
\]
More generally, for which probability measures $\mu$ is the functional
$\Phi_\mu(h_0,\cdot)$ bounded below on the continuous nef metrics on
$L_v$? If $L$ is ample and $h_0$ is continuous and semipositive, then
$\inf_h\Phi_\mu(h_0,h)=-L^d\RE_{{\rm MA},h_0}(\mu)$, where
$\RE_{{\rm MA},h_0}(\mu)$ is the Monge--Amp\`ere dual energy of $\mu$
(\S\ref{ss:ma-energy}).

\subsection*{Arithmetic measures}
Suppose $X$ is geometrically integral. A Radon probability measure
$\mu$ at $v$, invariant under conjugation at a real place, is
arithmetic if and only if its arithmetic dual energy is finite (Theorem~\ref{thm:one-place}).
More explicitly, fix an ample bundle $H$ with an integrable adelic
structure. There must be a constant $c$ such that for every $m\ge1$
and every nonzero $s\in H^0(X,mH)$,
\[
 -\int\log|s|_v\,d\mu\le cm+\sum_{w\ne v}\log\|s\|_{w,\sup} .
\]
The arithmetic measures contain the measures of finite super dual
energy and have finite Monge--Amp\`ere dual energy in an ample class
(Corollary~\ref{cor:energy-implications}).

Now let $X$ be smooth, projective and geometrically integral of
dimension $d\ge1$ over $F=K(S)$, where $S$ is smooth and geometrically
integral over $K$. We take $K$ global if $F\ne K$, and totally complex in the number
field case. Let $v$ be a place of $K$.
For each $K$-embedding $\sigma:F\hookrightarrow K_v$ we have a variety
$X_\sigma$ over $K_v$. An arithmetic family $(\mu_\sigma)_\sigma$
comes from a single normalized nef relative curve class on a projective
model of $X/F$ (Definition~\ref{def:arithmetic-family}). For $\dim S>0$
we use smooth volume on $S(\BC)$, and the smooth measure class on $S(K_v)$ at a finite place.

\begin{maintheorem}\label{thm:main-functional}
Let $(\mu_\sigma)_\sigma$ be an arithmetic family of measures.
For almost every $\sigma$, every nef rational line bundle $L$ on
$X_\sigma$ and every integrable reference metric $h_0$ on $L$,
\[
       \inf_{h\ {\rm nef}}\Phi_{\mu_\sigma}(h_0,h)>-\infty .
\]
Here the infimum is over continuous nef metrics on $L$.
\end{maintheorem}

If $F=K$ and $L$ is ample, the theorem is straightforward: it follows from the inequality
$I_{\bar A}(\bar L)\ge0$, and hence from Siu's inequality in the adelic form of
Yuan \cite{Yu08} and of Yuan and Zhang \cite{YZ26}. For nef $L$ the difficulty is that
$L$ may have no continuous nef metric. We therefore work with the ample perturbations
$L+tH$ and need lower bounds uniform in $t$ as $t\to0$. For this we use a perturbation
technique based on approximate orthogonality
(Lemma~\ref{lem:approximate-orthogonality}): a continuous metric can be replaced by a
smaller semipositive one with arbitrarily small loss in the relative volume. This
replaces the orthogonality of envelopes, which is not known over a general
nonarchimedean field. With it,
we first prove by induction on $\dim X$ a lower bound for the sum
of the local functionals over any finite set of places of a global field
(Proposition~\ref{prop:uniform-nef-places}).
Applying this bound to the conjugates of points of bounded height
on $S$ gives the uniform estimate \eqref{eq:all-perturbations} along
a sequence of ample perturbations $L+t_jH$ with $t_j\downarrow0$,
even if $L$ has no continuous nef metric. At an individual
embedding the conclusion may fail even on the projective line
(Example~\ref{ex:exceptional-embedding}).

Under the domination hypothesis of Conjecture~\ref{conj:family-envelope},
we expect the fiberwise infima to define a nef adelic metric on the
Deligne line of the family.

\subsection*{Monge--Amp\`ere equations for ample line bundles}

Which probability measures are the normalized Monge--Amp\`ere
measures of semipositive metrics? We first consider ample line bundles. Let $X$ be a smooth geometrically integral projective variety of dimension
$d\ge1$ over $\BC$ or a complete discretely valued field.
For an ample line bundle $L$ on $X$, let
\[
 \CM_{\rm h}(L)\subseteq\CM_{\rm c}(L)
\]
denote the sets of normalized Monge--Amp\`ere measures of semipositive
metrics on $L$ which are H\"older continuous (see
\S\ref{ss:change-polarization}) and continuous, respectively.

For $*={\rm h},{\rm c}$, let $\Prob_*(X)$ be the set of
Radon probability measures $\mu$ on $X^{\rm an}$ such that
\[
 \mu\le \sum_{i=1}^r\lambda_i c_1(\bar L_{i1})\cdots c_1(\bar L_{id}),
\]
where $\lambda_i\ge0$ and the $L_{ij}$ are ample line bundles with
semipositive metrics, which are H\"older continuous and continuous,
respectively.
We call the elements of $\Prob_{\rm h}(X)$ \emph{H\"older measures}.
Both sets are convex and stable under domination by a
constant multiple of any of their elements.

\begin{maintheorem}\label{thm:main-polarization}
Let $L$ be ample on $X$ and $\mu$ a Radon probability measure on $X^{\rm an}$.
Then $\mu\in\CM_{\rm h}(L)$ if and only if $\mu\in\Prob_{\rm h}(X)$. When these
conditions hold, the solution is unique up to scaling among all continuous
semipositive metrics on $L$.
\end{maintheorem}

For continuous metrics we expect the same statement.

\begin{introconjecture}
\phantomsection\label{par:continuous-mixed}
For $L$ and $\mu$ as above, $\mu\in\CM_{\rm c}(L)$
if and only if $\mu\in\Prob_{\rm c}(X)$.
\end{introconjecture}

\subsection*{Monge--Amp\`ere equations for nef and big line bundles}

\phantomsection\label{par:local-calabi-hypotheses}
We use the following local hypotheses. They are automatic over $\BC$ and over
complete discretely valued fields of residue characteristic zero. In mixed
characteristic, we assume resolution for projective models of the
variety and embedded resolution for its regular projective models, as in
the work of Fang, Gubler and K\"unnemann \cite[Definitions~6.1
and~6.3]{FGK25}. In equal characteristic $p>0$, we assume geometric origin
from an $r$-dimensional family over a perfect field, together with
resolution and embedded resolution over that field in dimension $d+r$, as
in the work of Gubler, Jell, K\"unnemann and Martin \cite[Definition~8.1
and Theorem~9.3]{GJKM19}. We call these the \emph{local hypotheses}.

Let $X$ be a smooth geometrically integral projective variety of dimension
$d\ge1$ over $\BC$ or a complete discretely valued field satisfying the
\hyperref[par:local-calabi-hypotheses]{local hypotheses} for $X$.
\phantomsection\label{par:order-nef-bundles}%
Let $L$ and $M$ be nef line bundles on $X$ which have continuous semipositive
metrics. We call $L$ and $M$ \emph{equivalent} if there is an integer $c>0$ such that
both $cL-M$ and $cM-L$ have continuous semipositive metrics, and we write $[L]$ for the
class of $L$. We write $[L]\ge[M]$ if there is an integer $c>0$ such that $cL-M$ has a
continuous semipositive metric. This depends only on the classes. For example, all
ample line bundles are equivalent.

For $L$ nef and big and $\lambda=[L]$, let $\Prob_{\rm f}(X,\lambda)$ be the set
of Radon probability measures $\mu$ on $X^{\rm an}$ such that
\[
 \mu\le\sum_{i=1}^r a_i\,
 \langle c_1(\bar L_{i1})\cdots c_1(\bar L_{id})\rangle,
\]
where $a_i\ge0$ and the $L_{ij}$ are line bundles in $\lambda$ with
semipositive metrics of finite energy. Here we use the non-pluripolar product.

\begin{maintheorem}\label{thm:main-calabi}
Let $L$ be nef and big on $X$ with a continuous semipositive metric $h_0$, and
let $\mu$ be a Radon probability measure on $X^{\rm an}$. The following
conditions are equivalent:
\begin{enumerate}[label=\textup{(\roman*)},itemsep=0pt,topsep=2pt]
\item $\mu$ has finite Monge--Amp\`ere dual energy in the class of $L$;
\item the equation
\[
               \mathrm{MA}_L(u):=
 \frac{\langle c_1(L,e^{-u}h_0)^d\rangle}{L^d}=\mu
\]
has a solution in $\CE^1(L)$;
\item $\mu\in\Prob_{\rm f}(X,[L])$.
\end{enumerate}
When these conditions hold, the solutions are precisely the minimizers of
$\Phi_\mu(h_0,\cdot)$ on $\CE^1(L)$ and are unique up to scaling of the metric.
\end{maintheorem}

Let us recall the previous results on Theorems~\ref{thm:main-polarization}
and~\ref{thm:main-calabi}. Over $\BC$, Yau \cite{Yau78} solved the equation for
smooth volume forms, and Theorem~\ref{thm:main-polarization} follows from the work
of Demailly, Dinew, Guedj, Pham Hoang Hiep, Ko\l odziej and Zeriahi
\cite[Theorem~4.3]{DDGHKZ14}, who characterized the Monge--Amp\`ere measures of
H\"older continuous metrics by local domination; see also Dinh and Nguy\^en
\cite{DN14} for a characterization by super-potentials. Berman, Boucksom, Guedj
and Zeriahi \cite[Theorem~A and \S4]{BBGZ13} solved the equation for measures of
finite Monge--Amp\`ere dual energy in ample and in big classes. Over a
nonarchimedean field, the Monge--Amp\`ere measures were introduced by
Chambert-Loir \cite{CL06}, and Yuan and Zhang \cite{YZ17} proved the uniqueness of
continuous solutions. For ample $L$ and measures supported on a skeleton,
Boucksom, Favre and Jonsson \cite{BFJ15} constructed continuous solutions in
residue characteristic zero. More general cases are treated in
\cite[Theorem~D]{BGJKM20}, \cite[Theorem~9.3]{GJKM19} and
\cite[Theorem~1.2]{FGK25}. Over a trivially valued field of characteristic zero,
Boucksom and Jonsson solved the equation for measures of finite dual energy
\cite[Theorem~12.9]{BJ18}. They also proved that this finiteness is independent
of the ample bundle \cite[Theorem~3.1]{BJ25}. Burgos Gil, Gubler, Jell and
K\"unnemann \cite[Theorem~6.3.13 and Remark~6.3.15]{BGJK21} treated nef and big
toric bundles for measures on the canonical skeleton with zero boundary mass.

In this paper we prove the remaining nonarchimedean cases of the two theorems
and add condition (iii) in Theorem~\ref{thm:main-calabi}. In both cases we adapt the
general strategy of the archimedean proofs. For Theorem~\ref{thm:main-polarization}
this is the strategy of \cite{DDGHKZ14}. One regularizes a weight on small balls,
bounds the change of its integral against $\mu$ with a H\"older loss, and turns this
integral bound into a uniform bound by a stability estimate. For
Theorem~\ref{thm:main-calabi} it is the variational method of \cite{BBGZ13}. One
maximizes the functional $\RG_\mu$, uses compactness and orthogonality to obtain a
maximizer, and treats a nef and big class through the ample classes $L+sH$ as $s\to0$.

Several ingredients of these proofs are missing over a nonarchimedean field. There is
no convolution, so the usual regularization on balls is not available. The stability
estimate over $\BC$ comes from the capacity theory of Ko\l odziej, which has no direct
analogue. The orthogonality of envelopes and the continuity of envelopes are known
only under the local hypotheses. Finally, in a nef and big class there is no positive
reference metric.

We supply these ingredients as follows. For Theorem~\ref{thm:main-polarization} we
regularize Weil weights on small balls through the Taylor coefficients of their sections
(Lemma~\ref{lem:pol-taylor}). The result is again a Weil weight, so the regularization
loses no positivity. Each small ball has a Gauss point, and the Dirac mass at this point
has finite energy (Lemma~\ref{lem:pol-balls}). This allows us to replace the capacity by
the energy. The stability estimate is then the H\"older estimate of Boucksom and Jonsson
\cite[(2.27)]{BJ25}, applied to these Dirac masses, and the integral bound follows from
approximate orthogonality (Lemma~\ref{lem:pol-loss}). The regularized maximizing sequence
converges uniformly to a H\"older continuous solution. The same argument applies to every
measure supported on the skeleton of a regular model with simple normal crossings. It
shows that the continuous solutions above are H\"older continuous for every exponent
(Corollary~\ref{cor:skeletal-holder}).

For Theorem~\ref{thm:main-calabi} we follow the variational method of \cite{BBGZ13} and
\cite{BFJ15}. We start with the solutions of Corollary~\ref{cor:skeletal-holder} in the
ample classes $L+sH$ for measures supported on a skeleton, and let $s$ tend to zero. The
missing positive reference metric is replaced by a perturbation estimate for the energy
in the classes $L+sH$ (\eqref{eq:energy-ample-perturbation}) and by the monotone continuity
of the energy (Lemma~\ref{lem:monotone-energy}). Then we approximate a general measure by
its retractions to skeleta, where the finiteness of the dual energy controls the limit.
The uniqueness follows from the H\"older estimate \cite[Theorem~2.24(iv)]{BJ25}. In this
proof we use the local hypotheses for the compactness of plurisubharmonic weights, for
the continuity of envelopes, and for the existence of enough regular models with simple
normal crossings. Theorem~\ref{thm:main-polarization} and
Corollary~\ref{cor:skeletal-holder} do not need them. For condition (iii), we show that
the finiteness of the energy of a weight does not change when we replace a line bundle
by an equivalent one. In particular, the solvability of the equation depends only on
the class $[L]$.

Under the local hypotheses, the measures of
Theorem~\ref{thm:main-functional} admit such solutions at almost
every embedding. If $L$ is nef with a continuous semipositive metric
and $L^d=0$, the non-pluripolar top product and the variational
value are both zero (\S\ref{ss:big-nef-calabi}).

\paragraph*{Declaration on AI use.}
I used ChatGPT and Claude for literature searches,  mathematical
discussion, and exposition revision during the preparation of this paper.  I take full responsibility for the final
text and its mathematical content.

\paragraph*{Notation and conventions.}
\leavevmode\phantomsection\label{par:notation-conventions}%
A variety over a field $k$ is an integral separated scheme of finite type
over $k$, and a subvariety is a closed subvariety.
We write $L+M$ for $L\otimes M$, $-L$ for $L^\vee$, and
$L^{\otimes n}$ for the $n$th tensor power. We write $\bar L=(L,h_L)$
for a metrized line bundle and $h_{L,v}$ for its metric at $v$.
We omit the subscript $L$ when the bundle is understood.
For a product
$\bar A=\bar A_1\cdots\bar A_d$ on a $d$-dimensional variety over $K$,
$\bar L\cdot\bar A$ denotes the adelic intersection number. Over a number
field we use the unnormalized arithmetic degree. Over $K=k(T)$ we use
geometric adelic intersections and volumes, both multiplied by the
factor $c_k$ specified below.

For a flat projective morphism $g:Y\to S$ of pure relative
dimension $r$, we write $D_g(L)=D_{Y/S}(L)=\langle L^{[r+1]}\rangle_g$.
We use the same notation for metrized bundles.
We may normalize a product of positive mixed degree by dividing one
factor by that degree.

At a fixed place we write $\mu_A$ and $\Phi_A$ for the measure and functional of $\bar A$.
The subscripts in
$\Phi_v,\Phi_s,\Phi_\sigma$ specify the place or the fiber at which
we evaluate the functional for the given measure.

On a local field $F$ we use the absolute value defined by
$\vol(a\Omega)=|a|_F\vol(\Omega)$ for additive Haar measure.
Thus $|\cdot|_{\BR}$ is the usual absolute value,
$|z|_{\BC}=|z|^2$, and $|\varpi|_F=(\#\kappa_F)^{-1}$ for a
uniformizer in the nonarchimedean case. A metric satisfies
$|au|_h=|a|_F|u|_h$. In a local frame $\ell$ its weight is
$\varphi=-\log|\ell|_h$. We add metrics by adding their weights and
write $\bar L(\psi)$ for the metric $e^{-\psi}|\cdot|_{\bar L}$.
At a complex place $|\ell|_h=\|\ell\|_h^2$, and at a real place
$|\ell|_h=\|\ell\|_h$ on the complexification. With
$d^c=\tfrac{i}{4\pi}(\bar\partial-\partial)$, we have
\[
 c_1(L,h)=dd^c\varphi_{\BC}=2dd^c\varphi_{\BR}.
\]
Mixed Monge--Amp\`ere measures have their geometric intersection degrees as
masses. In particular $\Phi_{\BR}=\Phi_{\BC}/2$ for conjugation-invariant
metrics.

Over a complete nonarchimedean field we fix a nontrivial absolute
value. Analytic scalar extensions and completed residue fields carry
the extension of the absolute value on the ground field. For $x$ algebraic
over $F$ this is
$|x|_F=|\operatorname{Norm}_{F(x)/F}(x)|_F^{1/[F(x):F]}$.
In adelic base change, each finite extension $F'/F$ of local fields
has its own Haar normalization. Then $|a|_{F'}=|a|_F^{[F':F]}$ on $F$,
and local functionals are multiplied by $[F':F]$.

Over $K=k(T)$, at a closed point $v$ of $T$ we use the absolute value
$\log|a|_v=-c_k[\kappa(v):k]\operatorname{ord}_v(a)$, where $c_k=\log\#k$
if $k$ is finite and $c_k=1$ otherwise; for finite $k$ this is again the
Haar normalization. With these conventions, the product formula
$\sum_v\log|a|_v=0$ holds for $a\in K^\times$, and the trivial adelic line
on $\Spec K$ with constant weight $c$ at a single place $v$ has degree $c$.
Consequently, no weights attached to the places appear in our formulas: a
change of weight $\varphi$ at one place $v$ changes an adelic intersection
number by the integral of $\varphi$ against the corresponding local measure
at $v$.

\section{Heights and local functionals}\label{sec:heights}
Our goal in this section is to prove a lower bound for the height
functional which we can apply on the arithmetic fibers of a family.
We first recall nef line bundles and nef curve classes in
\S\ref{ss:nef-bundles-classes} and relative volumes in
\S\ref{ss:volume-orthogonality}. Then we define the height functional
in \S\ref{ss:local-metrics}. The main result of this section is
Proposition~\ref{prop:uniform-nef-places}, a lower bound for a sum of
local functionals. The difficulty is that a nef bundle $L$ may have no
continuous semipositive metric. So we work with the ample bundles
$L+tH$, and we need a bound which does not go to $-\infty$ as
$t\downarrow0$.

\subsection{Nef bundles and nef curve classes}\label{ss:nef-bundles-classes}

\subsubsection*{Metrics at one place}
\phantomsection\label{par:metrics-one-place}

Let $F$ be a complete valued field, and let $X$ be a projective variety of
dimension $d$ over $F$. Line bundles are $\BQ$-line bundles, and we use the
weights and the normalization of $dd^c$ over $\BC$ fixed in the
\hyperref[par:notation-conventions]{notation and conventions}. If $F$ is
nonarchimedean, a projective model $(\CX,\CM)$ of $(X,L^{\otimes e})$ over
the valuation ring induces a \emph{model metric} on $L$, and the model
metric is \emph{nef} if $\CM$ is nef on the special fiber. Over $\BC$
a continuous metric is \emph{semipositive} if its local weights are
plurisubharmonic, or equivalently if its curvature current is positive; see
\cite[\S2.1.1]{YZ26}. For ample $L$ it is then a uniform limit of smooth
semipositive metrics. Over a nonarchimedean field a continuous metric
is \emph{semipositive} if it is a uniform limit of nef model metrics
on $L$; see
\cite[\S A.5.1 and \S3.6.6]{YZ26}. A continuous
metrized bundle $\bar L$ is \emph{integrable} if it is a difference of two
semipositive ones, and \emph{nef} if there is a semipositive $\bar M$ such
that $\bar L+\epsilon\bar M$ is semipositive for every rational
$\epsilon>0$. Over $\BC$ nefness is semipositivity, by weak closedness of
positive currents. We write $\widehat\Pic(X)_\BQ$ for the group of
integrable metrized $\BQ$-line bundles on $X$.

For integrable $\bar L_1,\ldots,\bar L_d$ there is a signed Radon measure
$c_1(\bar L_1)\cdots c_1(\bar L_d)$ on $X^{\rm an}$, of total mass
$L_1\cdots L_d$, which is positive if every $\bar L_i$ is semipositive.
For an integrable weight $u$, that is, a function $u$ for which
$\bar{\CO}(u)$ is integrable, we have
\[
 \int_{X^{\rm an}}u\,c_1(\bar L_1)\cdots c_1(\bar L_d)
   =\bar{\CO}(u)\cdot\bar L_1\cdots\bar L_d .
\]
For fixed $\bar L_i$ the right side extends by uniform approximation
to continuous functions $u$; see
\cite[\S3.6.7 and \S A.6.2]{YZ26}.
Over $\BC$ the measure is the
Monge--Amp\`ere measure of Bedford and Taylor. Over a discretely valued
field, suppose that the metrics come from a common normal model $\CX$
whose special fiber has cycle $\sum_Y b_Y[Y]$. The mass at the
divisorial point of each reduced component $Y$ is
$b_Y(\CM_1\cdots\CM_d\cdot Y)/(e_1\cdots e_d)$.

We call a metric on a numerically trivial rational line bundle $N$
\emph{flat} if, up to a constant, $\bar N=a^*\bar P$ for a morphism
$a:X\to A$ to an abelian variety over $F$ and $P\in\Pic^0(A)_\BQ$
with its canonical metric $[2]^*\bar P=2\bar P$
\cite[Theorem~2.2]{Zh95b}, \cite[Theorem~6.1.3]{YZ26}.

If $X$ is smooth and geometrically integral, every such $N$ has a
flat metric, unique up to a constant; see
\cite[Theorem~5.11]{YZ17}.
Indeed, take $A=\Alb_{X/F}$ and let $a$ be the sum of the Albanese
maps based at the conjugates of a separable closed point of degree $n$.
Then $a$ is defined over $F$. Over $\bar F$ its pullback on $\Pic^0$
is $n$ times the usual isomorphism, by base change for the Albanese
variety \cite[Theorem~2.2]{ACMV24} and invariance under translation.
Thus $N_{F'}=a_{F'}^*P'$ for some finite extension $F'/F$ and
$P'\in\Pic^0(A_{F'})_\BQ$. Taking norms gives
$N=a^*P$ with $P=\operatorname{Nm}_{F'/F}(P')/[F':F]$.

We write $c_1(\bar L)$ for the class of $\bar L$ in
$\widehat\Pic(X)_\BQ$ modulo flat bundles. For an integrable weight
$\varphi$ put $dd^c\varphi=c_1(\bar{\CO}(\varphi))$, so that
$c_1(\bar L(\varphi))=c_1(\bar L)+dd^c\varphi$. Over $\BC$ these
classes are represented by curvature currents.

If $\bar N=a^*\bar P$ is flat, both $\bar N$ and $-\bar N$ are nef.
Indeed, give a symmetric ample bundle $\Theta$ on $A$ its canonical
metric. For sufficiently divisible $m>0$ the polarization defined by
$\Theta$ gives a point $y$ over a finite extension with
$t_y^*\Theta-\Theta=mP$. For the addition map $a_+$ on $A$, the bundle
$a_+^*\bar\Theta-p_1^*\bar\Theta-p_2^*\bar\Theta$ is the pullback of
the canonically metrized Poincar\'e bundle under this polarization.
Restricting to $A\times\{y\}$ gives, up to a constant,
\[
 \bar P+\tfrac1m\bar\Theta=\tfrac1m t_y^*\bar\Theta .
\]
Thus $\pm\bar P+\epsilon\bar\Theta$ are semipositive for every rational
$\epsilon>0$, by applying the same argument to $-P$ and taking
$1/m\le\epsilon$. These bundles are ample on $A$, so semipositivity
descends to $F$ by \cite[Theorems~7.8 and~7.31]{BE21} in the
nonarchimedean case. Pulling back by $a$ gives the assertion.

For semipositive $\bar L_2,\ldots,\bar L_d$, it follows by letting
the perturbation tend to zero that
$\pm c_1(\bar N)c_1(\bar L_2)\cdots c_1(\bar L_d)\ge0$.
Thus the product vanishes, also for integrable factors by multilinearity.
Both the mixed measures and the condition $c_1(\bar L)\ge0$, meaning
that $\bar L$ is nef, therefore depend only on the curvature classes.
Over $\BC$ this condition is positivity of the curvature current.
For $\theta=c_1(L,h)$ we call a continuous weight $\varphi$
\emph{$\theta$-plurisubharmonic} if $e^{-\varphi}h$ is nef, that is,
$\theta+dd^c\varphi\ge0$. For singular weights see
\S\ref{ss:ma-energy} for ample $L$ and \S\ref{ss:big-nef-calabi}
for nef $L$.

\subsubsection*{Fubini--Study and Weil metrics}\label{par:weil-metrics}

Let $s_0,\ldots,s_N$ generate $L$. The \emph{Weil metric} $h_L$ is defined by
$\max_i|s_i(x)|_{h_L}=1$. Thus for any local section $s$ of $L$ with
$s(x)\ne0$,
\[
 |s(x)|_{h_L}=\left(\max_i\left|\frac{s_i}{s}(x)\right|_F\right)^{-1}.
\]
Over $\BC$, replacing the maximum by the sum gives the \emph{Fubini--Study
metric}, since $|z|_{\BC}=|z|^2$. For generators of $mL$ take $m$th roots.
Both metrics are continuous and semipositive. Their weights satisfy
$0\le h_{\rm FS}-h_{\rm W}\le m^{-1}\log(N+1)$. The Fubini--Study metric
is smooth, and positive for an embedding. At real places we halve the
conjugation-invariant complex weights.

Over a nonarchimedean field the Weil metric is induced by the pullback
of $\CO(1)/m$ to the closure of the graph on a projective model. For discretely
valued $F$ these are the rational model metrics with a globally
generated positive multiple; see
\cite[Definition~5.2 and Theorem~5.14]{BE21}.
We allow constant rescalings of Weil metrics. For embeddings we use
Fubini--Study metrics at archimedean places and standard model metrics at finite
places unless otherwise specified.

\phantomsection\label{par:weil-approximation}
\emph{Approximation.} Let $L$ be ample on a projective variety $X$.
Every continuous semipositive metric $h$ on $L$ is a uniform limit of
Weil metrics. Over $\BC$ it is also a uniform limit of Fubini--Study
metrics given by projective embeddings.

Indeed, for a Weil weight $w$ given by sections $l_1,\ldots,l_N$ of
$nL$ over $\BC$, the Fubini--Study weight $w_k$ given by the monomials
of degree $k$ in the $l_j$ satisfies
\[
 0\le w_k-w\le\frac1{kn}\log\binom{N+k-1}{k}\longrightarrow0 .
\]
For $k$ large, $knL$ is very ample. Adjoining a basis of its sections
multiplied by a sufficiently small constant gives an embedding and
changes $w_k$ by arbitrarily little, uniformly on $X(\BC)$.
It remains to prove the assertion for Weil metrics.

At a nonarchimedean place, it suffices to approximate the model metric
$h_\CM$ induced by a relatively nef model $(\CX,\CM)$ of
$(X,L^{\otimes e})$. Since $\CX$ is projective over the valuation ring,
it carries a relatively ample line bundle $\CA$; let $A$ be its generic
fiber, and choose $n\ge1$ such that $B=L^{\otimes n}\otimes A^{-1}$ is
generated by global sections, with Weil metric $h_B$. For $k\ge1$, the
bundle $\CM^{\otimes k}\otimes\CA$ is relatively ample, so a positive power
of it is generated by global sections over the valuation ring, and the
model metric it induces on $L^{\otimes ke}\otimes A$ is a Weil metric.
Taking the tensor product with $h_B$ and the $(ke+n)$th root, we obtain a
Weil metric on $L$. Its ratio to $h_\CM$ is
$(h_\CA\otimes h_B/h_\CM^{\otimes n})^{1/(ke+n)}$, which tends to $1$
uniformly as $k\to\infty$.

Over $\BC$, the local weights of $h$ are continuous and
plurisubharmonic. The following property was asked in
\cite[Question~3.6]{Zh95a}, and proved there for smooth $X$ and smooth $h$
\cite[Theorem~3.5]{Zh95a}; Moriwaki \cite[Theorem~0.2]{Mor15} proved it in
general. For every $\epsilon>0$ there is $n\ge1$ such that
every $x\in X(\BC)$ admits a section $l\in H^0(X,L^{\otimes n})$ with
$\|l\|_{h^{\otimes n},\sup}\le e^{\epsilon n}|l(x)|_{h^{\otimes n}}$. We
normalize $\|l\|_{h^{\otimes n},\sup}=1$. By continuity and compactness,
finitely many such sections $l_1,\ldots,l_N$ satisfy
$\max_j|l_j|_{h^{\otimes n}}\ge e^{-2\epsilon n}$ everywhere, while each
$|l_j|_{h^{\otimes n}}\le1$. Thus the Weil metric defined by
$l_1,\ldots,l_N$ has weight $\frac1n\log\max_j|l_j|_{h^{\otimes n}}$ with
values in $[-2\epsilon,0]$ relative to $h$. Moriwaki's proof embeds $X$
into a projective space and extends the weight by the theorem of Coman,
Guedj and Zeriahi, so that the smooth case applies.

\subsubsection*{Adelic line bundles}

Let $K$ be a number field or the function field $k(T)$ of a
regular integral projective curve over an arbitrary field $k$.
In the latter case, we use the geometric adelic theory with the
factor $c_k$ fixed above. Thus nefness means global adelic nefness;
in the geometric case, the nef model bundles used for approximation
are nef on the whole projective model.

Following \cite[Definition~2.5.2]{YZ26}, an adelic line bundle on a
projective variety over $K$ is \emph{strongly nef} if it is a limit of
nef model line bundles, \emph{nef} if it becomes strongly nef after adding
small multiples of a fixed strongly nef bundle, and \emph{integrable} if it
is a difference of two strongly nef ones. At a single place the
corresponding local notion is semipositivity of the metric.

\subsubsection*{Nef curve classes}

\phantomsection\label{par:dual-nef-classes}
Let $X$ be a projective variety of dimension $d$ over a number
field $K$ or a function field $K=k(T)$ as in the introduction, and write
$g:X\to\Spec K$. Following \cite[Definition~5.2.12]{YZ26}, an adelic
$\BQ$-line bundle $\bar L$ on $X$ is \emph{pseudo-effective} if
$\bar L+\bar M$ is big for every big adelic $\BQ$-line bundle $\bar M$;
equivalently, $\bar L+\epsilon\bar M_0$ is effective for some $\bar M_0$ and
every rational $\epsilon>0$; see
\cite[Lemma~5.2.13]{YZ26}. We call a real bundle
in $\widehat{\Pic}(X)_{\rm int,\BR}$ \emph{pseudo-effective} if it is a
limit, in a finite-dimensional real span of integrable $\BQ$-line bundles,
of pseudo-effective $\BQ$-line bundles. We denote by $\widehat N_1(X)_{\rm nef}$ the cone
of continuous real linear functionals $\bar A$ on
$\widehat{\Pic}(X)_{\rm int,\BR}$ such that
\[
 \bar A\cdot\bar N\ge0
 \qquad\text{for every effective integrable adelic bundle }\bar N.
\]
Here $\bar A\cdot\bar N$ denotes evaluation. On a fixed underlying bundle we use
uniform convergence of metrics at a fixed finite set of places, with
the inductive limit over these sets, as in \cite[\S3.5.2]{YZ26}. On integrable
bundles we use the quotient topology from differences of nef bundles,
keeping the two underlying bundles fixed in each presentation.

Since pseudo-effectivity on $\Spec K$ is equivalent to nonnegative
degree, $\bar A$ vanishes on pullbacks of degree-zero lines and
$\bar A\cdot g^*\bar U=a\,\widehat{\deg}\bar U$ for some $a\ge0$.
We call $a$ the degree of $\bar A$ and normalize by $a=1$.
By \cite[Lemma~5.2.13(b)]{YZ26}, a product of $d$ nef adelic bundles is
nef, and by the projection formula its degree is the geometric intersection
number of its factors.

\phantomsection\label{par:finite-type-class}
We call a nef curve class $\bar A$ \emph{of finite type} if we can write
\[
 \bar A=\sum_{j=1}^r t_j\,(\pi_j)_*
              (\bar P_{j,1}\cdots\bar P_{j,d}),\qquad t_j\ge0,
\]
where $\pi_j:X_j\to X$ are projective birational morphisms and the
$\bar P_{j,i}$ are nef adelic rational line bundles on $X_j$. The
$j$th product acts on $\bar M$ by intersection with $\pi_j^*\bar M$.

In the following proposition let $X$ be a geometrically integral
projective variety over $K$ and $g:X\to\Spec K$ the structure map.
Write $\overline{\mathcal O}_{X,v}(\varphi)$ for the trivial line
bundle of weight $\varphi$ at $v$ and zero elsewhere.

\begin{prop}\label{prop:nef-class-compactness}
Let $\bar H$ be a nef adelic rational line bundle on $X$ with $H$ ample.
\begin{enumerate}
\item For every integrable rational line bundle $\bar N$ there are
constants $n,c\ge0$ such that $|\bar A\cdot\bar N|\le n(\bar A\cdot\bar H)+c$
for every normalized $\bar A\in\widehat N_1(X)_{\rm nef}$.
\item Every normalized $\bar A\in\widehat N_1(X)_{\rm nef}$ is the pointwise
limit of a net of normalized classes $\bar A_\lambda$ of finite type with
$\bar A_\lambda\cdot\bar H\to\bar A\cdot\bar H$.
\item Every net of normalized classes in $\widehat N_1(X)_{\rm nef}$ with
$\bar A_\lambda\cdot\bar H$ bounded has a subnet which converges pointwise
on integrable line bundles to a normalized class
$\bar A\in\widehat N_1(X)_{\rm nef}$.
\item A real bundle $\bar N\in\widehat{\Pic}(X)_{\rm int,\BR}$ is
pseudo-effective if and only if $\bar A\cdot\bar N\ge0$ for every
$\bar A\in\widehat N_1(X)_{\rm nef}$. In other words, for the pairing
between integrable bundles and continuous linear functionals, the double
dual of the effective cone is the pseudo-effective cone.
\end{enumerate}
\end{prop}

\begin{proof}
For (1), choose an adelic rational line $\bar U$ on $\Spec K$ of large
degree. Then $\bar H'=\bar H+g^*\bar U$ is nef with
$\bar H'^{d+1}=\bar H^{d+1}+(d+1)H^d\,\widehat{\deg}\,\bar U>0$, hence big,
and $\bar A\cdot\bar H'=\bar A\cdot\bar H+\widehat{\deg}\,\bar U$ for
normalized $\bar A$. By continuity of the adelic volume
\cite[Theorem~5.2.9]{YZ26}, there is an integer $n$ for which both
$n\bar H'+\bar N$ and $n\bar H'-\bar N$ are big. A positive multiple of a
big bundle is effective, so $\bar A$ is nonnegative on both, and
$|\bar A\cdot\bar N|\le n(\bar A\cdot\bar H+\widehat{\deg}\,\bar U)$.

For (2), we use a general duality principle. Let $W$ be a real vector
space and let $W^*$ be its algebraic dual, with the weak topology, that is,
the topology of pointwise convergence on $W$. For a convex cone
$S\subset W^*$, let
\[
 S^*=\{x\in W:\ s(x)\ge0\ \text{for all}\ s\in S\}
\]
be its dual cone in $W$, and let
\[
 S^{**}=\{\ell\in W^*:\ \ell(x)\ge0\ \text{for all}\ x\in S^*\}
\]
be the dual cone of $S^*$ in $W^*$. Then $S^{**}$ is the weak closure
$\bar S$ of $S$. Indeed, $S^{**}$ is weakly closed and contains $S$.
Conversely, let $\ell\notin\bar S$. The linear functionals on $W^*$ which
are continuous for the weak topology are the evaluations at points of $W$,
so by the Hahn--Banach separation theorem in the locally convex space $W^*$
\cite[Theorems~3.4 and~3.10]{Rud91} there are $x\in W$
and $c\in\BR$ with $\ell(x)<c\le s(x)$ for every $s\in\bar S$. Since $\bar S$
is a cone containing $0$, we may take $c=0$. Then $x\in S^*$ and
$\ell(x)<0$, so $\ell\notin S^{**}$.

We apply this principle with $W$ the real span of the integrable adelic
$\BQ$-line bundles on $X$, so that nef curve classes lie in $W^*$ and the weak
topology is pointwise convergence, and with $S$ the convex cone generated
by the normalized birational products $P$. Its dual cone $S^*$ consists of
the real bundles which pair nonnegatively with every $P$. We claim that
every $\bar N\in S^*$ is pseudo-effective; this extends the adelic BDPP
criterion of \cite[Lemma~5.2.13(b) and Theorem~5.2.14]{YZ26} to real
bundles. Granting the claim, a normalized $\bar A\in\widehat N_1(X)_{\rm nef}$
is nonnegative on pseudo-effective bundles, hence on $S^*$, so it lies in
$S^{**}=\bar S$. Thus $\bar A$ is the
pointwise limit of a net of finite sums $\sum_it_iP_i$ with $t_i\ge0$.
On each finite set of test bundles we may replace the $t_i$ by nearby
nonnegative rational numbers. Testing on $g^*\bar U$ shows that the degrees
$\sum_it_i$ tend to one. The degrees are rational, so once they are
positive we divide by them and obtain normalized classes of finite type
with the same limit.

It remains to prove the claim. A real bundle $\bar N\in S^*$ lies in a finite
real span $V$ of rational bundles containing $\bar H'$. Since $\bar H$ is
nef and $P$ is normalized,
$P\cdot(\bar N+\epsilon\bar H')\ge\epsilon\bigl(P\cdot\bar H+\widehat{\deg}\,\bar U\bigr)$
for every $P$ and every $\epsilon>0$. Choose a rational basis
$\bar e_1,\dots,\bar e_m$ of $V$. By (1), each $\bar e_i$ satisfies
$|P\cdot\bar e_i|\le n_i(P\cdot\bar H)+c_i$ for every $P$. Write
$\bar N'=\bar N+\epsilon\bar H'+\sum_i\eta_i\bar e_i$ with rational $\bar N'$
and $|\eta_i|\le\eta$. Then
\[
 P\cdot\bar N'\ge\Bigl(\epsilon-\eta\sum_in_i\Bigr)P\cdot\bar H
   +\Bigl(\epsilon\,\widehat{\deg}\,\bar U-\eta\sum_ic_i\Bigr),
\]
which is nonnegative for every $P$ once $\eta$ is small enough,
independently of $P$. Such an $\bar N'$ is pseudo-effective by
\cite[Theorem~5.2.14]{YZ26}. Indeed, let $f:X'\to X$ be proper birational
and $\bar M$ nef on $X'$, and fix a nef $\bar H_{X'}$ on $X'$ with
$H_{X'}$ ample. For $\delta>0$ the class
$f_*\bigl((\bar M+\delta\bar H_{X'})^d\bigr)/(M+\delta H_{X'})^d$ is a
normalized birational product, so
$f^*\bar N'\cdot(\bar M+\delta\bar H_{X'})^d\ge0$. Letting $\delta\to0$
gives $f^*\bar N'\cdot\bar M^d\ge0$. Letting $\eta\to0$ and then
$\epsilon\downarrow0$ gives pseudo-effectivity of $\bar N$ by the
\hyperref[par:dual-nef-classes]{definition in \S\ref*{ss:nef-bundles-classes}}.

For (3), by (1) the values $\bar A_\lambda\cdot\bar N$ lie in a fixed
compact interval $I_{\bar N}$ for each rational test bundle $\bar N$. We give
$\prod_{\bar N}I_{\bar N}$ the product topology, which is the topology of
pointwise convergence; it is compact by Tychonoff's theorem. Hence a
subnet converges pointwise to a function on rational bundles, which is
$\BQ$-linear since linearity is a closed condition in the product
topology, and so extends to a real-linear functional $\bar A$. It has degree one and is nonnegative on
effective bundles. For an integrable weight $\varphi$ at a place $v$, the
section $1$ of $\overline{\mathcal O}_{X,v}(\varphi+\|\varphi\|_{\sup})$ is
small, so by nefness and normalization we have
$\bar A_\lambda\cdot\overline{\mathcal O}_{X,v}(\varphi)\ge-\|\varphi\|_{\sup}$;
replacing $\varphi$ by $-\varphi$ gives
$|\bar A_\lambda\cdot\overline{\mathcal O}_{X,v}(\varphi)|\le\|\varphi\|_{\sup}$.
Hence a change of integrable weights $\varphi_u$ at a finite set of places
changes each $\bar A_\lambda$ by at most $\sum_u\|\varphi_u\|_{\sup}$.
The same bound holds for $\bar A$, and it gives continuity for the
topology of \hyperref[par:dual-nef-classes]{\S\ref*{ss:nef-bundles-classes}}. Thus $\bar A\in\widehat N_1(X)_{\rm nef}$.

For (4), suppose first that $\bar N$ is pseudo-effective and let
$\bar A\in\widehat N_1(X)_{\rm nef}$. If $\bar N$ is a $\BQ$-line bundle,
then $\bar N+\epsilon\bar M_0$ is effective for every rational $\epsilon>0$,
so $\bar A\cdot\bar N\ge-\epsilon\,\bar A\cdot\bar M_0$, and letting
$\epsilon\to0$ gives $\bar A\cdot\bar N\ge0$. A real pseudo-effective bundle
is a limit of such bundles in a finite-dimensional span, on which $\bar A$
is linear and hence continuous. Conversely, suppose that
$\bar A\cdot\bar N\ge0$ for every nef curve class $\bar A$. The normalized
birational products are nef curve classes, so $\bar N\in S^*$ in the notation of
the proof of (2), and $\bar N$ is pseudo-effective by the claim proved
there. Since $\widehat N_1(X)_{\rm nef}$ is by definition the dual of the
effective cone, this is the assertion on the double dual.
\end{proof}

\subsubsection*{Relative nef curve classes}

\begin{defn}\label{def:relative-nef-class}\label{def:admissible-polarizations}
Let $g:X\to S$ be flat and projective of relative dimension $d$ over
a number field or a function field $K$ as in \S\ref{sec:heights},
with $X$ integral and $S$ normal, integral and projective. A relative
class $\bar A\in\wh N_1(X/S)_{\rm int}$ assigns a
continuous real-linear map
\[
 \bar M\longmapsto\langle\bar M,\bar A\rangle_U,\qquad
 \widehat{\Pic}(X_U)_{\rm int,\BR}\longrightarrow
 \widehat{\Pic}(U)_{\rm int,\BR},\qquad X_U=X\times_SU,
\]
to each normal integral projective $U$ over a finite extension of
$K$ mapping to $S$ for which $X_U$ is integral. These maps commute
with base change and with passage to the underlying line bundles.
We omit the subscript $U$ when $U=S$. The notation is chosen for
consistency with the Deligne pairing: for a class of finite type below,
$\langle\bar M,\bar A\rangle_U$ is a sum of Deligne pairings, and over
$U=\Spec K'$ the arithmetic degree of $\langle\bar M,\bar A\rangle_U$ is
the intersection number $\bar M\cdot\bar A$ above.

For an integrable change of weight $\varphi$ at one place $v$,
we require a weight $T_{U,v}\varphi$ on $U$ such that
\[
 \langle\overline{\mathcal O}_{X_U,v}(\varphi),\bar A\rangle_U
       =\overline{\mathcal O}_{U,v}(T_{U,v}\varphi).
\]
We identify the trivial lines by their sections $1$. These
identifications respect addition and base change at each place above
$v$, with the \hyperref[par:notation-conventions]{absolute-value convention of the introduction}. We call
$\bar A$ \emph{normalized} if
$\langle g_U^*\bar N,\bar A\rangle_U=\bar N$ for every integrable $\bar N$
on $U$, with the same identification on weights, where $g_U:X_U\to U$.

We call $\bar A$ \emph{nef on the arithmetic fibers} if for every
finite extension $K'/K$ and every $s\in S(K')$ with $X_s$ integral,
the pairing takes effective bundles on $X_s$ to
bundles of nonnegative degree on $\Spec K'$. Equivalently, the functional
\[
 \bar M\longmapsto
 \bar A_s\cdot\bar M:=\widehat{\deg}\,
       \langle\bar M,\bar A\rangle_{\Spec K'}
\]
is nonnegative on every effective adelic line bundle on $X_s$, so that
$\bar A_s$ lies in $\wh N_1(X_s)_{\rm nef}$. (Points $s$ whose fiber $X_s$
is not integral impose no condition, since the cone of nef curve classes of
\S\ref{par:dual-nef-classes} is defined only for integral varieties.)
We write $\wh N_1(X/S)_{\rm nef}$ for this cone.
We call a class in this cone \emph{globally nef} if
$\langle\bar M,\bar A\rangle_U$ is nef on $U$ for every such $U\to S$ and
every nef adelic line bundle $\bar M$ on $X_U$.

A relative nef curve class $\bar A$ is \emph{of finite type} if there exist
projective birational morphisms $\pi_j:X_j\to X$ for $1\le j\le r$,
with $X_j$ flat over $S$, nef adelic rational line bundles
$\bar P_{j,1},\ldots,\bar P_{j,d}$ on $X_j$, and $t_j\ge0$ such that
for every base change $U$ above and every integrable $\bar M$ on $X_U$,
\[
 \langle\bar M,\bar A\rangle_U
   =\sum_{j=1}^r t_j\langle\pi_{j,U}^*\bar M,\bar P_{j,1,U},
                     \ldots,\bar P_{j,d,U}\rangle_{X_{j,U}/U}.
\]
We require $X_{j,U}=X_j\times_S U$ to be integral and
$\pi_{j,U}:X_{j,U}\to X_U$ birational for each such $U$.
\end{defn}

Every relative nef curve class of finite type is globally nef, by the positivity
of the Deligne pairing in \cite[Theorem~4.1.3]{YZ26}. By the projection
formula it is normalized when
$\sum_j t_j(P_{j,1,s}\cdots P_{j,d,s})=1$ on each fiber, where
$P_{j,i,s}=P_{j,i}|_{X_{j,s}}$.

\begin{definition}\label{def:relative-class-generic}
Let $X_U\to U$ be flat and projective, with $X_U$ integral and $U$ a
normal integral quasi-projective $K$-variety. A \emph{relative curve
class $\bar A_U$ of $X_U/U$} is the restriction of a relative curve
class $\bar A^c$ on some projective compactification $X_U^c/U^c$ as
in Definition~\ref{def:relative-nef-class}, where
\[
 U\subset U^c\ \text{is dense open},\qquad X_U^c\times_{U^c}U\simeq X_U.
\]
Two such classes on compactifications give the same $\bar A_U$ if
their pairings $\langle\bar M,\bar A^c\rangle_V$, including the
one-place identifications, agree for every projective test base
$V\to U$ and every $\bar M$ as in Definition~\ref{def:relative-nef-class}.
In particular, $\bar A_a$ is defined for every $a\in U(K')$ with
$K'/K$ finite and $X_a$ integral.

Let $F=K(U)$ and let $X/F$ be the generic fiber, assumed geometrically
integral. A \emph{relative curve class $\bar A$ of $X/F$} is given by
such a class $\bar A_U$ on some model of $X/F$. Two such classes give
the same $\bar A$ if they agree on a common dense $K$-open under the
identification inducing the identity on $X$. We then say that $\bar A$
is \emph{defined over $X_U/U$} by $\bar A_U$. A projective
compactification as above is called a \emph{$K$-projective model of
$X/F$}. We call a class normalized, nef on the arithmetic fibers,
globally nef, or of finite type when it has a representative on a
compactification with the indicated properties.
For $F=K$ we use the absolute curve classes on $X$ defined above.
\end{definition}

\subsubsection*{The height inequality}\label{par:height-inequality}

We return to a projective variety $g:X\to\Spec K$ of dimension $d$
and a normalized nef curve class $\bar A$ on $X$. We recall why
$I_{\bar A}(\bar L)\ge0$ for an integrable adelic line bundle $\bar L$
with $L$ nef and with nef metrics at all places.

We first note that a nef metric on an ample line bundle is
semipositive. Indeed, if $(P,h_P)$ is nef with $P$ ample, there is a
semipositive $(H,h_H)$ such that $h_P+th_H$ is semipositive for all
rational $t>0$. For $\ell$ sufficiently large, choose a semipositive
metric $h_{\ell P-H}$ on $\ell P-H$. Then
\[
 \frac{h_P+th_H+t h_{\ell P-H}}{1+\ell t}\longrightarrow h_P
 \qquad(t\downarrow0)
\]
uniformly through semipositive metrics on $P$.

Suppose now that $L$ is ample. The height of $\bar L$ is bounded below on
$X(\bar K)$. Choose a nef adelic line $\bar U$ on $\Spec K$ of degree
$b>0$ so large that the heights of $\bar Q=\bar L+g^*\bar U$ have a
positive lower bound. Then $\bar Q$ is nef, since the heights of its
semipositive model approximations converge uniformly. Applying
Siu's inequality \cite[Theorem~2.2]{Yu08} in its adelic form
\cite[Theorem~5.2.2(2)]{YZ26} to $\bar Q$ and $g^*\bar U$, we obtain
\begin{equation}\label{eq:ample-volume}
 \widehat{\vol}(\bar L)\ge
 \bar Q^{d+1}-(d+1)\bar Q^d\cdot g^*\bar U=\bar L^{d+1},
\end{equation}
where the equality follows from $(g^*\bar U)^2=0$ in intersection
numbers. For any rational $q$ with
\[
 \bar L^{d+1}-(d+1)qbL^d>0,
\]
we apply \eqref{eq:ample-volume} to $\bar L-qg^*\bar U$ and obtain a
nonzero small section of a positive multiple of this bundle. Hence
\[
 0\le\bar A\cdot(\bar L-qg^*\bar U)=\bar A\cdot\bar L-qb .
\]
Let $qb$ increase to $\bar L^{d+1}/((d+1)L^d)$.

For $L$ nef choose an ample $H$ with a nef adelic structure $\bar H$.
Apply the ample case to $\bar L+t\bar H$ for rational $t>0$ and
let $t\downarrow0$.

\subsection{Relative volume and orthogonality}\label{ss:volume-orthogonality}

In this subsection we compare two ways to measure a change of metric on
an ample bundle, namely the change of its Deligne self-pairing and the
relative volume. Then we show an approximated othrogonality  in
Lemma~\ref{lem:approximate-orthogonality} that a metric can be replaced
by a smaller semipositive one with arbitrarily small loss in the
relative volume.

Let $X$ be a projective variety of dimension $d$ over a complete
valued field $F$. For continuous integrable metrics $h_0,h_1$ on a
line bundle $L$, put $\alpha_i=c_1(L,h_i)$ and
$$\varphi=h_1-h_0=-\log(|\cdot|_{h_1}/|\cdot|_{h_0}).$$ We write
\begin{equation}\label{eq:deligne-energy}
 \RF_L(h_0,h_1)=\frac1{d+1}\sum_{i=0}^d
           \int_{X^{\rm an}}\varphi\,\alpha_0^i\alpha_1^{d-i}.
\end{equation}
This is the change of weight of the Deligne self-pairing divided
by $d+1$. Thus $\RF_L(h_0,h_1)$ is the energy of $h_1$ relative to
$h_0$, in the order of height differences. In \cite{BE21} the
relative energy is written in the opposite order. In particular,
\[
 \RF_L(h_0,h_2)=\RF_L(h_0,h_1)+\RF_L(h_1,h_2).
\]
For semipositive metrics $p,q$ by the local Hodge index theorem \cite[Theorem~2.1]{YZ17} we have
\begin{equation}\label{eq:deligne-concavity}
             \RF_L(p,q)\le\int(q-p)c_1(L,p)^d .
\end{equation}
Indeed, for $p_t=(1-t)p+tq$ we have
\[
 \begin{aligned}
 \frac{d}{dt}\RF_L(p,p_t)&=\int(q-p)c_1(L,p_t)^d,\\
 \frac{d^2}{dt^2}\RF_L(p,p_t)&=
 d\int(q-p)\bigl(c_1(L,q)-c_1(L,p)\bigr)c_1(L,p_t)^{d-1}\le0.
 \end{aligned}
\]
The first formula also gives monotonicity between semipositive weights.

Suppose that $X$ is geometrically reduced. For
continuous metrics $h_0,h_1$ on $L$, let $D_{i,n}$ be the determinant
norm of the sup norm on $H^0(X,nL)$ induced by $nh_i$, with the
following convention at infinity. We use the ordinary Hermitian
lengths to form the sup norms on the complexification and take the
induced determinant norms at a real place and their squares at a
complex place. We define the \emph{relative volume} by
\[
 \vol(L,h_1,h_0)=\lim_{n\to\infty}\frac{d!}{n^{d+1}}
       \log\frac{D_{0,n}}{D_{1,n}}.
\]
The quotient is evaluated on any nonzero vector of the determinant
line. The limit exists by \cite[Theorem~9.8]{BE21}. For a rational
line bundle we take sufficiently divisible $n$. Relative volume is
additive in successive changes of metric and increases with the
weight of $h_1$.

For $L$ ample and $h_0,h_1$ semipositive, by the relative Hilbert--Samuel formula
\cite[Theorem~9.15]{BE21} we have at every place
\[
 \vol(L,h_1,h_0)=\RF_L(h_0,h_1).
\]
Indeed, at a complex place both the logarithm of the determinant
quotient and the weight $\varphi$ are twice those in \cite{BE21}.
Thus for conjugation-invariant metrics the real relative volume
is half the complex one. For nef $L$ at a nonarchimedean place
see also \cite[Theorem~1.1]{BGMnef}.

More generally, suppose that $L$ is ample and that continuity of
envelopes holds for $(X,L)$. For a continuous metric $g$ on $L$,
let $P(g)$ be the supremum of the continuous semipositive metrics
$p\le g$, where we compare weights. Then $P(g)$ is continuous and
semipositive. For any two continuous metrics $g,h$ we have
\[
 \vol(L,g,h)=\vol(L,P(g),P(h))=\RF_L(P(h),P(g)).
\]
Indeed, $g$ and $P(g)$ induce the same sup norm on $H^0(X,nL)$
for every $n$ for which $nL$ is integral; see
\cite[Corollary~7.27]{BE21}.
The same holds for $h$. Thus the first equality follows from the
definition of relative volume, and the second from the relative
Hilbert--Samuel formula.

\begin{lem}[Approximate orthogonality]\label{lem:approximate-orthogonality}
Let $X$ be a geometrically integral projective variety of dimension $d$
over $\BC$ or a complete discretely valued field, and let $L$ be an
ample $\BQ$-line bundle on $X$. Let $g$ be a continuous metric on $L$
and $q\le g$ a continuous semipositive metric. Over $\BC$ assume
that $X$ is smooth. In the discretely valued case assume that $g$
and $q$ are rational model metrics.

Then there are continuous semipositive metrics $q\le p_\ell\le g$,
rational model metrics in the discretely valued case, such that
\begin{equation}\label{eq:minorant-contact}
 \vol(L,g,p_\ell)\longrightarrow0,\qquad
 \int_{X^{\rm an}}(g-p_\ell)c_1(L,p_\ell)^d\longrightarrow0 .
\end{equation}
If $q$ is a Weil metric we may take Weil metrics $p_\ell$.
Over $\BC$, if $q<g$ we may take Fubini--Study metrics $p_\ell$
given by embeddings.

Over $\BC$ we may also take $p_\ell=p=P(g)$ for all $\ell$.
Moreover, if $L=M-H$ and $g=h_M-h_H$ for continuous semipositive
metrics $h_M,h_H$ on $M,H$, respectively, then
\begin{equation}\label{eq:minorant-domination}
                    c_1(L,p)^d\le c_1(M,h_M)^d .
\end{equation}
\end{lem}

\begin{proof}
We first treat the discretely valued case without assuming continuity
of envelopes. We use the local Siu inequality \cite[Lemma~3.2]{BGMvol}.
Write $\alpha_p=c_1(L,p)$ for every metric $p$ on $L$. For sufficiently
divisible $\ell$, let $P_\ell(h)$ be the Weil metric divided by $\ell$
defined by a basis of the unit lattice of the sup norm of $\ell h$
on $H^0(X,\ell L)$. Then $P_\ell(h)\le h$.

For continuous metrics $g,h$ on $L$, we apply Reboulet's theorem
\cite[Theorem~5.1.1]{Reb21} to their graded sup norms and obtain,
in our normalization,
\[
 \lim_{\ell\to\infty}
 \RF_L(P_\ell(h),P_\ell(g))=\vol(L,g,h).
\]
Here replacing the sup norm by its lattice norm changes the weight
on $L$ by at most $(-\log|\varpi|)/\ell$, where $\varpi$ is a uniformizer.

Fix a Weil metric $p_0$ on $L$ defined by sections of $\ell_0L$.
If $\ell_0\mid\ell$, then $P_\ell(p_0)=p_0$, since the
$(\ell/\ell_0)$-th powers of the defining sections belong to the
unit lattice and give the reverse inequality.
Taking $h=p_0$ and putting $p_\ell=\max (q, P_\ell(g))$, we obtain
\[
 0\le \vol(L,g,p_\ell)\le\vol(L,g,P_\ell (g))=\vol(L,g,p_0)-\RF_L(p_0,P_\ell(g))
 \longrightarrow0
\]
by additivity, the relative Hilbert--Samuel formula and the limit above. If $q$ is a Weil metric, this maximum is again a Weil
metric.  This proved the first part of  \eqref{eq:minorant-contact}.

Put $u_\ell=g-p_\ell$, so that
$0\le u_\ell\le C:=\sup(g-q)$. On a projective model defining $g$,
choose a sufficiently ample line bundle inducing a metric $h_H$ on
$H$ such that $h_M=g+h_H$ is semipositive on $M=L+H$.
By the local Siu inequality \cite[Lemma~3.2]{BGMvol}: if $p$ is a continuous
semipositive metric on $L$ and $f=\psi_1-\psi_2$ is a difference of continuous semipositive
metrics on an ample $\BQ$-line bundle $N$, then
\[
 \int f\,\bigl(c_1(L,p)+c_1(N,\psi_1)\bigr)^d\le\vol(L,p+f,p)
   +\bigl((L+N)^d-L^d\bigr)\sup f .
\]
Note that the measure on the left is not $c_1(L,p)^d$. For rational $0<\eta<1$ we apply this with
$p=p_\ell$, $N=\eta M$, $\psi_1=\eta h_M$ and $\psi_2=\eta(p_\ell+h_H)$. Then
$f=\eta u_\ell$ and $0\le f\le\eta C$. Since $u_\ell\ge0$ and
$(\alpha_{p_\ell}+\eta\,c_1(M,h_M))^d\ge\alpha_{p_\ell}^d$, and since
$p_\ell+\eta u_\ell\le g$, we obtain
\[
 \begin{aligned}
 \eta\int u_\ell\,\alpha_{p_\ell}^d
 &\le \vol(L,p_\ell+\eta u_\ell,p_\ell)
            +\eta C\big((L+\eta M)^d-L^d\big)\\
 &\le \vol(L,g,p_\ell)+C'\eta^2,
 \end{aligned}
\]
where $C'$ depends only on $C$, $L$ and $M$, and not on $\ell$. Dividing by $\eta$ and
letting first $\ell\to\infty$ and then $\eta\to0$ proves the second part of \eqref{eq:minorant-contact}.

Over $\BC$, the envelope $p=P(g)$ is continuous; see
\cite[discussion following Lemma~7.29]{BE21}. Since $p$ and $g$
induce the same sup norms, $\vol(L,g,p)=0$. By
\cite[Proposition~1.10]{BB10}, $c_1(L,p)^d$ is supported on
$\{p=g\}$. Thus $\int(g-p)c_1(L,p)^d=0$.

We now prove  \eqref{eq:minorant-domination} over $\BC$. Suppose $g=h_M-h_H$. For $\epsilon>0$ put
\[
 h_{M,\epsilon}=\max\{h_M-\epsilon,p+h_H\},\qquad
 h_M-\epsilon\le h_{M,\epsilon}\le h_M .
\]
The two weights in the maximum are plurisubharmonic, hence so is
$h_{M,\epsilon}$. On $\{p>g-\epsilon\}$, by locality of the Bedford--Taylor
product we have
\[
 c_1(M,h_{M,\epsilon})^d
   =\bigl(c_1(L,p)+c_1(H,h_H)\bigr)^d\ge c_1(L,p)^d .
\]
Since this open set contains $\{p=g\}$ where $c_1(L, p)^d$ is supported, the inequality holds on
$X(\BC)$. Letting $\epsilon\to0$ gives \eqref{eq:minorant-domination}
by weak continuity.

It remains to prove  \eqref{eq:minorant-contact} over $\BC$. If $q<g$, then $q+\eta\le g$ for some constant $\eta>0$, hence $q+\eta\le p$.
By \hyperref[par:weil-approximation]{\S\ref*{ss:nef-bundles-classes}},
after rescaling we have Fubini--Study weights $p_\ell$ given by embeddings
with $p-\eta /\ell\le p_\ell\le p$. For a Weil weight $q\le g$
take instead $p_\ell=\max\{q,w_\ell\}$ with Weil weights $w_\ell\le p$
converging uniformly to $p$. This maximum is given on a common power
by the union of the two sets of sections. In both cases $p_\ell\to p$
uniformly, giving \eqref{eq:minorant-contact} by continuity.
\end{proof}

\subsection{The height functional}\label{ss:local-metrics}
We now define the height functional. It measures the change of the
height $I_{\bar A}(\bar L)$ when we change the metric of $L$ at one place.

For a probability measure $\mu$ on $X^{\rm an}$ and continuous
integrable metrics $h_0,h_1$ on $L$ put
$\varphi=h_1-h_0=-\log(|\cdot|_{h_1}/|\cdot|_{h_0})$.

With $\RF_L$ as in \eqref{eq:deligne-energy}, the height functional is
\begin{equation}\label{eq:H-functional}
 \Phi_\mu(h_0,h_1)=L^d\int_{X^{\rm an}}\varphi\,d\mu-\RF_L(h_0,h_1).
\end{equation}
Adding a constant $c$ to $\varphi$ adds $cL^d$ to $\RF_L$ and
leaves $\Phi_\mu$ unchanged.
When $L^d=0$, the functional is independent of $\mu$.
By the change of metric formula for the Deligne self-pairing and
additivity of logarithmic ratios, we have the cocycle identity
\[
 \Phi_\mu(h_0,h_2)=\Phi_\mu(h_0,h_1)+\Phi_\mu(h_1,h_2).
\]
Thus changing $h_0$ to any integrable reference metric adds a constant to $\Phi_\mu(h_0,\cdot)$.

\smallskip\noindent\emph{Monge--Amp\`ere functional and relative volume.}
For $L$ ample and $h_0,h_1$ semipositive, the normalized
Monge--Amp\`ere functional is
\[
 \RF_{{\rm MA},h_0}(\varphi)=\frac{\RF_L(h_0,h_1)}{L^d},
 \qquad
 \frac{\Phi_\mu(h_0,h_1)}{L^d}
 =\int\varphi\,d\mu-\RF_{{\rm MA},h_0}(\varphi).
\]
We keep $\RF_L$ without dividing by $L^d$ when the volume may vanish.
For relative volume and its relation to $\RF_L$, see
\S\ref{ss:volume-orthogonality}.

Over $K$ fix a normalized nef curve class $\bar A$ on $X$.
For any integrable adelic line bundle $\bar L$ on $X$, recall that
\begin{equation}\label{eq:H-arithmetic-deficit}
 I_{\bar A}(\bar L)=L^d(\bar A\cdot\bar L)-\frac{\bar L^{d+1}}{d+1}.
\end{equation}

At a place $v$, let $\overline{\mathcal O}_{X,v}(\varphi)$ be the
trivial line of weight $\varphi$ at $v$ and zero elsewhere. By our
\hyperref[par:notation-conventions]{normalization of absolute values},
$\widehat{\deg}\,\overline{\mathcal O}_{K,v}(c)=c$ for every constant $c$
and every place $v$. If $\varphi$
is integrable and nonnegative, the section $1$ is small, so
$\bar A\cdot\overline{\mathcal O}_{X,v}(\varphi)\ge0$ by nefness.
On a constant weight $c$ the value is $c$ by normalization. Hence
\[
 \big|\bar A\cdot\overline{\mathcal O}_{X,v}(\varphi)\big|
       \le \|\varphi\|_{\sup}.
\]
The integrable weights include smooth functions at infinity and rational
model functions at finite places. Indeed, a vertical model divisor can
be written on a common projective model as a difference of ample bundles
with the same generic restriction. At a finite place, a model function
comes from a vertical divisor on a projective model $\mathcal X'$ of
$X_{K_v}$, and after passing to a dominating model, $\mathcal X'$ is the
blow-up of $\mathcal X_0\otimes\mathcal O_{K_v}$ along an ideal $\mathcal I$
cosupported in the special fiber, for a fixed projective model
$\mathcal X_0$ of $X$ over $\mathcal O_K$. Then $\mathcal I$ contains
$\varpi^n$ for a uniformizer $\varpi$ at $v$, so it is determined modulo
$\varpi^n$ and descends to an ideal on $\mathcal X_0$ which is trivial away
from the fiber over $v$. Blowing it up gives a projective model over
$\mathcal O_K$ which agrees with $\mathcal X_0$ away from $v$, and on which
the vertical divisor defines $\overline{\mathcal O}_{X,v}(\varphi)$. A sufficiently positive common
twist from the ground field gives nef adelic factors.
By a theorem of Gubler \cite[\S A.6.2]{YZ26}, these test weights are uniformly dense in
the continuous functions. By the Riesz representation theorem, there is therefore a unique
probability measure $\mu_{\bar A,v}$ satisfying
\begin{equation*}\tag{\ref*{eq:H-arithmetic-deficit}a}\label{eq:nef-functional-local-measure}
 \bar A\cdot\overline{\mathcal O}_{X,v}(\varphi)
   =\int_{X_v^{\rm an}}\varphi\,d\mu_{\bar A,v}
\end{equation*}
for every integrable weight. At a real place we use conjugation-invariant
weights and measures on the complexification. For a product of nef
bundles this formula gives its mixed curvature measure.

We write $\Phi_v=\Phi_{\mu_{\bar A,v}}$. At a real place the logarithmic
ratio is half its complex value, and conjugate embeddings have conjugate
metrics.

Let $\bar L_0,\bar L_1$ be integrable adelic metrics on the same $L$.
Their weights differ at only finitely many places. Summing
\eqref{eq:nef-functional-local-measure} over these places and applying
the change of metric formula for the Deligne self-pairing, we obtain
\begin{equation}\label{eq:H-height-functional-variation}
 I_{\bar A}(\bar L_1)-I_{\bar A}(\bar L_0)
    =\sum_v \Phi_v(h_{0,v},h_{1,v}).
\end{equation}
When $L^d=0$, by the self-intersection formula alone we have
\begin{equation}\label{eq:height-functional-variation}
 \frac{\bar L_0^{d+1}-\bar L_1^{d+1}}{d+1}=\sum_v\Phi_v(h_{0,v},h_{1,v}).
\end{equation}

Fix a place $v$ and an integrable adelic metric $\bar L_0$.
Write $\bar L_0^v(h_v)$ for the metric obtained by replacing $h_{0,v}$
by $h_v$ and keeping $h_{0,w}$ at every $w\ne v$.

\subsection{A uniform lower bound}\label{ss:functional}
Let $L$ be nef on $X$. We vary the semipositive metrics on
$L_t=L+tH$ with $H$ ample and need a lower bound independent of
$t$ as $t\downarrow0$. When we apply this bound to the fibers of a
family in Lemma~\ref{lem:orbit-infimum}, only $L_t$ is known to be
ample on the arithmetic fibers in question. We must also allow any
finite set of places over the given place $v$. We will prove such a bound in 
Proposition \ref{prop:uniform-nef-places} using approximated orthogonality 
Lemma~\ref{lem:approximate-orthogonality}.

Assume that $X$ is smooth and geometrically integral, and that $K$
is totally complex in the number field case. Let
$\bar M=(M,h_M)$ and $\bar H=(H,h_H)$ be very ample bundles with
fixed projective embeddings. Give them the Fubini--Study metrics at
the complex places and the standard model metrics at the finite places.
For the embedding $\iota:X\hookrightarrow\BP^N_K$ given by $H$,
replace $h_H$ by $h_H+\log(N+1)$ at each complex place.
We retain the same coordinates on restriction.
Put $L=M-H$, with no nefness assumption on $L$,
and for rational $0<t\le1$ write
\[
 L_t=L+tH,\qquad \bar L_t=\bar M-(1-t)\bar H=(L_t,g_t),\qquad
 R_X=D_K+\sum_{i=0}^{d+1}\bar M^i\bar H^{d+1-i},
\]
where $d=\dim X$, $D_K=[K:\BQ]$ over number fields and $D_K=1$ over
function fields. Under finite extension we keep the original field
of constants in geometric intersections.

At a place $w$ of $K$, put $L_{t,w}=L_t|_{X_{K_w}}$. Its reference
weight is $g_{t,w}=h_{M,w}-(1-t)h_{H,w}$, where $h_{M,w},h_{H,w}$ are the weights
of $\bar M,\bar H$ at $w$. For a normalized nef curve class $\bar A$,
$\Phi_{\mu_{\bar A,w}}^{L_t}$ denotes the functional
\eqref{eq:H-functional} on $L_{t,w}$ for the probability measure
$\mu_{\bar A,w}$ of \eqref{eq:nef-functional-local-measure}.

\begin{proposition}\label{prop:uniform-nef-places}
Let $t\in(0,1]$ so that $L_t$ is ample.
Let $T$ be a finite set of places of $K$.
For continuous semipositive metrics $h_w$ on $L_{t,w}$ at $w\in T$,
\begin{equation}\label{eq:uniform-nef-places}
 \sum_{w\in T}\Phi_{\mu_{\bar A,w}}^{L_t}(g_{t,w},h_w)
 \ge -cR_X-L_t^d(\bar A\cdot\bar L_t).
\end{equation}
The constant $c>0$ depends only on $d$, the numbers of homogeneous
coordinates in the given projective embeddings for $M$ and $H$,
and the degrees $M^iH^{d-i}$ for $0\le i\le d$.
\end{proposition}
\begin{proof}
Let $S$ be any set of places of $K$, finite or infinite. We say that
an adelic line bundle $\bar Q_t=(L_t,q_t)$ is \emph{admissible for $T$} if
\[
 \begin{cases}
 q_{t,w}=g_{t,w} & \text{for } w\in S,\\
 q_{t,w}\le g_{t,w}\ \text{and }q_{t,w}\text{ is semipositive}
    & \text{for } w\notin S,
 \end{cases}
\]
and if $q_{t,w}$ is a rational model metric at every finite place
and agrees with $g_{t,w}$ at all but finitely many places. When $L_t$ is ample, such $\bar Q_t$ exist. Indeed, $g_{t,w}$ is
semipositive at all but finitely many places. At the remaining places
outside $S$, an embedding by a multiple of $L_t$ gives a Fubini--Study
or rational model weight. Subtracting a sufficiently large constant
gives a semipositive weight below $g_{t,w}$.

Let $\bar Q_t=(L_t,q_t)$ be admissible for $T$. Define $\bar P=(L_t,h)$
by taking the prescribed weights $h_w$ on $T$ and $h_w=q_{t,w}$ off
$T$. Then $\bar P$ is semipositive at every place.
By the height inequality of \hyperref[par:height-inequality]{\S\ref*{ss:nef-bundles-classes}}, $I_{\bar A}(\bar P)\ge0$.
Since $\bar L_t-\bar Q_t$ is effective, by \eqref{eq:H-height-functional-variation} we have
\[
 \begin{aligned}
 \sum_{w\in T}\Phi_{\mu_{\bar A,w}}^{L_t}(g_{t,w},h_w)
   &=I_{\bar A}(\bar P)-I_{\bar A}(\bar Q_t)\ge\frac{\bar Q_t^{d+1}}{d+1}-L_t^d(\bar A\cdot\bar L_t).
 \end{aligned}
\]
Taking the supremum over $\bar Q_t$, we obtain \eqref{eq:uniform-nef-places} by Lemma~\ref{lem:nef-completion}.
\end{proof}

We keep the notation of Proposition~\ref{prop:uniform-nef-places}
and assume that $L_t$ is ample. At a given place $w$ we omit $w$
from the notation and write $\alpha_p=c_1(L_t,p)$.

\begin{lem}\label{lem:nef-completion}
For any set $T$ of places, finite or infinite, put
\[
 J_T(t)=\sup_{\bar Q_t\ \text{admissible for }T}
                  \frac{\bar Q_t^{d+1}}{d+1}.
\]
We have
\[
                       |J_T(t)|\le cR_X .
\]
\end{lem}

\begin{proof}
Let us explain the idea. We first express $J_T(t)$ in terms of relative
volumes, and we see that it suffices to prove the lower bound for all
$T$. For $d=1$ this bound follows from the local Hodge index theorem.
For $d\ge2$ we argue by induction on $d$. We compare $J_T(t)$ with its
value at $t=1$, where $\bar L_1=\bar M$ is nef, and we bound the
variation in $t$ by an intersection number which we can compute on a
hyperplane section.

By the change of metric formula and independence of the choices
outside $T$,
\[
 J_T(t)=\frac{\bar L_t^{d+1}}{d+1}+
    \sum_{w\notin T}\ \sup_{q_w\le g_{t,w}}\RF_{L_{t,w}}(g_{t,w},q_w),
\]
where $q_w$ runs over the semipositive weights, taken to be rational
model weights at finite places.

Fix $w\notin T$ and omit $w$ from the notation. For any semipositive
metrics $p, q$ on $L_t$ with $q\le g_t$, by additivity and the
relative Hilbert--Samuel formula we have
\[
 \begin{aligned}
 \vol(L_t,g_t,p)
 &=\vol(L_t,g_t,q)+\RF_{L_t}(p,g_t)+\RF_{L_t}(g_t,q).
 \end{aligned}
\]
By monotonicity of relative volume and
Lemma~\ref{lem:approximate-orthogonality},
\[
                  \inf_{q\le g_t}\vol(L_t,g_t,q)=0.
\]
Hence
\[
 \sup_{q\le g_t}\RF_{L_t}(g_t,q)
       =\vol(L_t,g_t,p)-\RF_{L_t}(p,g_t).
\]
In particular, each supremum is finite and is zero when $g_t$ is
semipositive, as we see by taking $p=g_t$. Thus the sum is finite.

 It suffices to prove
the lower bound for all $T$. Indeed, splitting the above sum gives
\[
 J_T(t)+J_{T^c}(t)=J_\varnothing(t)+\frac{\bar L_t^{d+1}}{d+1}.
\]
For $T=\varnothing$ every admissible $\bar Q_t$ is semipositive
at all places. Applying the height inequality of \hyperref[par:height-inequality]{\S\ref*{ss:nef-bundles-classes}}
with the normalized class $\bar M^d/M^d$
and using $\bar Q_t\le\bar L_t$, we obtain
\[
 \frac{\bar Q_t^{d+1}}{d+1}
 \le \frac{L_t^d}{M^d}\bar M^d\bar Q_t
 \le \frac{L_t^d}{M^d}\bar M^d\bar L_t
 \le R_X ,
\]
since $0<L_t^d\le M^d$ and $\bar L_t=\bar M-(1-t)\bar H$.
Thus $J_\varnothing(t)\le R_X$. As $|\bar L_t^{d+1}|\le cR_X$
by multilinearity, the lower bound for $J_{T^c}(t)$ gives the upper
bound for $J_T(t)$.

We argue by induction on $d$ for the lower bound. For $d=1$, at each of the finitely many places outside $T$ where
$g_t$ is not semipositive, choose $p\le g_t$ by
\eqref{eq:minorant-contact} with $\int(g_t-p)\,\alpha_p\le\epsilon$.
For $u=p-g_t$, by the local Hodge index theorem we have
\[
 \RF_{L_t}(g_t,p)=\int u\,\alpha_p-\frac12\int u\,dd^cu
       \ge -\epsilon .
\]
Letting $\epsilon\downarrow0$ gives $J_T(t)\ge\bar L_t^2/2\ge-cR_X$.

Suppose $d\ge2$ and the assertion holds in dimension $d-1$.
Fix a rational $0<\alpha<1$ with $L_\alpha$ ample. We shall prove
$J_T(\alpha)\ge-cR_X$, that is, we construct an admissible $\bar Q_\alpha$ with
$\bar Q_\alpha^{d+1}/(d+1)\ge-cR_X$.
To construct $\bar Q_\alpha$, we start from $\bar Q_1=\bar M$, which is
admissible for $T$ since $g_1=h_M$ is semipositive at every place, and we decrease
the parameter step by step. Thus the lower bound is reduced to the following claim.

\smallskip\noindent\emph{Claim.} Let $\alpha\le t<s\le1$ be rational and put
$\delta=s-t$. For every admissible $\bar Q_s$ with $q_s=g_s$ off $S$, there is an
admissible $\bar Q_t$ with $q_t=g_t$ off $S$ such that
\begin{equation}\label{eq:nef-completion-step}
 \frac{\bar Q_t^{d+1}}{d+1}\ge\frac{\bar Q_s^{d+1}}{d+1}-cR_X\delta-C_\alpha\delta^2 ,
\end{equation}
where $C_\alpha$ does not depend on $s$, $t$ and $\bar Q_s$.

Let us first deduce the lower bound from the claim. Divide $[\alpha,1]$ into $n$ equal
intervals, and apply the claim $n$ times, starting from $\bar Q_1=\bar M$. We obtain
an admissible $\bar Q_\alpha$ with
\[
 \frac{\bar Q_\alpha^{d+1}}{d+1}
 \ge\frac{\bar M^{d+1}}{d+1}-cR_X(1-\alpha)-\frac{C_\alpha(1-\alpha)^2}{n}.
\]
Since $\bar M$ is nef, $\bar M^{d+1}\ge0$. Letting $n\to\infty$ gives
$J_T(\alpha)\ge-cR_X$. Since $\alpha$ was arbitrary, this proves the lower bound.

We prove the claim in two steps. We first compare $\bar Q_s$ with
$\bar Q_t+\delta\bar H$, which is a metrized bundle on $L_s$, and then compare
$\bar Q_t+\delta\bar H$ with $\bar Q_t$.

\smallskip\noindent\emph{Comparison of the metrics.}
First we choose a rational $0<\beta<\alpha$ with $L_\beta$ ample.
Outside $T$ choose semipositive $p_\beta\le g_\beta$, equal to
$g_\beta$ off a finite set $S$ disjoint from $T$. On $S$ take
$p_\beta<g_\beta$, Fubini--Study at complex places and a rational
model metric at finite places.
Since $g_t=g_\beta+(t-\beta)h_H$, in computing $J_T(t)$ we may take
$q_t=g_t$ off $S$ throughout this interval.

Given $\bar Q_s$ as in the claim, we choose $\bar Q_t$ with $q_t=g_t$ off $S$ as
follows. 
Put $\lambda=\delta/(s-\beta)$. At each place in $S$,
the semipositive weight $(1-\lambda)q_s+\lambda p_\beta$ is strictly
less than $g_t$.
Applying Lemma~\ref{lem:approximate-orthogonality} with this lower
bound at each such place, we may choose
$q_t\ge(1-\lambda)q_s+\lambda p_\beta$, Fubini--Study at complex
places and a semipositive rational model weight at finite places, with
\[
 \sum_{w\in S}\int(g_{t,w}-q_{t,w})\,\alpha_{q_{t,w}}^d\le\delta^2.
\]
At each place in $S$, put $u=q_s-q_t-\delta h_H$. Since
$q_s\le g_s=g_t+\delta h_H$, we have $u\le g_t-q_t$.
The choice of $q_t$ also gives
\[
 \begin{aligned}
 u&\le\lambda(q_s-p_\beta)-\delta h_H
    \le\lambda(g_s-p_\beta)-\delta h_H=\lambda(g_\beta-p_\beta)\le C_\alpha\delta,
 \end{aligned}
\]
where 
\[
 C_\alpha=\frac{1}{\alpha-\beta}
            \max_{w\in S}\|g_{\beta,w}-p_{\beta,w}\|_{\sup} ,
\]
independent of $s,t$, with $C_\alpha=0$ if $S$ is empty.
By the change of metric formula and \eqref{eq:deligne-concavity} at $q_t+\delta h_H$, after enlarging
$C_\alpha$ if necessary, we obtain
\[
 \frac{\bar Q_s^{d+1}-(\bar Q_t+\delta\bar H)^{d+1}}{d+1}
 \le\sum_{w\in S}\int u_w
       \bigl(\alpha_{q_{t,w}}+\delta c_1(H,h_{H,w})\bigr)^d
 \le C_\alpha\delta^2 .
\]
For the second inequality, put $\eta_w=c_1(H,h_{H,w})$. By the positivity of the mixed products and the two bounds for $u_w$, we have
\[
 \begin{aligned}
 \sum_{w\in S}\int u_w(\alpha_{q_{t,w}}+\delta\eta_w)^d
 &\le \sum_{w\in S}\int(g_{t,w}-q_{t,w})\,\alpha_{q_{t,w}}^d+C_\alpha\delta\sum_{w\in S}\int
   \bigl((\alpha_{q_{t,w}}+\delta\eta_w)^d-\alpha_{q_{t,w}}^d\bigr)\\
 &\le \delta^2+C_\alpha\delta\,\#S\,(L_s^d-L_t^d).
 \end{aligned}
\]

\smallskip\noindent\emph{Variation of the intersection number.}
If $\bar Q_t$ is admissible for $T$, then so is $\bar Q_t+r\bar H$
on $L_{t+r}$ for every rational $0\le r\le\delta$.
By the induction hypothesis we may apply Lemma~\ref{lem:mixed-upper-bound}
below. Thus by \eqref{eq:minorant-mixed} and polynomiality we have
\[
 \frac{(\bar Q_t+\delta\bar H)^{d+1}-\bar Q_t^{d+1}}{d+1}
 =\int_0^\delta(\bar Q_t+r\bar H)^d\bar H\,dr
 \le cR_X\delta .
\]

Adding the two estimates gives \eqref{eq:nef-completion-step}, which proves the claim.
\end{proof}

\begin{lem}\label{lem:mixed-upper-bound}
Suppose $d\ge2$ and Lemma~\ref{lem:nef-completion} holds in dimension
$d-1$ with the stated dependence of $c$. For any set $T$ of places
and every integrable $\bar Q_t=(L_t,q_t)$ with $q_{t,w}=g_{t,w}$
on $T$ and $q_{t,w}$ semipositive with $q_{t,w}\le g_{t,w}$ outside
$T$, we have
\begin{equation}\label{eq:minorant-mixed}
                         \bar Q_t^d\bar H\le cR_X .
\end{equation}
\end{lem}

\begin{proof}
By the change of metric formula, increasing the weights outside $T$
among semipositive metrics can only increase $\bar Q_t^d\bar H$,
since $\bar H$ is semipositive. Thus at complex places outside $T$
we may replace $q_{t,w}$ by the envelope of $g_{t,w}$, and at finite
places outside $T$ where $g_{t,w}$ is semipositive we may take
$q_{t,w}=g_{t,w}$. At the remaining finitely many places we approximate
$q_{t,w}$ uniformly from below by semipositive rational model metrics.
By continuity of the Deligne pairing it suffices to prove
\eqref{eq:minorant-mixed} for these choices.

Let $\ell_i=\iota^*Z_i$, where $Z_0,\ldots,Z_N$ are the homogeneous
coordinates on $\BP^N_K$. For each finite place $w$ with $q_{t,w}\ne g_{t,w}$,
choose a projective model $(\CX_w^0,\CQ_w^0)$ of $(X_{K_w},L_{t,w})$
over $\CO_{K_w}$ inducing $q_{t,w}$. Let $\CX_w$ be the closure of the
graph of $\iota_{K_w}$ in $\CX_w^0\times_{\CO_{K_w}}\BP^N_{\CO_{K_w}}$,
with projections $\pi_w$ and $\rho_w$. Then $\pi_w^*\CQ_w^0$ and
$\CH_w=\rho_w^*\CO(1)$ induce $q_{t,w}$ and $h_{H,w}$, respectively.
The sections $\ell_i$ extend to $\rho_w^*Z_i$. Pulling back the
standard surjection on $\BP^N_{\CO_{K_w}}$ gives
\[
 \CO_{\CX_w}^{\oplus(N+1)}\twoheadrightarrow\CH_w,\qquad
 e_i\longmapsto\rho_w^*Z_i .
\]

After a finite extension $K'/K$ of degree $e$, choose
\[
 \ell=\sum_{i=0}^N\zeta^{a_i}\ell_i,\qquad Y=\operatorname{div}(\ell),\qquad
 G_\ell=-\log|\ell|_{h_H} ,
\]
with $\zeta$ a root of unity, so that $Y$ is smooth and geometrically
integral and the reduction of $\ell$ vanishes identically on no component
of the special fibers of the $\CX_w$ after base change.
Indeed, choose a nonzero homogeneous polynomial $P$ vanishing on the
complement of the Bertini open in the dual space $\check \BP^N$ defined by non-vanishing of sections of $\CO (\deg P)$
on each geometric component,
and put $a_i=B^i$ for an integer
$B>\max\{1,\deg P\}$. Then $P(z^{a_0},\ldots,z^{a_N})\ne0$ as a
polynomial, since distinct monomials give distinct powers of $z$.
On each geometric component $V$ in question, $\sum_i z^{a_i}\bar\ell_i|_V$
is nonzero. Choose $\zeta$ of
prime order greater than the orders of all roots of unity among the
zeros of these polynomials and different from every positive characteristic
of the fields in question.
Then $\zeta$ retains its order under each of the required reductions.

We have $G_\ell\ge0$ at every place. Indeed, $|\ell|_{h_H}\le1$ at finite
places by the ultrametric inequality. At complex places, by the Cauchy--Schwarz
inequality we have, with ordinary moduli on the right,
\[
 |\ell|_{h_H}=\frac{\bigl|\sum_{i=0}^N\zeta^{a_i}Z_i\bigr|^2}
             {(N+1)\sum_{i=0}^N|Z_i|^2}\le1 .
\]
At a place $w$ of $K'$ write $\mu_{\bar P}$ for the measure induced
by the curve class $\bar P=\bar M^i\bar H^{d-i}$, $0\le i\le d$.
Thus
\[
 \mu_{\bar P}=c_1(M,h_{M,w})^i\,c_1(H,h_{H,w})^{d-i},\qquad
 \mu_{\bar P}(X_{K'_w}^{\an})=M^iH^{d-i}.
\]
By the intersection  formula, we have
\[
 0\le(\bar P|_Y)=e\,\bar P\cdot\bar H
       -\sum_w\int_{X_{K'_w}^{\an}}G_\ell\,d\mu_{\bar P}
       \le e\,\bar P\cdot\bar H .
\]
Thus $\sum_w\int_{X_{K'_w}^{\an}}G_\ell\,d\mu_{\bar P}\le eR_X$ and, since
$D_{K'}\le eD_K$, we have $R_Y\le eR_X$.

Applying the induction formula directly to $\bar Q_t^d$, we obtain
\[
 e\,\bar Q_t^d\bar H
 =(\bar Q_t|_Y)^d+\sum_w\int G_\ell\,\alpha_{q_{t,w}}^d
 \le(\bar Q_t|_Y)^d+ceR_X .
\]
Indeed, where $q_t=g_t$ we expand $\alpha_{g_t}^d$ as a linear
combination of the measures $\mu_{\bar P}$. Where $q_t\ne g_t$ the integral vanishes at finite
places by the choice of $\ell$. At complex places outside $T$, apply
\eqref{eq:minorant-domination} to $g_t=h_M-(1-t)h_H$. We obtain
\[
 \alpha_{q_t}^d=c_1(L_t,P(g_t))^d\le c_1(M,h_M)^d .
\]

Let $T'$ be the places of $K'$ above $T$, and write
$J_{Y,T'}(t)$ for the functional on $Y$ defined by the restricted
bundles. Since $\bar Q_t|_Y$ is admissible for $T'$, the upper bound
in dimension $d-1$ gives
\[
 (\bar Q_t|_Y)^d\le dJ_{Y,T'}(t)\le cR_Y\le ceR_X .
\]
The degrees on $Y$ are $M^iH^{d-i}$ for $0\le i\le d-1$, so the
constant has the required dependence. This proves \eqref{eq:minorant-mixed}.
\end{proof}

\section{Arithmetic families of measures}\label{sec:families}

In this section we prove Theorem~\ref{thm:main-functional}. The idea is to
apply Proposition~\ref{prop:uniform-nef-places} on the fiber over an
algebraic point of the parameter space, and to divide by the degree of
this point. In this way we bound the average of the local infima over a
Galois orbit in terms of the height of the point. To pass to the generic
fiber, we approximate a measure on the parameter space by averages of
orbits of bounded height. This measure must dominate the smooth volume
or the smooth measure class, and we construct it in
\S\ref{ss:complex-points} and \S\ref{ss:nonarchimedean} using algebraic dynamical system.

\subsection{Models and fiber measures}
\label{ss:adelic-models-approximations}\label{ss:family-critical}

Let $F/K$ be finitely generated, with $K$ algebraically closed in $F$.
We take $K$ global if $F\ne K$, and totally complex in the number
field case. Let $X$ be a smooth geometrically integral projective
variety of dimension $d$ over $F$. For $F\ne K$ choose a smooth
geometrically integral quasi-projective $K$-model $S$ of $F$.
Indeed, for $F\ne K$ the extension is regular, as recalled in
\S\ref{ss:nonarchimedean} in positive characteristic.
After shrinking $S$, we may spread out $X$ to a
smooth projective family over $S$ with geometrically integral fibers.
For $F=K$ we put $S=\Spec K$.

Fix a place $v$ of $K$ and put $E=K_v$. The $K$-embeddings
$\sigma:F\hookrightarrow E$ correspond to the $K$-generic points
$s_\sigma\in S(E)$. We use smooth volume on $S(\BC)$ at a complex
place.\phantomsection\label{par:local-haar} At a finite place, $S(E)$ is an $E$-analytic manifold but not a group,
so it carries no Haar measure. We call a measure on $S(E)$ \emph{smooth} if in every
analytic chart, an open subset of $E^m$ with $m=\dim S$, it is a continuous positive
function times the Haar measure of $E^m$. For example, for a nowhere vanishing
algebraic $m$-form $\omega$ on an affine open subset of $S$, the measure $|\omega|$ is
smooth there. Analytic coordinate changes preserve this property, and all smooth
measures have the same null sets. We call this the \emph{smooth measure class}. Only
null sets matter in the assertions on almost every embedding. For a global field $K$ we also allow finite extensions $E/K_v$
by extending the constants, as in \S\ref{ss:nonarchimedean} at a finite
place. At an archimedean place one may first pass to $K(i)$ and fix
an extension of the embedding in $\BC$. The assertion on almost every
complex embedding concerns volume on $S(\BC)$.

\begin{lem}\label{lem:polarized-arithmetic-spread}
Given finitely many projective embeddings $\iota_i: X\to \BP^{N_i}$ over $F$, there is
a flat projective model $g^c:X^c\to S^c$ with $S^c$ normal and
projective, smooth in characteristic zero, on which the given embeddings
extend to a closed immersion into the product of the projective
spaces over $S^c$. On a dense open $S$ this is the given family
with the given embeddings.
\end{lem}
\begin{proof}
Let $\iota: X\lra \BP=\prod _i\BP^{n_i}$ be the product of embeddings into the projective spaces. Over a dense open $S$
the embeddings extend, and $X$ extends a flat family $g_S: X_S\to S$ of closed subschemes of $\BP$ paratrized by $S$.
This gives a morphism from $S$ to the Hilbert scheme $\mathrm{Hilb}$ of $\BP$.
Choose a projective compactification $\bar S$ of $S$, and let $S^c$ be the closure of
the graph of this morphism in $\bar S\times\mathrm{Hilb}$. We replace $S^c$ by its
normalization, and in characteristic zero we resolve its singularities away from $S$.
Let $g^c: X^c\lra S^c$ be the pullback of the universal family to $S^c$. Its
total space is integral by flatness and integrality of the generic
fiber. 
\end{proof}

A relative class of $X/F$ may be given on a different model.
For its measures we use any representative on a projective model
$g^c:X^c\to S^c$ as in Definition~\ref{def:relative-class-generic},
shrinking $S$ so that the two families agree there. When the class
is given by a product of nef adelic bundles, pullback of the factors
to a common birational model gives the same measures on the common
open by the projection formula.

\begin{lem}\label{lem:relative-fiber-measures}
Let $g^c:X^c\to S^c$ be a flat projective model with geometrically
integral generic fiber and let $\bar A\in\wh N_1(X^c/S^c)_{\rm nef}$
be normalized.
For each place $v$ and each $s\in(S^c)_v^{\rm an}$ there is a unique
probability measure $\mu_{\bar A,s}$ on the analytic fiber such that
\[
 (T_{S^c,v}\varphi)(s)
       =\int_{(X^c)_s^{\rm an}}\varphi|_{X_s}\,d\mu_{\bar A,s}
\]
for every integrable one-place weight $\varphi$.
For every open $U\subset S^c$ and every $\varphi\in C((X_U)_v^{\rm an})$,
where $X_U=X^c\times_{S^c}U$, the function
$s\mapsto\int_{X_s^{\rm an}}\varphi\,d\mu_{\bar A,s}$ is continuous
on $U_v^{\rm an}$. The measures are compatible with
finite extension of $K$. At a real place we use conjugate measures on
conjugate fibers and an invariant measure on a real fiber. In particular,
for every $K$-embedding $\sigma:F\hookrightarrow K_v$, the measure
$\mu_{\bar A,\sigma}=\mu_{\bar A,s_\sigma}$ is a probability measure on
$X_\sigma^{\rm an}$. Two normalized nef representatives of the same
class $\bar A_U$ on $X_U/U$ induce the same measures over
$U_v^{\rm an}$. In particular, $\mu_{\bar A,\sigma}$ depends only
on the relative class of Definition~\ref{def:relative-class-generic}.
\end{lem}
\begin{proof}
Write $T_v=T_{S^c,v}$. Over a complex or nonarchimedean place $v$,
first take $a\in S(K')$ over a finite extension $K'/K$ with $X_a$
integral, and a place $w$ of $K'$ above $v$. By base change, the value of $T_v\varphi$ at
the analytic point defined by $(a,w)$ is the output weight of the
pairing on $X_a$ at $w$. We may test this weight by changing the
metric at $w$ alone, using the one-place identifications in
Definition~\ref{def:relative-nef-class}. If $\varphi\ge0$, the section
$1$ of the resulting trivial adelic bundle on $X_a$ is small, so
its image has nonnegative arithmetic degree. Only $w$ contributes to
this degree, with positive local weight. Hence $(T_v\varphi)(a)\ge0$.
These points are dense in $(S^c)_v^{\rm an}$, since the fibers are
integral over a dense open subset of $S^c$. The smooth open $S$ is
analytically dense and, in \'etale coordinates there, algebraic points
are dense over the completed algebraic closure of $K_v$.
By continuity $T_v\varphi\ge0$ everywhere.

Normalization gives $T_v((g^c)^*\psi)=\psi$ for every integrable
base weight $\psi$. In particular $T_v1=1$, so by positivity we have $\|T_v\varphi\|_{\sup}\le\|\varphi\|_{\sup}$. Smooth or model
functions are uniformly dense by \cite[\S A.6.2]{YZ26}, hence
$T_v$ extends to a positive operator on continuous functions with
the same identity on pullbacks. By the Riesz representation theorem applied to
$\varphi\mapsto(T_v\varphi)(s)$, there is a representing probability
measure on $(X^c)_v^{\rm an}$. Its pushforward is $\delta_s$, so
it is supported on the fiber over $s$. Its integrals vary
continuously because $T_v\varphi$ is continuous. Uniqueness and the
one-place base change identities give compatibility after extension.
At a real place we pass to a finite extension with a complex place
above it and apply conjugation.

For $\varphi\in C((X_U)_v^{\rm an})$ and $s_0\in U_v^{\rm an}$,
take $\chi\in C_c(U_v^{\rm an})$ equal to $1$ near $s_0$. By properness
of $g^c$, $(\chi\circ g^c)\varphi$ extends by zero to a continuous
function $\wt\varphi$ on $(X^c)_v^{\rm an}$. Near $s_0$ the fiber
integral of $\varphi$ is therefore $T_v\wt\varphi$.

Now take two representatives $\bar A_1, \bar A_2$ of the same class $\bar A_U$ on $X_U/U$. We show that their fiber
measures agree at every point of $U_v^{\rm an}$. The fiber integrals of $\varphi$ against $\mu_{\bar A_i, v}$ are
continuous on $U_v^{\rm an}$, so it suffices to check this at the algebraic points $a$ with
geometrically integral fiber, which are dense. At such a point, when $\varphi$ is a smooth
or model function, the fiber integral is the one-place pairing on $X_a$. This pairing
depends only on the class $\bar A_a$, so it is the same for both representatives. By uniform
approximation on the fiber, the integrals agree for every continuous $\varphi$. This proves
the equality of the measures. This includes every $K$-generic point $s_\sigma$, which belongs to each dense $K$-open $U$.
\end{proof}

\begin{definition}\label{def:arithmetic-family}
Fix a place $v$ of $K$ and suppose $F\ne K$. A family
$\mu_v=(\mu_\sigma)_\sigma$ of Radon probabilities on $X_\sigma^{\rm an}$,
indexed by the $K$-embeddings $\sigma:F\hookrightarrow K_v$, is an
\emph{arithmetic family of measures over $v$} if there is a normalized
nef relative curve class $\bar A$ of $X/F$ such that
\[
 \mu_\sigma=\mu_{\bar A,\sigma}\qquad\text{for every }\sigma,
\]
with $\mu_{\bar A,\sigma}$ as in Lemma~\ref{lem:relative-fiber-measures}.

For $F=K$ there is a single embedding. We use the restriction at $v$
of a normalized nef curve class $\bar A\in\wh N_1(X)_{\rm nef}$,
whose arithmetic measure $\mu_{\bar A,v}$ is given by
\eqref{eq:nef-functional-local-measure}. For global $K$ and finite $E/K_v$
we use the same terminology after the above extension of constants.
\end{definition}

\begin{lem}\label{lem:changing-projective-spread}
Suppose $F\ne K$. Let $\bar A$ be a normalized nef relative curve
class of $X/F$. Let $\wt X\to S$ be a $K$-projective model of $X/F$,
$\bar N\in\widehat{\Pic}(\wt X)_{\rm int,\BR}$, and $h_B$ a
nonnegative ample height on $S$. There are a dense $K$-open $U\subset S$,
a class $\bar A_U$ on $X_U/U$, $X_U=\wt X\times_S U$, defining $\bar A$,
and a constant $c_{\bar N}$ such that
\begin{equation}\label{eq:spread-height-comparison}
 \frac{|\bar A_a\cdot\bar N_a|}{[K(a):K_0]}
       \le c_{\bar N}(1+h_B(a)),\qquad a\in U(\bar K).
\end{equation}
Here, for absolute heights take $K_0=\BQ$ in characteristic zero and a
rational function subfield $K_0=\BF_p(t)\subset K$ in characteristic
$p$, using degrees over $\BF_p$ multiplied by $\log p$.

Moreover, we may take $\bar A_U$ to be the restriction of any prescribed normalized
nef representative of $\bar A$, after shrinking $U$. Its specialization
$\bar A_a$ is given by
\[
 \bar A_a\cdot\bar M=\widehat{\deg}\,
     \langle\bar M,\bar A_U\rangle_{\Spec K(a)},\qquad
 \bar M\in\widehat{\Pic}(X_a)_{\rm int,\BR}.
\]
\end{lem}

\begin{proof}
Choose a normalized nef representative $\bar A^c$ on $X^c/S^c$.
Let $S'$ be the normalization of the closure of the graph of
$S\dashrightarrow S^c$ and
$W$ the closure of the generic diagonal in
$X^c\times_{S^c}S'\times_S\wt X$. Then we have the following commutative diagram:
\[
\begin{tikzcd}[column sep=large]
 X^c \arrow[d] & W \arrow[l,"p"'] \arrow[r,"q"] \arrow[d] & \wt X\arrow[d]\\
 S^c & S'\arrow[l,"\alpha"']\arrow[r,"\beta"] & S .
\end{tikzcd}
\]
The projections in each row are birational. Over a dense $K$-open
$U\subset S$ the bases and the models are identified and the fibers
are geometrically integral. Thus $\bar A$ is defined over $X_U/U$
by the restriction of $\bar A^c$.

First suppose $\bar N$ is rational. Choose a nef adelic bundle
$\bar P$ on $X^c$ with $P$ ample. Since $p^*P$ is big, both
$mp^*P\pm q^*N$ are big for $m$ sufficiently large. Choose a
nonzero section $s_\pm$ of a positive multiple of each, and make them small
by fixed twists from $\Spec K$. Shrink $U$ so that both sections $s_\pm$
restrict to nonzero sections on every fiber. For $a\in U(\bar K)$
let $b=\beta^{-1}(a)$. Applying $\bar A_a$ to the two effective
bundles and using normalization and base change, we obtain
\[
 \frac{|\bar A_a\cdot\bar N_a|}{[K(a):K_0]}
 \le m\frac{\bar A_a\cdot\bar P_{\alpha(b)}}{[K(a):K_0]}+O(1)
 =m\,h_{\langle\bar P,\bar A^c\rangle}(\alpha(b))+O(1).
\]

Choose an ample height $h_H$ on $S^c$. Ample height comparison bounds
the last expression by $C(1+h_H(\alpha(b)))$. Since $\beta^*B$ is
big, a positive multiple of $r\beta^*B-\alpha^*H$ has a nonzero
section for $r$ sufficiently large. Off its zero locus the height
of this divisor is bounded below. Thus, after shrinking $U$,
\[
 h_H(\alpha(b))\le r h_B(\beta(b))+O(1)=r h_B(a)+O(1).
\]
This proves \eqref{eq:spread-height-comparison} for rational $\bar N$.
For a finite real linear combination intersect the corresponding opens
and use the triangle inequality.
\end{proof}

\subsubsection*{The Deligne line}\label{ss:family}

Let $g:X\to S$ be flat and projective of relative dimension $d$ over
a number field $K$, with $X$ integral, $S$ normal, integral and
projective, and a geometrically integral generic fiber. Let
$\bar A\in\wh N_1(X/S)_{\rm nef}$ be normalized. For an integrable
adelic line bundle $\bar L$ put
\begin{equation}\label{eq:relative-family-line}
 D_{\bar A}(\bar L)
   =-\frac1{d+1}D_g(\bar L)+L_s^d\langle\bar L,\bar A\rangle,
 \qquad D_g(\bar L)=\langle\bar L^{[d+1]}\rangle_g .
\end{equation}
Here $L_s^d$ is independent of $s$ by flatness. We write
$D_{\bar A}(L)$ for the underlying real line bundle. For a finite
extension $K'/K$ and $s\in S(K')$ with $X_s$ integral, by base change we have
\begin{equation}\label{eq:family-height-normalization}
 h_{D_{\bar A}(\bar L)}(s)
 =\frac{I_{\bar A_s}(\bar L_s)}{[K':\BQ]}
 =\frac{(d+1)L_s^d(\bar A_s\cdot\bar L_s)-\bar L_s^{d+1}}
       {(d+1)[K':\BQ]} .
\end{equation}
At a place $v$, changing the metric from $h_0$ to $h_1$ changes
the weight of $D_{\bar A}(\bar L)$ at a point $s$ with geometrically integral fiber by
$\Phi_{\mu_{\bar A,s}}(h_0|_{X_s},h_1|_{X_s})$,
by Lemma~\ref{lem:relative-fiber-measures} and the change of metric
formula for the Deligne pairing. If $L_s^d=0$ the line with its metric
is independent of $\bar A$.

\paragraph*{The envelope on the Deligne line.}
Let $g_U:X_U\to U$ be as in Definition~\ref{def:relative-class-generic}
over a number field $K$, with geometrically integral fibers of
dimension $d$. Fix a normalized globally nef class $\bar A_U$
and a line bundle $L$ which is nef on every geometric fiber.
Fix a projective compactification $X_U^c/U^c$ carrying a
representative $\bar A^c$ of $\bar A_U$ and an integrable adelic
extension $\bar L_0^c$ of $L$ with nef metrics on the analytic
fibers over $U$.
Put $\bar L_0=\bar L_0^c|_{X_U}$. By \eqref{eq:relative-family-line}
we have a reference line
\[
 \bar D_0=D_{\bar A^c}(\bar L_0^c)|_U .
\]
For $s\in U_v^{\rm an}$ write $h_{0,s}=h_{0,v}|_{X_s}$ and put
\[
 e_v(s)=\inf_{h\ {\rm nef}}\Phi_{\mu_{\bar A_U,v,s}}(h_{0,s},h),
 \qquad |\,\cdot\,|_{{\rm env},v,s}
       =e^{-e_v(s)}|\,\cdot\,|_{0,v,s}.
\]
Here $|\,\cdot\,|_{0,v,s}$ is the norm of $\bar D_0$. We take the
infimum over the continuous nef metrics on $L_s$ over the completed
residue field of $s$, with invariant metrics on real fibers.
Replacing $h_{0,s}$ by $h_{1,s}$ subtracts
$\Phi_{\mu_{\bar A_U,v,s}}(h_{0,s},h_{1,s})$ from $e_v(s)$ and
adds it to the reference weight. Thus the envelope on this line is independent
of the reference metric.

\begin{conj}\label{conj:family-envelope}
If $L_s^d>0$, suppose that there are a normalized relative class
$\bar B_U$ of finite type on $X_U/U$ and a constant $c\ge1$ such that
\[
 \mu_{\bar A_U,v,s}\le c\,\mu_{\bar B_U,v,s}
 \qquad\text{for every place $v$ and every $s\in U_v^{\rm an}$.}
\]
Then $e_v$ is finite and the envelope norms are continuous and
semipositive. They define a nef adelic real line bundle
$D_{\bar A_U}^{\rm env}(L)$ on $U$ with
\[
 h_{D_{\bar A_U}^{\rm env}(L)}(a)
   =\frac{1}{[K(a):\BQ]}\inf_{\bar L_a} I_{\bar A_a}(\bar L_a),
   \qquad a\in U(\bar K),
\]
where the infimum is over the integrable adelic structures on
$L_a$ with nef metrics at all places.
\end{conj}

The last infimum is nonnegative by the height inequality of
\hyperref[par:height-inequality]{\S\ref*{ss:nef-bundles-classes}}. As observed there, nef metrics on an ample
bundle are semipositive. Thus for $L_s$ ample, taking the supremum
of \S\ref{ss:ma-energy} over the completed residue field $\kappa(s)$, we have
\[
 e_v(s)=-L_s^d\RE_{{\rm MA},h_{0,s}}(\mu_{\bar A_U,v,s}).
\]
In Example~\ref{ex:exceptional-embedding}, $e_v(\tau)=-\infty$
although the class is globally nef. If $L_s^d=0$, the mixed top
products of two nef metrics are positive by ample perturbation and
have mass zero. Thus $e_v(s)=0$ for every measure.

\subsection{A bound on the fibers}\label{ss:fiber-bound}

In this subsection we bound the infimum of the height functional on
average over the parameter space (Lemma~\ref{lem:orbit-infimum}).
We return to $F=K(S)$ and $E=K_v$, with $K$ global and totally
complex in the number field case. At the place $v$ we use the
Fubini--Study metric over $\BC$ and the standard model metric at
a finite place.

\begin{lem}\label{lem:metric-extension}\label{lem:nonarch-metric-extension}
Let $U$ be an affine $K$-variety, $g:X_U\to U$ smooth and projective
with geometrically integral fibers, and $D$ a
$g$-ample rational line bundle. For $s\in U(E)$, every continuous
semipositive metric on $D_s$ is a uniform limit, up to constants,
of restrictions of metrics defined by projective embeddings of $X_U$
over $U$ by multiples of $D$ over $K$. For an embedding by $rD$
we divide the pullback of the standard weight by $r$.
\end{lem}
\begin{proof}
By \hyperref[par:weil-approximation]{uniform approximation}, we may
start, up to a constant, with a metric given by generating sections $\sigma_i$ of
$rD_s$. Taking all ordered products of the same length preserves
the metric after division by the degree. Thus we may take $r$ so
divisible that $rD$ gives a projective embedding over $U$ and
\[
 H^0((X_U)_E,rD)\longrightarrow H^0(X_s,rD_s)
\]
is surjective, by Serre vanishing for the ideal of $X_s$ over the
affine base $U_E$. Lift the $\sigma_i$ and approximate the lifts
on $X_s$ by sections over $K$. Indeed, global sections commute with
extension of the ground field, and in a finite linear combination
we can approximate the coefficients in $E$ by elements of $K$.

Append a fixed tuple defining an embedding over $U$, multiplied by
a sufficiently small nonzero element of $K$ at $v$. The enlarged
tuple defines a closed immersion over $U$, since projection to the
appended coordinates gives the original embedding and $g$ is proper.
With respect to a continuous reference norm, $\max_i|\sigma_i|$ has
a positive minimum on $X_s^{\an}$. Thus the new weights converge
uniformly to the given weight as the errors and the added sections
tend uniformly to zero. At a finite place small enough errors and
added sections leave the maximum unchanged.
\end{proof}

\subsubsection*{A uniform bound on the fibers}

Let $S$ be a smooth
geometrically integral $K$-variety with a normal projective
compactification $S^c$, smooth if $v$ is complex. Fix a nonnegative
ample height $h_P$ on $S^c$.

For $a\in S^c(\bar K)$ with $K_a=K(a)$ separable over $K$, write
\[
 \nu_a=\nu_{a,v}
 =\frac1{[K_a:K]}\sum_{w\mid v}[K_{a,w}:K_v]\,\delta_{a_w}
\]
for its normalized orbit measure, where $a_w\in (S^c)^{\an}_E$ is induced by $w$.
At a complex place we use the embeddings of $K_a$ extending the
chosen embedding $K\hookrightarrow\BC$.

Let $\lambda$ be a probability measure on $(S^c)^{\an}_E$ such that, for some
$H_*>0$ and every dense $K$-open $U\subset S$, $\lambda$ is a weak
limit of convex combinations of $\nu_a$ with $a\in U(\bar K)$
separable over $K$ and $h_P(a)\le H_*$. We construct such measures in
Lemmas~\ref{lem:bounded-height-volume} and~\ref{lem:nonarch-bounded-height-measure}.

Write $\xi$ for the generic point of $S$ and $X_\xi$ for the given
variety over $F=K(S)$. Let $\bar A$ be a normalized
nef relative curve class of $X_\xi/F$, and write
$\mu_s=\mu_{\bar A,s}$ on an open where $\bar A$ is defined.
On a flat projective model $g^c:X^c\to S^c$ take the two
metrized hyperplane bundles $\bar M=(M,h_M)$ and $\bar H=(H,h_H)$
of Lemma~\ref{lem:polarized-arithmetic-spread}, with the normalization
of \S\ref{ss:functional}. The two projections need be embeddings
only over a dense open of $S$. Put
\[
 \bar L=(L,h_L)=\bar M-\bar H,\qquad
 \bar L_t=(L_t,h_{L_t})=\bar L+t\bar H .
\]

\begin{lem}\label{lem:orbit-infimum}
Suppose that $L_F$, the restriction of $L$ to the generic fiber $X_\xi$, is nef. There
are nonnegative lower semicontinuous functions $G_n$ on $(S^c)^{\an}_E$, for $n\ge2$,
with the following properties. The function $G=\liminf_nG_n$ is $\lambda$-integrable.
At every $K$-generic $s\in S(E)$ we have
\[
 G_n(s)=\max\left\{0,-\inf_q
       \Phi_{\mu_s}^{L_{1/n}}(h_{L_{1/n},s},q)\right\},
\]
where $q$ runs over the continuous semipositive metrics on
$L_{1/n,s}$. In particular, for every continuous semipositive
metric $h$ on $L_s$,
\[
 \Phi_{\mu_s}^{L}(h_{L,s},h)\ge -G(s).
\]
\end{lem}
\begin{proof}
Choose a common dense open $U\subset S$ as in
Lemma~\ref{lem:changing-projective-spread}, over which $g^c$ is
smooth with geometrically integral fibers and both embeddings are
defined. 

Let $n\ge2$. Since $L_F$ is nef, $L_{1/n}$ is relatively
ample over a dense affine open $U_n\subset U$. Restrict the same
model to $U_n$. Let $\CH_n$ be the set of metrics $h$ on $L_{1/n}$ over $X_{U_n}$ of
the following form. Take an integer $r>0$ such that $rL_{1/n}$ is a line bundle, and a
projective embedding $\iota:X_{U_n}\to\BP^N_{U_n}$ over $U_n$, defined over $K$, with
$\iota^*\CO(1)=rL_{1/n}$. Then $h$ is the pullback by $\iota$ of the standard metric on
$\CO(1)$, divided by $r$. Here the standard metric is the Fubini--Study metric at a
complex place and the standard model metric at a finite place. Thus each $h\in\CH_n$
comes from an integrable adelic line bundle over $K$. By
Lemma~\ref{lem:metric-extension}, applied to $D=L_{1/n}$, the restrictions of these
metrics to a fiber $X_s$ approximate every continuous semipositive metric on $L_{1/n,s}$
uniformly, up to constants. For $h\in\CH_n$ let $\Delta_{n,h}$
be the change of weight on the Deligne line
$\langle L_{1/n}^{[d+1]}\rangle_{X_{U_n}/U_n}$ from $h_{L_{1/n}}$ to $h$.
For $s\in(U_n)^{\an}_E$ put
\[
 \Phi_{n,h}(s)=L_{1/n,s}^d\int_{X_s}(h-h_{L_{1/n}})\,d\mu_s
                  -\frac{\Delta_{n,h}(s)}{d+1},\qquad
 G_n(s)=\max\left\{0,-\inf_{h\in\CH_n}\Phi_{n,h}(s)\right\}.
\]
The integral is continuous by Lemma~\ref{lem:relative-fiber-measures}.
The metrics on $X_{U_n}$ come from integrable adelic bundles over $K$.
Thus $\Delta_{n,h}$ is continuous by \cite[Theorem~4.1.3]{YZ26}.
By base change and the change of metric formula
\cite[Theorems~4.2.3 and~4.6.2]{YZ26}, for $[\kappa(s):E]<\infty$ we have
\[
 \Delta_{n,h}(s)=(d+1)\RF_{L_{1/n,s}}(h_{L_{1/n},s},h|_{X_s}),
 \qquad
 \Phi_{n,h}(s)=\Phi^{L_{1/n}}_{\mu_s}(h_{L_{1/n},s},h|_{X_s}),
\]
where $\kappa(s)$ is the completed residue field. At a finite place
we use that $\kappa(s)$ is the completion of $K(s)$ at the given point.

Since
\[
 \left\{s\in(U_n)^{\an}_E:\inf_{h\in\CH_n}\Phi_{n,h}(s)<r\right\}
 =\bigcup_{h\in\CH_n}\{s\in(U_n)^{\an}_E:\Phi_{n,h}(s)<r\},
\]
the infimum is upper semicontinuous. Thus $G_n$ is nonnegative and
lower semicontinuous even after extension by zero to $(S^c)^{\an}_E$.

Let $a\in U_n(\bar K)$ be separable over $K$. At a place $w\mid v$
the contribution to \eqref{eq:uniform-nef-places} over $K_a$ of the
restriction of $h$ is $[K_{a,w}:K_v]\Phi_{n,h}(a_w)$. We may choose
$h$ independently at each $w$ or omit $w$, giving the term $0$ in
the maximum. Taking infima, we obtain
\[
 \int_{(S^c)^{\an}_E} G_n\,d\nu_a
   =\frac1{[K_a:K]}\sum_{w\mid v}[K_{a,w}:K_v]G_n(a_w)
   \le c(1+h_P(a)).
\]
Here $c$ is independent of $a,n$ such that 
 $a\in U(\bar K)$ we have
\begin{equation}\label{eq:nef-orbit-heights}
 \frac{R_{X_a}+|\bar A_a\cdot\bar M_a|+|\bar A_a\cdot\bar H_a|}
      {[K_a:K]}\le c(1+h_P(a)).
\end{equation}
Indeed, the degrees are constant and the heights in $R_{X_a}$ are
given by the Deligne pairings of $\bar M,\bar H$ on $S^c$.
For the last two terms use Lemma~\ref{lem:changing-projective-spread}.

For each $n$ choose convex
combinations $\lambda_{n,j}$ of such $\nu_a$ with $h_P(a)\le H_*$
converging weakly to $\lambda$ as $j\to\infty$. By the Portmanteau
theorem,
\[
 \int_{(S^c)^{\an}_E} G_n\,d\lambda\le\liminf_j\int_{(S^c)^{\an}_E} G_n\,d\lambda_{n,j}
 \le c(1+H_*).
\]
Put $G=\liminf_nG_n$. By Fatou's lemma, we have
\[
 \int_{(S^c)^{\an}_E} G\,d\lambda\le\liminf_{n\to\infty}\int_{(S^c)^{\an}_E} G_n\,d\lambda
 \le c(1+H_*).
\]

Every $K$-generic $s\in S(E)$ belongs to all $U_n(E)$. By
Lemma~\ref{lem:metric-extension}, invariance under constant rescaling
and continuity of the functional under uniform convergence of
semipositive metrics, we have
\begin{equation}\label{eq:nef-perturbation-fiber}
 G_n(s)=\max\left\{0,-\inf_q\Phi_{\mu_s}^{L_{1/n}}(h_{L_{1/n},s},q)\right\}
\end{equation}
with $q$ as in the statement. Indeed, for two such metrics $p,q$
by positivity and the masses of the mixed products we have
$|\Phi_{\mu_s}^{L_{1/n}}(p,q)|\le 2L_{1/n,s}^d\|p-q\|_{\sup}$.
For $h$ semipositive on $L_s$ take $q=h+\tfrac1n h_{H,s}$. By
multilinearity,
\[
 \Phi_{\mu_s}^{L}(h_{L,s},h)
 =\lim_{n\to\infty}\Phi_{\mu_s}^{L_{1/n}}(h_{L_{1/n},s},h+\tfrac1n h_{H,s})
 \ge\limsup_n(-G_n(s))=-G(s).
\]
\end{proof}

\subsection{Orbits at a complex place}\label{ss:complex-points}

We now construct the measure needed in \S\ref{ss:fiber-bound} at a
complex place. We first construct it on a projective space, using the
torsion points of a power of an elliptic curve. Then we pull it back to
the parameter space by finite projections.

Let $S/K$ be smooth, geometrically integral and projective, with
ample height $h_B$. Fix an embedding $K\hookrightarrow\BC$. In the
orbit measures below we take all embeddings extending it.

\begin{lem}
\label{lem:bounded-height-volume}
For every smooth positive volume form $dV$
on $S(\BC)$, there are constants $H_*,c>0$ and a probability measure
$\mu$ such that $\mu\ge c\,dV$ and $\mu$ belongs to the weak
closed convex hull of the normalized orbit measures
\[
 \nu_a=\frac1{[K(a):K]}
      \sum_{\tau:K(a)\hookrightarrow\BC}\delta_{\tau(a)},
 \qquad h_B(a)\le H_*.
\]
Moreover, $\mu$ gives zero mass to every proper closed
$K$-subvariety of $S$. For any dense $K$-open subset $U\subset S$,
the same $\mu$ belongs to the weak closed convex hull using only
points $a\in U(\bar K)$ with the same bound $h_B(a)\le H_*$.
\end{lem}
\begin{proof}
\smallskip\noindent\emph{A measure on projective space.}
For $n=\dim S>0$ choose an elliptic curve $E/K$ with origin $0$.
The quotient $E\to E/\{\pm1\}\simeq\BP^1$ and the symmetric product
$(\BP^1)^n\to\BP^n$ give a finite map $v:E^n\to\BP^n$ of degree
$\delta=2^n n!$. Multiplication by $2$ descends to an endomorphism
$\Psi$ of $\BP^n$ polarized by $\CO(1)$ with weight $4$.
Let $m$ be Haar probability on $E^n(\BC)$. Then $\lambda=v_*m$ is
the equilibrium measure of $\Psi$. For normalized Fubini--Study volume
$\Omega$, by compactness we have $v^*\Omega\le c_0m$. Since
$v_*v^*\Omega=\delta\Omega$, we obtain $\lambda\ge(\delta/c_0)\Omega$.
The inverse image of a proper algebraic subset has Haar measure zero.

The effective $K$-cycle $D_N=v_*[(E[2^N])^n]$ has degree $4^{nN}$.
Its normalized measures converge to $\lambda$, since the torsion
grids equidistribute for $m$. Every point of $D_N$ is preperiodic
under $\Psi$ and thus has canonical height zero. A Weil height $h$
of $\CO(1)$ differs from the canonical height of Call and Silverman
\cite{CS93} by a bounded function, so $h\le c_\Psi$ on all these cycles. For
the adelic construction see \cite[\S4.1]{Zh06}, \cite[\S2]{Zh95b}.
When $n=0$, the assertion holds with the point mass and we are done.

\smallskip\noindent\emph{Pullback to the parameter space.}
We pull the measures on $\BP^n$ back to $S$ by finite linear
projections. For each $x\in S(\BC)$ choose a finite $K$-projection $u:S\to\BP^n$
\'etale at $x$. The centers avoiding $S$ and the embedded tangent
space at $x$ form a nonempty open of the Grassmannian, in which
$K$-rational centers are dense. By compactness finitely many projections
$u_i$ suffice. They are flat, since source and target are smooth of the
same dimension. Put $r_i=\deg u_i$ and
$Z_{i,N}=u_i^*D_N$. Then $\deg Z_{i,N}=r_i4^{nN}$, and by ampleness
of $u_i^*\CO(1)$ each support point satisfies
$h_B(s)\le a_i h(u_i(s))+b_i\le a_i c_\Psi+b_i$. Take $H_*$ to be a
common upper bound.

For a continuous function $\varphi$ on $S(\BC)$, the fiber trace
\[
 (\operatorname{Tr}_{u_i}\varphi)(y)
 =\sum_{x\in u_i^{-1}(y)}
          \operatorname{length}_x(u_i^{-1}(y))\,\varphi(x)
\]
is continuous. Indeed, properness confines nearby fibers to disjoint
neighborhoods of the original fiber points, with constant total
multiplicities. Thus the measures of $Z_{i,N}/(r_i4^{nN})$ converge to
\[
 \mu_i=\frac1{r_i}u_i^*\lambda
      =\frac1{r_i}u_i^*(v_*m).
\]
Pullback of measures is defined by this trace. The normalized
measure of $Z_{i,N}$ is a convex combination of $\nu_a$, weighted
by cycle multiplicities and residue-field degrees.

Since $\mu_i\ge\delta(c_0r_i)^{-1}u_i^*\Omega$ and the \'etale
loci cover $S(\BC)$, the average $\mu$ of the $\mu_i$ dominates
$c\,dV$ for some $c>0$. For every proper closed $K$-subvariety $Z$,
each $u_i(Z)$ has $\lambda$-measure zero, hence $\mu(Z)=0$. The
Portmanteau theorem now allows us to discard the orbits in $S\setminus U$
and renormalize without changing the limit or increasing $H_*$.

\end{proof}

At an archimedean place of $K$ we fix $K\hookrightarrow\BC$.
The $K$-embeddings $F\hookrightarrow\BC$ correspond to the $K$-generic
points of $S(\BC)$ on the spread of \S\ref{ss:adelic-models-approximations},
as in \cite[Lemma~3.1.1 and its proof]{YZ26}. Their complement is a
countable union of proper $K$-subvarieties, hence null for smooth
volume. Two models agree on a common dense open and thus define the
same null sets.

\subsection{Non-archimedean extensions}\label{ss:nonarchimedean}

The estimate of Lemma~\ref{lem:orbit-infimum} reduces the problem
to finding a weak limit of orbits of bounded height which dominates
the smooth measure class on the parameter space. The construction is
parallel to that of \S\ref{ss:complex-points}. In place of torsion points
we use the iterated preimages of $0$ under a polynomial map.

Throughout this subsection $K$ is a global field. We use the spread of
\S\ref{ss:adelic-models-approximations} at a nonarchimedean place $v$
of $K$, with $E/K_v$ finite. In positive characteristic,
$K$ has $p$-rank one and its $p$-basis element has no $p$-th root in
$F$, since $K$ is algebraically closed in $F$. Thus $F/K$ is regular.

On a smooth geometrically integral $K$-model $S$ of $F$ we use the
smooth measure class on $S(E)$ of \hyperref[par:local-haar]{\S\ref*{ss:adelic-models-approximations}}. The complement of the $K$-generic points is
a countable union of proper subvarieties, hence null. This defines a
measure class on $K$-embeddings $F\hookrightarrow E$ independent of $S$.

\begin{lem}\label{lem:change-of-constants-local}
There is a finite extension $K'/K$ inside $E$ with completion $E$
at the induced place. Extension of constants to $K'$ identifies
the $K$-embeddings $F\hookrightarrow E$ with the $K'$-embeddings
$FK'\hookrightarrow E$ and preserves the measure class.
\end{lem}
\begin{proof}
For a separable local extension, we use polynomial
approximation and Krasner's lemma. In positive characteristic,
we first realize the maximal separable subextension $E_s/K_v$
in this way and choose a global uniformizer $u$ of $E_s$.
If $[E:E_s]=p^a$, then $E=E_s(u^{1/p^a})$, since $E_s$
has $p$-rank one. Adjoining $u^{1/p^a}$ globally therefore
realizes the remaining purely inseparable extension. For the
chosen inclusion of the enlarged field $K'$ into $E$, we have
\[
 (S\times_K K')\times_{K'}E\simeq S\times_K E.
\]
Thus the analytic parameter space and its smooth measure class
are preserved. By regularity of $F/K$, the compositum is a
field, and this change of constants preserves the embeddings
under consideration.
\end{proof}

We now prove the nonarchimedean analogue of
Lemma~\ref{lem:bounded-height-volume}. Put $E=K_v$ and let $S$ be
a smooth geometrically integral quasi-projective $K$-variety
with a normal projective compactification $S^c$, and fix an
ample height $h_B$ on $S^c$.
For $a\in S^c(\bar K)$ separable over $K$, the orbit measure
$\nu_a$ of \S\ref{ss:fiber-bound} is the pushforward
of the uniform probability measure on the embeddings
$K(a)\hookrightarrow\overline{K_v}$ extending $K\hookrightarrow K_v$.
We say that $\mu|_{S(E)}$ dominates
the smooth measure class if every Borel subset of $S(E)$ of
$\mu$-measure zero is null for this class.

\begin{lem}
\label{lem:nonarch-bounded-height-measure}
There are $H_*>0$ and a probability measure $\mu$ on $(S^c)^{\an}_E$ such that
$\mu|_{S(E)}$ dominates the smooth measure class and $\mu$ gives zero
mass to every proper closed $K$-subvariety of $S^c$.
For every dense $K$-open subset $U\subset S$, the same $\mu$ is a
weak limit of convex combinations of normalized Galois orbit
measures of points $a\in U(\bar K)$ with separable residue field
over $K$ and $h_B(a)\le H_*$.
\end{lem}
\begin{proof}
\smallskip\noindent\emph{A measure on projective space.}
We use the construction on symmetric products from
Lemma~\ref{lem:bounded-height-volume}, with $n=\dim S$.
When $n=0$, the point mass and the identity projection prove
the result. Suppose $n>0$. We choose $\varpi\in K$ that is a
uniformizer at $v$, put $q_v=\#(\CO_E/\varpi)$, and define
\[
 \psi:\BP^1\longrightarrow\BP^1,\qquad
 \psi(z)=\frac{z^{q_v}-z}{\varpi}.
\]
On each residue ball of $\CO_E$, the map $\psi$ is an
analytic bijection onto $\CO_E$, expanding distances by
$|\varpi|^{-1}$. Thus $R_N=(\psi^N)^*[0]$ consists of
$q_v^N$ simple points, one in each residue class modulo
$\varpi^N$. The associated probability measures converge to
Haar probability $m$ on $\CO_E$. This also holds in
characteristic $p$, where $\psi'(z)=-\varpi^{-1}$.
For $E=\BQ_p$, see \cite[Theorem 1 and Lemma 3]{PS19}.

Let $\sigma:(\BP^1)^n\to\operatorname{Sym}^n(\BP^1)\simeq\BP^n$
be the quotient. The product $\psi^{\times n}$ descends to an
endomorphism $\Psi$ with $\Psi^*\CO(1)\simeq\CO(q_v)$. The cycles
$D_N=\sigma_*(R_N^{\times n})$ have degree $q_v^{nN}$, and their
normalized measures converge to $\lambda_0=\sigma_*m^{\otimes n}$.
\phantomsection\label{par:haar-equilibrium}%
As in the archimedean case, $\lambda_0$ is the equilibrium measure of
$\Psi$, that is, the measure at $v$ of the normalized nef class
$\bar\CO(1)_\Psi^n$, where $\bar\CO(1)_\Psi$ is the canonical adelic metric
of \cite{Zh95b}. Indeed, let $\zeta$ be the Gauss point of the unit
disc. On each of the $q_v$ closed residue discs of radius $|\varpi|$
the map $\psi$ is an isomorphism onto the unit disc. This follows
by expanding at its center, since after rescaling the linear term
is a unit and all higher terms have norm less than one. Thus
$q_v^{-N}(\psi^N)^*[\zeta]$ is the uniform measure on the Gauss points
of the residue discs of radius $|\varpi|^N$. These measures converge
to $m$, since the discs shrink uniformly to their centers in $\CO_E$.
By uniform convergence of the iterated metrics this limit is the
equilibrium measure of $\psi$. Since
$\Psi\circ\sigma=\sigma\circ\psi^{\times n}$, the pullback
$\sigma^*\bar\CO(1)_\Psi$ is the tensor product of the pullbacks of
$\bar\CO(1)_\psi$ from the factors. Its top Monge--Amp\`ere measure is
$n!\,m^{\otimes n}$, and its image under $\sigma$, of degree $n!$, is
$n!$ times the equilibrium measure of $\Psi$. The
measure $\lambda_0$ is supported on the rational points $\BP^n(E)$, so it
is not supported on any skeleton.
The points of $D_N$ map under $\Psi^N$ to the fixed point
$\sigma(0,\ldots,0)$, so their Weil heights are uniformly bounded by
comparison with the canonical height of \cite{CS93}. Over a function field the
same comparison follows by iterating $h\circ\Psi=q_vh+O(1)$.

We next spread the limiting measure over $\BP^n(E)$ by
projective coordinate changes. Off the diagonals, the Jacobian
of $\sigma$ is the nonzero Vandermonde product
$\prod_{i<j}(z_i-z_j)$. Since the diagonals have product Haar
measure zero, $\lambda_0$ is absolutely continuous. We choose
disjoint small balls around $n$ distinct elements of $\CO_E$.
On their product, $\sigma$ is an analytic isomorphism onto a
nonempty compact open set $\Omega\subset\BP^n(E)$, and
$\lambda_0$ dominates the smooth measure class on $\Omega$.
Using density of $\operatorname{PGL}_{n+1}(K)$ in
$\operatorname{PGL}_{n+1}(E)$ and compactness, we choose
$\gamma_1,\ldots,\gamma_\ell\in\operatorname{PGL}_{n+1}(K)$
whose translates of $\Omega$ cover $\BP^n(E)$. The measure
\[
 \lambda=\frac1\ell\sum_{j=1}^{\ell}(\gamma_j)_*\lambda_0
\]
is then in the smooth measure class on $\BP^n(E)$. It is the
weak limit of the probability measures of
$(\ell q_v^{nN})^{-1}\sum_j(\gamma_j)_*D_N$. Every point
in the support of these cycles has uniformly bounded height,
since $h\circ\gamma_j=h+O(1)$ for each of the finitely many $j$.

\smallskip\noindent\emph{Pullback to the parameter space.}
As in Lemma~\ref{lem:bounded-height-volume}, a linear center
avoiding $S^c$ and the tangent space at a geometric smooth point
gives a finite generically \'etale $K$-projection
$u:S^c\to\BP^n$ of degree $\delta$.
We choose a proper closed subset
$Z\subset\BP^n$ containing the image of the non-\'etale
locus and $u(S^c\setminus S)$, and put $V=\BP^n\setminus Z$
and $U=u^{-1}(V)\subset S$.

\Needspace{10\baselineskip}
We have the Cartesian square
\[
 \begin{tikzcd}[column sep=large,row sep=large]
 U \arrow[r,hook] \arrow[d,"u|_U"']
   & S^c \arrow[d,"u"]\\
 V \arrow[r,hook] & \BP^n
 \end{tikzcd}
\]
whose left vertical map is finite \'etale of degree $\delta$.

Since $\lambda(Z(E))=0$, we may delete components in $Z$ from
the target cycles and renormalize without changing their weak
limit or the height bound on their points. We pull the remaining
cycles back through $U\to V$ and divide by $\delta$.
Height comparison for the finite map $u$ bounds the height of
every point in these pullbacks. The points of the root cycles
have separable residue fields over $K$. Products, pushforward
by $\sigma$ and the $\gamma_j$, and finite \'etale pullback
preserve separability. Hence the resulting measures are convex
combinations of the normalized orbit measures $\nu_a$.

To prove convergence on $(S^c)_E^{\an}$, let $\varphi$ be a
continuous function on this compact Berkovich space. We take
its trace on $V(E)$ with residue-field degrees and extend it
by zero on $Z(E)$. The trace is bounded by
$\delta\|\varphi\|_{\sup}$ and is continuous off the
$\lambda$-null set $Z(E)$. Its integrals therefore converge
under the weak convergence on $\BP^n(E)$. The limiting
probability measure $\mu$ is the normalized trace pullback
of $\lambda$ on $V$.

We check domination on $S(E)$ locally. For $x\in U(E)$,
by the inverse function theorem there are compact open neighborhoods
$V_x\subset U(E)$ and $W_x\subset V(E)$ on which
$u:V_x\to W_x$ is an analytic isomorphism. For a Borel
subset $W\subset V_x$, we have
\[
 \mu(W)=\frac{\lambda(u(W))}{\delta}.
\]
Thus $\mu|_{S(E)}$ dominates the smooth measure class, because
$S\setminus U$ is a proper $K$-subvariety and hence null. We regard $\mu$ as a measure on the full
Berkovich space, where it may also charge points over finite
extensions of $E$. By finiteness of $u$ and the corresponding
property of $\lambda$, every proper $K$-subvariety has
$\mu$-measure zero. We can therefore delete components outside
any prescribed dense open subset and obtain the same limit,
with the same height bound on every remaining point.

\end{proof}

\subsection{The bound at almost every embedding}\label{ss:completion}

We now complete the proof of Theorem~\ref{thm:main-functional} in three
steps. We first treat a bundle defined over $F$. Then we use the
countability of the N\'eron--Severi classes to find one exceptional set
for all nef bundles on all $X_\sigma$. Finally, we let the ample
perturbation tend to zero.

\begin{proof}[Proof of Theorem~\ref{thm:main-functional}]
Choose a normalized nef class $\bar A$ inducing $(\mu_\sigma)_\sigma$
as in Definition~\ref{def:arithmetic-family}. Put $E=K_v$.
For global $K$ we may also take a finite extension $E/K_v$. Indeed, after
extension of constants we may assume $E=K_v$ by
Lemma~\ref{lem:change-of-constants-local} at a finite place. For
$F\ne K$ normalize the new base and pull back the representative of
$\bar A$ by Definition~\ref{def:relative-nef-class}.

We shall prove the following estimate outside a single null set of
embeddings. Let $L$ be a nef rational line bundle on $X_\sigma$. Then we can choose
the following data: \begin{itemize}
\item an ample bundle $H$ with a continuous semipositive metric $h_H$;
\item 
an integrable metric $g$ on $L$ such that $g+h_H$ is semipositive; 
\item a constant $c$;
\item and positive rational numbers $t_j\downarrow0$. Put $L_j=L+t_jH$.
\end{itemize} The estimate is for some choices as above, 
\begin{equation}\label{eq:all-perturbations}
 \Phi_{\mu_\sigma}^{L_j}(g+t_jh_H,p)\ge-c
 \quad\text{for every continuous semipositive metric $p$ on $L_j$.}
\end{equation}

\smallskip\noindent\emph{A fixed bundle over $F$.}
We first prove \eqref{eq:all-perturbations} for a given nef bundle
$L$ on $X/F$, allowing the exceptional set to depend on $L$.
By homogeneity we may clear denominators. Write $L=M-H$ with
$M,H$ very ample. Fix embeddings and give $M,H$ the metrics of
\S\ref{ss:functional}. Put $g=h_M-h_H$, so $g+h_H=h_M$.
Suppose first that $F=K$. Let $t_j\downarrow0$ be any positive rational numbers.
Since $L$ is nef, each $L_j=L_{t_j}$ is ample, and its reference metric in
\S\ref{ss:functional} is $g_{t_j}=g+t_jh_H$. We apply
Proposition~\ref{prop:uniform-nef-places} with $T=\{v\}$ and $t=t_j$. It gives
\eqref{eq:all-perturbations} with the constant
\[
 c=c_0R_X+\sup_{0\le t\le1}\bigl|L_t^d\,(\bar A\cdot\bar L_t)\bigr|,
\]
where $c_0$ is the constant of Proposition~\ref{prop:uniform-nef-places}. This
supremum is finite, since $L_t^d$ and $\bar A\cdot\bar L_t$ are polynomials in $t$.

Suppose $F\ne K$. On the model of
Lemma~\ref{lem:polarized-arithmetic-spread} choose a nonnegative
ample height on $S^c$. Apply Lemma~\ref{lem:orbit-infimum} with
the measure $\lambda$ of Lemma~\ref{lem:bounded-height-volume}
at a complex place or Lemma~\ref{lem:nonarch-bounded-height-measure}
at a finite place. Then $G$ is finite almost everywhere on $S(E)$.
At a complex place we may use any smooth projective compactification
carrying the flat model and embeddings of Lemma~\ref{lem:orbit-infimum}.
For a smooth positive volume form $dV^c$ on it, $\lambda\ge c_0\,dV^c$
gives
\[
 \int G\,dV^c\le c_0^{-1}\int G\,d\lambda<\infty .
\]
For a generic $s=s_\sigma$ with $G(s)<\infty$, choose $n_j\uparrow\infty$
with $G_{n_j}(s)\le G(s)+1$. By the formula for $G_n(s)$ in
Lemma~\ref{lem:orbit-infimum}, this is \eqref{eq:all-perturbations} with $t_j=1/n_j$,
the reference metric $g+t_jh_H=h_{L_{t_j}}$ and $c=G(s)+1$. If we began with a multiple of $L$, divide the bundles
and metrics by the same integer, since $\Phi$ is homogeneous of degree $d+1$.

\phantomsection\label{par:arbitrary-bundle}
\smallskip\noindent\emph{Countably many classes.}
For each embedding $\sigma:F\hookrightarrow E$, fix an
extension $\overline F\hookrightarrow\overline E$. By
\cite[Proposition~3.1]{MP12}, extension of scalars identifies the
geometric N\'eron--Severi groups. We claim that the class of any $L$ on
$X_\sigma$ is represented by a rational line bundle $N$ over a finite
separable extension $F'/F$ contained in $E$.

Indeed, write $\alpha$ for this geometric class and choose a finite
Galois extension $D/F$ over which it is represented by a rational
line bundle. In positive characteristic one first takes a sufficiently
high $p$-power of a representative to descend through the purely
inseparable part of its field of definition, and divides its class by
the same power. Let $G$ be the image of $\operatorname{Gal}(\overline E/E)$
in $\operatorname{Gal}(D/F)$. Since $L$ is defined over $E$, $G$ fixes
$\alpha$. Thus the norm of the representative from $D$ to $F'=D^G$,
divided by $|G|$, represents $\alpha$. Moreover $F'\subset E$, since
each of its elements is separable over $E$ and fixed by the absolute
Galois group of $E$.

When $F=K$, apply
Proposition~\ref{prop:uniform-nef-places} over $F'$ at the
place induced by $E$, whose completion is still $E$. The class over
$F'$ is obtained by composing $\bar A$ with the adelic norm for the
finite flat projection $X_{F'}\to X$. The norm preserves effectivity
and takes a base line to its field norm, hence gives a normalized nef
class. At the distinguished place of local degree one a change of
weight there alone induces the original change at $v$. Thus its
measure is the prescribed one.

When $F\ne K$, the field $F$ is countable. Hence the set
\[
 \mathcal P=\bigl\{(F',N):\ F'\subset\overline F\text{ finite separable over }F,\ 
   N\text{ a nef rational line bundle on }X_{F'}\bigr\}
\]
is countable. For each pair in $\mathcal P$ we construct a null set of embeddings, and
then take the union.

Fix $(F',N)\in\mathcal P$. Let $S'$ be the normalization of $S^c$ in $F'$, with
projection $\pi:S'\to S^c$. On a dense open subset $S'_0\subset S'$ the map $\pi$ is
finite \'etale. Take a normalized nef representative of $\bar A$ on $X^c/S^c$, and
pull it back to $X^c\times_{S^c}S'$ by Definition~\ref{def:relative-nef-class}. This
gives a normalized nef relative class $\bar A'$ of $X_{F'}/F'$, since the restricted
pairings agree after base change on the inverse image of a common open.

The algebraic closure $K'$ of $K$ in $F'$ is a finite extension of $K$ inside $E$. At
each place $w$ of $K'$ induced by $E$, the completion is $E$. By base change, for every
embedding $\sigma':F'\hookrightarrow E$ over $w$ we have
\[
 \mu_{\bar A',\sigma'}=\mu_{\bar A,\sigma'|_F}
 \qquad\text{on }X_{\sigma'}=X_{\sigma'|_F}.
\]
So $\bar A'$ represents the arithmetic family indexed by the embeddings $\sigma'$.

Apply the first step to $N$ over $F'$ at $w$, with two projective embeddings fixed for
this pair. Denote the resulting function by $G_{F',N,w}$. It is finite almost
everywhere. Put
\[
 Z_{F',N,w}=\pi\bigl(\{s'\in S'_0(E):\ G_{F',N,w}(s')=+\infty\}\bigr)\subset S(E).
\]
On $S'_0(E)$ the map $\pi$ is locally an analytic isomorphism, so $Z_{F',N,w}$ is null.
The closed set $S'\setminus S'_0$ contains no generic points. Hence
\[
 Z=\bigcup_{(F',N)\in\mathcal P}\ \bigcup_{w}Z_{F',N,w}
\]
is a null set, where $w$ runs over the finitely many places of $K'$ induced by $E$.

\smallskip\noindent\emph{From $N$ to $L$.}
Let $\sigma$ be an embedding with $s_\sigma\notin Z$, and let $L$ be a nef rational line
bundle on $X_\sigma$. Choose $F',N$ and a lift $\sigma':F'\hookrightarrow E$
as above. Then $N$ is nef by numerical equivalence. Since $X_\sigma$
is smooth and geometrically integral, the numerically trivial bundle
$P=L-N_{\sigma'}$ admits a flat metric $h_P$ by
\S\ref{ss:nef-bundles-classes}. Both $\bar P$ and $-\bar P$ are locally nef.
On the ample bundles $N_{\sigma'}+tH$ and $L+tH$, translation by
$h_P$ identifies the continuous semipositive metrics. Indeed, it
preserves nefness in both directions, and on ample bundles nef
metrics are semipositive by \hyperref[par:height-inequality]{\S\ref*{ss:nef-bundles-classes}}.
Mixed products involving $\bar P$ vanish by
\S\ref{ss:nef-bundles-classes}. For an integrable $g_N$ on $N_{\sigma'}$
put $g=g_N+h_P$. Then
\[
 \Phi_{\mu_\sigma}^{L+tH}(g+t h_H,p)
 =\Phi_{\mu_{\sigma'}}^{N_{\sigma'}+tH}(g_N+t h_H,p-h_P).
\]
Taking $g_N,H,h_H$ from the first step proves
\eqref{eq:all-perturbations}, and $g+h_H$ is semipositive by the
same translation.

\smallskip\noindent\emph{Passage to the limit.}
If $h$ is a continuous nef metric on $L$, then $h+t_jh_H$ is
semipositive on $L_j$. For any integrable reference $h_0$ by the cocycle identity and multilinearity we have
\[
 \begin{aligned}
 \Phi_{\mu_\sigma}^L(h_0,h)
 &=\Phi_{\mu_\sigma}^L(h_0,g)+
    \lim_{j\to\infty}\Phi_{\mu_\sigma}^{L_j}(g+t_jh_H,h+t_jh_H)\\
 &\ge\Phi_{\mu_\sigma}^L(h_0,g)-c .
 \end{aligned}
\]
\end{proof}

\begin{remark}
For embeddings into $\BC_p$, one would need to specify a measure.
$\BC_p$ is not locally compact and has no nonzero locally finite
Radon Haar measure. A Chambert--Loir measure can be concentrated at a
nonclassical point, as for the standard metric on $\CO_{\BP^1}(1)$
and the Gauss point; see \cite[Proposition~2.1.1]{CL10}.

\end{remark}

\section{Monge--Amp\`ere energies and equations}\label{sec:calabi-yau}

In this section we study when the infimum of the height functional is
finite and when it is attained. We prove Theorem~\ref{thm:main-polarization}
in \S\S\ref{ss:ma-energy}--\ref{ss:change-polarization} and
Theorem~\ref{thm:main-calabi} in
\S\S\ref{ss:big-nef-calabi}--\ref{ss:calabi-equation}; each pair of
subsections begins with a plan of the proof. In \S\ref{ss:one-place} we
characterize arithmetic measures by the heights of sections.

We fix a continuous semipositive reference on each nef bundle under
consideration. The normalized Monge--Amp\`ere functional is used only in
positive volume. The unnormalized height functional and its value on
bounded truncations make sense also in zero volume.

\subsection{Dual energies for ample line bundles}\label{ss:ma-energy}

\smallskip\noindent\emph{Plan of the proof of Theorem~\ref{thm:main-polarization}.}
In this subsection and the next, we prove Theorem~\ref{thm:main-polarization}. The
necessity is immediate: a H\"older continuous solution gives one term in the
definition of $\Prob_{\rm h}(X)$. Also, uniqueness among continuous semipositive metrics
follows from the local Hodge index theorem of Yuan and Zhang. Thus, the content of the
theorem is the sufficiency. By positivity of mixed products, a measure in
$\Prob_{\rm h}(X)$ is dominated by a constant multiple of one Monge--Amp\`ere measure
$\nu$ of a H\"older continuous metric on $L$. We must show that this domination is
inherited by the solution. Over $\BC$ this is the theorem of Demailly, Dinew, Guedj,
Pham Hoang Hiep, Ko\l odziej and Zeriahi.

 In this subsection we recall the
Monge--Amp\`ere functional and its Legendre dual, and introduce the super dual
energy, in which the functional is replaced by $\sup\varphi$.
Proposition~\ref{prop:uniform-integrability} computes the super dual energy by
sections and shows that its finiteness depends neither on the reference metric nor
on the ample bundle. Proposition~\ref{prop:MA-local-energy} shows that measures
dominated by mixed Monge--Amp\`ere measures, in particular H\"older measures, have
finite super dual energy, and hence finite dual energy. We also bound the dual
energy of arithmetic measures by heights
(Proposition~\ref{prop:nef-measure-finite-functional}).

In \S\ref{ss:change-polarization} we consider the energy gap
$\RJ_\mu(b)=\RE_{{\rm MA},L}(\mu)-\RF_{{\rm MA},L}(b)+\int b\,d\mu\ge0$ and choose
normalized Weil weights $b_n$ with $\RJ_\mu(b_n)\le q^{-\alpha n}$, where $\alpha$
is the H\"older exponent of $\nu$. We regularize $b_n$ on balls of radius $q^{-n}$
(Lemma~\ref{lem:pol-taylor}). Since $\mu\le C_0\nu$, this changes the energy gap by
at most a constant multiple of $q^{-\alpha n}$ (Lemma~\ref{lem:pol-loss}). The
H\"older estimate of Boucksom and Jonsson, which bounds the difference of two
weights by a power of their energy gaps, then shows that the regularized weights
converge uniformly to a H\"older continuous weight $u$
(Lemma~\ref{lem:pol-limit}). Since the energy gaps tend to zero, the
Monge--Amp\`ere measures converge to $\mu$, and $\mathrm{MA}_L(u)=\mu$. This argument
uses neither compactness nor continuity of envelopes, so the local hypotheses are
not needed. For a measure supported on the skeleton of a regular model with simple
normal crossings, the regularization does not change the weights on the skeleton,
and the same argument gives H\"older continuous solutions
(Corollary~\ref{cor:skeletal-holder}). These solutions are the starting point of
the proof of Theorem~\ref{thm:main-calabi}.

We now recall the Monge--Amp\`ere functional and its Legendre dual, as
in the variational approach of Berman, Boucksom, Guedj and Zeriahi
\cite{BBGZ13} over $\BC$ and of Boucksom, Favre and Jonsson \cite{BFJ15} in
the nonarchimedean setting. Let $F=\BC$, or let $F$ be a complete
discretely valued field. Let $X$
be a geometrically integral projective variety of dimension $d$ over
$F$, let $L$ be an ample line bundle on $X$, and fix a continuous
semipositive reference metric $h_0$ on $L$. For a continuous
semipositive metric $h=e^{-\varphi}h_0$, that is,
$\varphi=-\log(|\cdot|_h/|\cdot|_{h_0})$, we write
$\alpha_0=c_1(L,h_0)$ and $\alpha_\varphi=c_1(L,h)$. The normalized
Monge--Amp\`ere measure is $\mathrm{MA}_L(\varphi)=\alpha_\varphi^d/L^d$.
With the notation of \eqref{eq:deligne-energy}, the normalized
\emph{Monge--Amp\`ere functional} and its Legendre dual, the
\emph{Monge--Amp\`ere dual energy}, are defined as 
\[
 \RF_{{\rm MA},h_0}(\varphi)=\frac{\RF_L(h_0,h)}{L^d},
 \qquad
 \RE_{{\rm MA},h_0}(\mu)=\sup_{\varphi}\left(\RF_{{\rm MA},h_0}(\varphi)-\int_{X^{\rm an}}\varphi\,d\mu\right),
\]
where the supremum runs over these semipositive weights. We say that a
Radon probability measure $\mu$ has \emph{finite Monge--Amp\`ere dual energy} if
$\RE_{{\rm MA},h_0}(\mu)<\infty$. Changing $h_0$ changes $\RE_{{\rm MA},h_0}(\mu)$ by at
most a constant, so this condition depends only on $L$.
In the nonarchimedean case, if $h_0$ is a semipositive model metric,
then by \hyperref[par:weil-approximation]{uniform approximation} and
\cite[(2.2) and Example~2.13]{BJ25}, $\RE_{{\rm MA},h_0}(\mu)$ agrees
with $J_\omega(\mu)$ of Boucksom and Jonsson for $\omega=c_1(L,h_0)$.

Replacing the Monge--Amp\`ere functional $\RF_{{\rm MA},h_0}(\varphi)$
by $\sup\varphi$ gives the \emph{super dual energy}
\[
  \RE_{\sup,h_0}(\mu):=\sup_\varphi\Bigl(\sup\varphi-\int_{X^{\rm an}}\varphi\,d\mu\Bigr)
 \ \in[0,+\infty],
\]
where $e^{-\varphi}h_0$ runs over the continuous semipositive metrics on
$L$. Since $\RF_{{\rm MA},h_0}(\varphi)\le\sup\varphi$, we have
$\RE_{{\rm MA},h_0}(\mu)\le \RE_{\sup,h_0}(\mu)$.
At a real place, for an invariant reference metric and measure, we
define each dual energy to be one half of the corresponding energy
on the complexification. The real weight is one half of the complex
weight, and both give the same curvature. For the Monge--Amp\`ere
dual energy, averaging a complex weight with its conjugate preserves its
integral and increases its energy by concavity, so invariant tests suffice.

We test the super dual energy on sections. For $0\ne s\in H^0(X,mL)$
we define the \emph{local deviation} by
\[
 D_\mu(s)=\frac1m\Bigl(\log\|s\|_{mh_0,\sup}-\int_{X^{\rm an}}\log|s|_{mh_0}\,d\mu\Bigr)
 \ \in[0,+\infty].
\]
It is unchanged if $s$ is replaced by a power $s^k\in H^0(X,kmL)$.

\begin{proposition}\label{prop:uniform-integrability}
Let $\mu$ be a Radon probability
measure on $X^{\rm an}$. Then
$$
\RE_{\sup,h_0}(\mu)=\sup_{m\ge1}\ \sup_{0\ne s\in H^0(X,mL)}D_\mu(s).
$$
Moreover, finiteness of $\RE_{\sup,h_0}(\mu)$ depends neither on the continuous
semipositive metric $h_0$ nor on the ample line bundle $L$.
\end{proposition}

\begin{proof}
Write $D^\sharp$ for the right side. We first show $D^\sharp\le
\RE_{\sup,h_0}(\mu)$. Let $s$ be a nonzero section of $mL$. The weight
$\varphi_s=\frac1m\bigl(\log|s|_{mh_0}-\log\|s\|_{mh_0,\sup}\bigr)$ has
supremum zero, and $D_\mu(s)=\int(-\varphi_s)\,d\mu$. For $t>0$ the
truncation $\max\{\varphi_s,-t\}$ has supremum zero, and it is continuous,
since the constant $-t$ removes the poles of $\varphi_s$ along the zeros of
$s$. It is also semipositive.  By monotone
convergence as $t\to\infty$, we obtain
$D_\mu(s)\le\RE_{\sup,h_0}(\mu)$.

Conversely, we may assume that $D^\sharp$ is finite, so that
$D_\mu(s)\le D^\sharp$ for all $s$. Let $e^{-\varphi}h_0$
be continuous and semipositive with $\sup\varphi=0$. The
metric $e^{-\varphi}h_0$ is a uniform limit of Weil metrics. Up to an additive constant, the weight of
such a metric is $\psi=\frac1m\log\max_i|s_i|_{mh_0}$ for nonzero sections
$s_1,\ldots,s_N$ of $mL$. Choose $i_0$ with $\|s_{i_0}\|_{\sup}$ maximal. Then
$\psi\ge\frac1m\log|s_{i_0}|$ and $\sup\psi=\frac1m\log\|s_{i_0}\|_{\sup}$, so
\[
 \int(\sup\psi-\psi)\,d\mu\le D_\mu(s_{i_0})\le D^\sharp.
\]
The left sides converge to $\int(-\varphi)\,d\mu$, since
the suprema converge under uniform convergence. Hence
$\RE_{\sup,h_0}(\mu)\le D^\sharp$.

Finally, a bounded change $h_0'=e^{-u}h_0$ of the reference metric
changes $\RE_{\sup,h_0}(\mu)$ by at most $2\|u\|_{\sup}$. If $L'$ is another ample line
bundle, choose $k$ such that $kL-L'$ is ample, with a semipositive
metric $h_{kL-L'}$, and give $L$ the reference metric
$h_0=(h_0'\otimes h_{kL-L'})^{1/k}$. If $e^{-\varphi'}h'_0$ is semipositive, so is
$e^{-\varphi'/k}h_0$, and therefore $\RE_{\sup,h'_0}(\mu)\le k\,\RE_{\sup,h_0}(\mu)$. By
symmetry, finiteness does not depend on $L$.
\end{proof}

\phantomsection\label{par:submean-bound}
Suppose that $F$ is discretely valued and that $h_0$ is a semipositive model metric.
Then the Monge--Amp\`ere measure $\mathrm{MA}_L(0)$ of the reference metric has finite
super dual energy. In other words, there is a constant $T$ such that
\begin{equation}\label{eq:submean}
 \sup\varphi-\int_{X^{\rm an}}\varphi\,d\mathrm{MA}_L(0)\le T
\end{equation}
for every weight $\varphi$ of a continuous semipositive metric $e^{-\varphi}h_0$. This is
the submean inequality of Boucksom and Jonsson \cite[(1.20)--(1.21) and
Theorem~1.26]{BJ25}, combined with \hyperref[par:weil-approximation]{uniform
approximation}; both sides of \eqref{eq:submean} change by at most
$2\|\varphi-\varphi'\|_{\sup}$ when $\varphi$ is replaced by $\varphi'$.

It follows from \eqref{eq:submean} that $\RE_{\sup,h_0}(\delta_x)<\infty$ for every divisorial
point $x$. Indeed, choose a projective model realizing $x$ and a
relatively ample line bundle on it inducing $(B,h_B)$ on $X$.
The measure $\rho=c_1(B,h_B)^d/B^d$ gives positive mass to $x$,
since the degree on the corresponding component is positive. Thus
\[
 \rho(\{x\})\,\RE_{\sup,h_B}(\delta_x)
 \le\RE_{\sup,h_B}(\rho)<\infty .
\]
Now apply Proposition~\ref{prop:uniform-integrability} to change
the polarization.

\phantomsection\label{par:finite-functional-metrics}
Let $h=e^{-\varphi}h_0$ be a possibly singular metric on $L$
with $\varphi\not\equiv-\infty$. We call $h$ \emph{semipositive},
or $\varphi$ \emph{$\alpha_0$-plurisubharmonic}, if its local weights
are plurisubharmonic over $\BC$, or, in the nonarchimedean case,
if they are the pointwise decreasing limits of the weights of a
sequence of semipositive model metrics on $L$; see
\cite[Definition~2.7 and Proposition~2.10]{Wu26}. We put
$\RF_{{\rm MA},h_0}(\varphi)=\inf_{\psi\ge\varphi}\RF_{{\rm MA},h_0}(\psi)$, where
$e^{-\psi}h_0$ runs over the continuous semipositive metrics on $L$ with
$\psi\ge\varphi$. We write $h\in\CE^1(L)$ if
$\RF_{{\rm MA},h_0}(\varphi)>-\infty$. This condition does not depend on the
continuous semipositive reference metric $h_0$.

\subsubsection*{Arithmetic bounds for the Monge--Amp\`ere dual energy}\phantomsection\label{ss:arithmetic-dual-energy}

\begin{proposition}\label{prop:nef-measure-finite-functional}
Let $K$ be a number field or the function field of a regular integral
projective curve over a field $k$. Let $X_K$ be a geometrically integral
projective variety of dimension $d$ over $K$, and let
$\bar A\in\widehat N_1(X_K)_{\rm nef}$ be normalized. Let $\bar L_0$
be a nef adelic structure on an ample line bundle $L$ on $X_K$, and let
$v$ be a place of $K$. Then, with $h_0=h_{0,v}$,
\[
 \RE_{{\rm MA},h_0}(\mu_{\bar A,v})\le
       \frac{I_{\bar A}(\bar L_0)}{L^d}.
\]
\end{proposition}

\begin{proof}
Let $h=e^{-\varphi}h_0$ be a continuous semipositive metric on $L_v$,
invariant under conjugation at a real place. Replacing $h_0$ by $h$ at
$v$ gives an adelic bundle $\bar L_0^v(h)$ semipositive at every place.
By \eqref{eq:H-height-functional-variation} and
the height inequality of \hyperref[par:height-inequality]{\S\ref*{ss:nef-bundles-classes}},
\[
 \begin{aligned}
 L^d\left(\RF_{{\rm MA},h_0}(\varphi)
            -\int\varphi\,d\mu_{\bar A,v}\right)
 &=-\Phi_v(h_0,h)\\
 &=I_{\bar A}(\bar L_0)-I_{\bar A}(\bar L_0^v(h))
 \le I_{\bar A}(\bar L_0).
 \end{aligned}
\]
Taking the supremum proves the assertion.
\end{proof}

\phantomsection\label{par:ma-polarization}
Boucksom and Jonsson \cite[Theorem~3.1]{BJ25} prove that on an
irreducible projective Berkovich space or a smooth connected complex
projective variety the finiteness of the Monge--Amp\`ere dual energy
is independent of the ample polarization. Under these hypotheses
$\mu_{\bar A,v}$ has finite Monge--Amp\`ere dual energy for every ample line bundle $M$ on
$X_v$, even when $M$ is defined only over $K_v$.

\subsubsection*{Measures of finite super dual energy}

\begin{prop}\label{prop:MA-local-energy}
Let $X$ be a smooth geometrically integral projective variety of dimension
$d$ over $\BC$ or a complete discretely valued field. Let $\rho$ be a
finite nonnegative linear combination of measures
$\pi_*(c_1(\bar B_1)\cdots c_1(\bar B_d))$, where $\pi:Y\to X$ is
projective and birational and the $\bar B_i$ are nef rational line bundles
on $Y$ with continuous semipositive metrics. Let $h_0$ be a continuous
semipositive metric on an ample line bundle $M$ on $X$. Then there is a
constant $C_{\rho,h_0}$ such that
\[
 \int_{X^{\rm an}}(-\varphi)\,d\rho\le C_{\rho,h_0}
\]
for every continuous weight $\varphi$ with $\sup\varphi=0$ for which
$e^{-\varphi}h_0$ is semipositive. In particular, every Radon probability
measure $\mu$ with $\mu\le c\rho$ for some $c>0$ has finite super dual
energy.
\end{prop}

\begin{proof}
\phantomsection\label{par:local-finite-type-integral}
The argument at the end of the proof of
Proposition~\ref{prop:uniform-integrability} applies to finite positive
measures, so a change of $M$ or of $h_0$ does not affect the existence of
such a constant. We may therefore assume that $h_0$ is
smooth and positive over $\BC$, and a semipositive model metric over a
discretely valued field.

First suppose $\rho=\pi_*c_1(\bar B)^d$ with
$\bar B=\pi^*(M,h_0)+\bar N$, where $N$ is an ample line bundle on $Y$ with a smooth
positive metric over $\BC$ or a semipositive model metric at a
nonarchimedean place. Over $\BC$ suppose also that $Y$ is smooth.
Put $\theta_0=c_1(\bar B)$ and $u=\varphi\circ\pi$. Then
\[
 \sup_Y u=0,\qquad
 \theta_0+dd^cu=\pi^*(c_1(M,h_0)+dd^c\varphi)+c_1(\bar N)\ge0 .
\]
Over $\BC$ the normalized $\theta_0$-plurisubharmonic weights form
a compact set in $L^1(Y,\theta_0^d)$ by \cite[Proposition~1.7]{GZ05}.
At a nonarchimedean place, writing $\bar B=(B,h_B)$, by the \hyperref[par:submean-bound]{submean inequality} on $Y$ we have
\[
 \int_Y(-u)\,\theta_0^d
 \le B^d\,\RE_{\sup,h_B}(\theta_0^d/B^d)<\infty .
\]
Thus in either case $\int_X(-\varphi)\,d\rho$ is bounded independently of
$\varphi$.

\smallskip\noindent\emph{The general case.}
Since $-\varphi\ge0$ and $\rho$ is a nonnegative linear combination of
measures $\pi_*\nu$, it suffices to bound $\int_X(-\varphi)\,d(\pi_*\nu)$
for each term. So let $\nu=c_1(\bar B_1)\cdots c_1(\bar B_d)$ on $Y$.
Expanding $c_1(\sum_i\bar B_i)^d$ shows $d!\,\nu\le c_1(\sum_i\bar B_i)^d$,
so we may assume $\nu=c_1(\bar B)^d$ for one nef $\bar B$. 

Over $\BC$ we
may first resolve $Y$ and pull $\bar B$ back, by the projection formula.
Choose an ample line bundle $Q$ on $Y$ such that $Q-B$ and $Q-\pi^*M$
are ample, with smooth positive metrics over $\BC$ or semipositive model
metrics in the nonarchimedean case. Tensoring them with $\bar B$ and with
$\pi^*(M,h_0)$ gives metrics $g$ and $g_0$ on $Q$, and we put
$\theta=c_1(Q,g)$, $\theta_0=c_1(Q,g_0)$ and $g=e^{-\psi}g_0$, with
$\psi$ bounded. Then $\nu\le\theta^d$ by positivity of mixed products,
and $\theta_0^d$ is as in the special case. 

Writing
$dd^c(\varphi\circ\pi)=(\theta_0+dd^c(\varphi\circ\pi))-\theta_0$ as a
difference of two positive currents whose products have mass $Q^d$, we obtain
\[
 \left|\int_Y(\varphi\circ\pi)(\theta^d-\theta_0^d)\right|
 \le 2d\,\|\psi\|_{\sup}\, Q^d .
\]
Here, the second inequality is obtain by expanding
$\theta^d-\theta_0^d$ and integrating by parts, each term becomes the
integral of $\psi\,dd^c(\varphi\circ\pi)$ against some
$\theta^i\theta_0^{d-1-i}$. 
Together with the special case, this bounds
$\int_X(-\varphi)\,d(\pi_*\nu)$ independently of $\varphi$. Adding these
bounds gives $C_{\rho,h_0}$.

\phantomsection\label{par:dominated-weight-bound}
Finally, let $\mu\le c\rho$ be a probability measure. Since $-\varphi\ge0$,
\[
 \int(-\varphi)\,d\mu\le c\int(-\varphi)\,d\rho\le c\,C_{\rho,h_0},
\]
that is, $\RE_{\sup,h_0}(\mu)\le c\,C_{\rho,h_0}$.
\end{proof}

\subsection{Monge--Amp\`ere equations for ample line bundles}\label{ss:change-polarization}

Let $X,L$ be as in Theorem~\ref{thm:main-polarization} and let $F$
be the ground field. Over $\BC$ we take a smooth positive reference
$h_{L,0}$ and use the
usual H\"older condition on local weights. In the
nonarchimedean case put $\BC_F=\widehat{\overline F}$ and let $\rho$ be
the chordal distance of a projective embedding. For lifts of maximum
norm one, $\rho([z],[z'])=\max_{i,j}|z_i z'_j-z_j z'_i|$. We call
$h_L=e^{-\varphi}h_{L,0}$ \emph{H\"older continuous} if it is continuous on
$X^{\rm an}$ and
\[
 |\varphi(x)-\varphi(y)|\le C\rho(x,y)^\alpha
 \qquad(x,y\in X(\BC_F))
\]
for some $\alpha>0$, where $h_{L,0}$ is the standard model metric from
an embedding by a multiple of $L$. The definition is independent
of the embeddings. On bounded affine charts the coordinate changes are
locally quotients of polynomials. By compactness of $X^{\rm an}$ we may
use finitely many such expressions with denominators bounded away from
zero. This gives uniform Lipschitz bounds in both directions on small
balls. In common frames the differences of the reference weights are
constant on all sufficiently small balls.

\begin{example*}[Polarized dynamical systems]
Let $f:X\to X$ be an endomorphism and fix an isomorphism
$f^*L\simeq L^{\otimes m}$ with $L$ ample and $m>1$. Write the canonical
metric as $h_{L,f}=e^{-\varphi}h_{L,0}$. For any ample $M$ on $X$ the
equilibrium measure satisfies
\[
 \mu_f=\mathrm{MA}_L(\varphi)\in\CM_{\rm h}(M).
\]
Indeed, write $(f^*h_{L,0})^{1/m}=e^{-u}h_{L,0}$. By Tate's limiting
argument \cite[Theorem~2.2]{Zh95b},
\[
 h_{L,f}=\lim_{n\to\infty}\bigl((f^n)^*h_{L,0}\bigr)^{1/m^n}
        =e^{-\varphi}h_{L,0},\qquad
 \varphi=\sum_{n\ge0}m^{-n}u\circ f^n.
\]
The limit is uniform, so $h_{L,f}$ is semipositive. Both $f$ and $u$
are Lipschitz for the chordal distance $\rho$, by smoothness over $\BC$
and by the argument on affine charts above in the nonarchimedean case.
Let $A\ge1$ and $C$ be Lipschitz constants for $f$ and $u$, respectively.
Choose $0<\alpha\le1$ with $A^\alpha<m$. Since $\rho\le1$, we have
\[
 |\varphi(x)-\varphi(y)|\le C\rho(x,y)^\alpha
 \sum_{n\ge0}\left(\frac{A^\alpha}{m}\right)^n
 =\frac{C\rho(x,y)^\alpha}{1-A^\alpha/m}.
\]
Thus $\mu_f\in\CM_{\rm h}(L)$, and the assertion follows from
Theorem~\ref{thm:main-polarization}.
\end{example*}

\begin{conj}[Equivalent form]\label{conj:continuous-polarization}
Fix an ample line bundle $L$ on $X$. For Radon probability measures
$\mu,\nu$ on $X^{\rm an}$ we have
\[
 \mu\le C\nu,\qquad C>0,\qquad \nu\in\CM_{\rm c}(L)
 \quad\Longrightarrow\quad \mu\in\CM_{\rm c}(L).
\]
\end{conj}

The \hyperref[par:continuous-mixed]{equality $\CM_{\rm c}(L)=\Prob_{\rm c}(X)$}
implies this assertion since $\Prob_{\rm c}(X)$ is stable under domination.
Conversely, assume the assertion for this fixed $L$. For
$\mu\in\Prob_{\rm c}(X)$ choose $\lambda_i$ and $\bar L_{ij}$ as in
the definition. Choose $m$ sufficiently large that
$H=mL-\sum_{i,j}L_{ij}$ is ample. Give $H$ a continuous semipositive
metric. Then
\[
 \bar L'=\frac1m\Bigl(\bar H+\sum_{i,j}\bar L_{ij}\Bigr)
\]
is a continuous semipositive metrization of $L$. By positivity,
\[
 c_1(\bar L')^d\ge\frac{d!}{m^d}\sum_i
 c_1(\bar L_{i1})\cdots c_1(\bar L_{id}).
\]
Hence
\[
 \mu\le C\frac{c_1(\bar L')^d}{L^d},\qquad
 C=\frac{m^d L^d}{d!}\max_i\lambda_i.
\]
The assumed domination property gives $\mu\in\CM_{\rm c}(L)$.
For the reverse inclusion, given $\mu\in\CM_{\rm c}(L)$, take $r=1$,
$\lambda_1=1/L^d$ and all $\bar L_{1j}$ equal to the metrized bundle
giving $\mu$.

\subsubsection*{Proof of Theorem~\ref{thm:main-polarization}}

Uniqueness holds among all continuous semipositive
metrics by the local Hodge index theorem. Indeed, if $h_1,h_2$ are two
such metrics on $L$ with the same Monge--Amp\`ere measure, then
\[
 \int_{X^{\rm an}}(h_1-h_2)\bigl(c_1(L,h_1)^d-c_1(L,h_2)^d\bigr)=0.
\]
This identity is preserved by base change to the completed algebraic
closure; see
\cite[Proposition~8.3(iv) and Theorem~8.4]{BE21}. Thus $h_1-h_2$
is constant by \cite[Theorem~2.1 and proof of Corollary~2.2]{YZ17}.

As above, $\CM_{\rm h}(L)\subseteq\Prob_{\rm h}(X)$.
We prove the reverse inclusion.
For $\mu\in\Prob_{\rm h}(X)$ choose $\lambda_i,\bar L_{ij}$ as in the
definition. Choose $k$ so that $H=kL-\sum_{i,j}L_{ij}$ is ample and
give $H$ a H\"older continuous semipositive metric. As in the argument
following Conjecture~\ref{conj:continuous-polarization}, $\mu$ is dominated by a
constant multiple of the normalized measure of
$(\bar H+\sum_{i,j}\bar L_{ij})/k$ on $L$. Thus it suffices to prove
\[
 \mu\le C_0\nu,\quad C_0>0,\quad \nu\in\CM_{\rm h}(L)
 \quad\Longrightarrow\quad \mu\in\CM_{\rm h}(L).
\]

Over $\BC$, if $\psi$ is a local weight of the metric giving $\nu$,
then
\[
 (L^d)\mu\le C_0(dd^c\psi)^d
       =\bigl(dd^c(C_0^{1/d}\psi)\bigr)^d .
\]
The assertion follows from the theorem of Demailly, Dinew, Guedj,
Pham Hoang Hiep, Ko\l odziej and Zeriahi \cite[Theorem~4.3]{DDGHKZ14}.

\subsubsection*{The nonarchimedean case}

We do not need the local hypotheses here. For a uniformizer
$\varpi$ of $F$, write $|\varpi|=q^{-1}$ with $q>1$.
Replacing $L$ by a multiple preserves its normalized measures. We may
therefore assume that $L$ gives a projectively normal embedding
$\iota:X\hookrightarrow\BP_F^N$ with $\iota^*\CO(1)=L$. Let $h_{L,0}$
and $\rho$ be the induced model metric and chordal distance.
Let $Z_0,\ldots,Z_N$ be the coordinate sections of $L$. For a point
$x=[x_0:\cdots:x_N]$ of $X(\BC_F)$ we have
\[
 |Z_i(x)|_{h_{L,0}}=\frac{|x_i|}{\max_{0\le j\le N}|x_j|},\qquad
 \text{hence}\quad \max_{0\le i\le N}|Z_i|_{h_{L,0}}=1
\]
on $X(\BC_F)$, and by density on $X^{\an}$.
For vectors $z,z'\in\BC_F^{N+1}$ we write
\[
 |z|=\max_{0\le i\le N}|z_i|,\qquad
 |z\wedge z'|=\max_{i,j}|z_iz_j'-z_jz_i'|.
\]
If $|z|=|z'|=1$, then $\rho([z],[z'])=|z\wedge z'|$.
Write $\nu=\mathrm{MA}_L(v)$ for a H\"older continuous semipositive
weight $v$ on $L$ of exponent $\alpha>0$.

Let us explain the strategy. For each $n$ we choose a Weil weight $b_n$
which almost attains the supremum defining
$\RE_{{\rm MA},h_{L,0}}(\mu)$, and we replace it by a regularization
$A_nb_n$, which is controlled on balls of radius $q^{-n}$
(Lemma~\ref{lem:pol-taylor}). Since $\nu$ is a H\"older measure, this
changes the integral against $\mu$ by at most a constant multiple of
$q^{-\alpha n}$ (Lemma~\ref{lem:pol-loss}). By the H\"older estimates of
Boucksom and Jonsson, the weights $A_nb_n$ then converge uniformly to a
H\"older continuous weight (Lemma~\ref{lem:pol-limit}).

We call a function $b$ on $X^{\an}$ a \emph{Weil weight relative to
$h_{L,0}$} if $e^{-b}h_{L,0}$ is a Weil metric in the sense of
\hyperref[par:weil-metrics]{\S\ref*{ss:nef-bundles-classes}}.
We call $b$ \emph{normalized} if $\sup_X b=0$. In this case there
are sections $s_0,\ldots,s_r$ generating $\ell L$ for some $\ell\ge1$
such that
\begin{equation}\label{eq:pol-weil}
 b(x)=\frac1\ell\log\max_i |s_i(x)|_{h_{L,0}^{\otimes\ell}},
 \qquad \max_i\|s_i\|_{\sup}=1 .
\end{equation}
Indeed, on the normalization of the model defining $h_{L,0}$ the
sup norm of a nonzero section is attained at a point associated to a
component of the special fiber. Thus the largest sup norm of the
generators belongs to $q^{\BQ}$. Taking a common power and multiplying
all generators by the same power of $\varpi$, we make this norm one.

For $x\in X(\BC_F)$ put
\[
 B_n(x)=\{x'\in X(\BC_F):\rho(x,x')\le q^{-n}\},\qquad
 \widehat b_n(x)=\sup_{B_n(x)}b .
\]
The function $\widehat b_n$ is constant on each ball $B_n(x)$.

For $b$ as in \eqref{eq:pol-weil} we shall construct a Weil weight
$A_nb$ with $\widehat b_{mn}\le A_nb\le\widehat b_n$ for a fixed integer $m$.
At each $x$ we choose a finite projection $[Z_0:\cdots:Z_d]\colon
X\to\BP_F^d$ \'etale at $x$. It identifies $B_n(x)$ with a polydisc
for $n$ large. Finitely many such projections suffice. After rescaling
the local parameters, we can clear the poles of the Taylor coefficients
of $s_i/Z_0^\ell$ as the center $x$ varies. For the coefficient of
$t^\beta$ this gives a global section of $(\ell+B|\beta|)L$ for a
fixed $B$. We form $A_nb$ from finitely many such sections. The Gauss
norm formula gives the upper bound for every choice of coordinates
and the lower bound for a choice adapted to $x$.

\begin{lemma}[Small balls]\label{lem:pol-balls}
For all sufficiently large $n$, each $B_n(x)$ has a Gauss point
$\xi_{x,n}\in X^{\an}$ such that for every continuous semipositive
weight $b$ on $L$,
\begin{equation}\label{eq:pol-norming}
 b(\xi_{x,n})=\widehat b_n(x),\qquad
 \sup_{T_n} b=\sup_X b,\qquad \text{where}\, \,T_n:=\{\xi_{x,n}:x\in X(\BC_F)\}.
\end{equation}
Moreover, we have
\[
 \widehat b_n(x)\ge\sup_X b-C_1n,
\]
where $C_1$ is independent of $b$, $x$ and $n$.
\end{lemma}

\begin{proof}
In this lemma and the next we may change coordinates by
\mbox{$g\in\GL_{N+1}(\CO_F)$}. Indeed, $g$ and $g^{-1}$ have integral entries, so
\[
 |gz|=|z|,\qquad |gz\wedge gz'|=|z\wedge z'|.
\]
Thus both $h_{L,0}$ and $\rho$ are unchanged.

\smallskip\noindent\emph{Choice of the projection.}
Permuting the coordinates, write $x=[x_0:\cdots:x_N]$ with $x_0=1$ and $|x_i|\le1$.
Give $\Omega_X^1$ the quotient of the standard model metric on
$\Omega^1_{\BP^N}$. The $d(Z_i/Z_0)$, $1\le i\le N$, generate the unit
ball at $x$ over $\CO_{\BC_F}$. Permuting $Z_1,\ldots,Z_N$, we may
assume that the first $d$ of these differentials form a basis.

Replacing $Z_i$ by $Z_i+\varpi T_i$ for $1\le i\le d$, with
$T_i\in\sum_{j=0}^N\CO_F Z_j$, we may assume that $Z_0,\ldots,Z_d$
generate $L$ on $X$. Indeed, since $\dim(X\cap\{Z_0=0\})\le d-1$,
the $d$-tuples of linear forms without a common zero there form a
nonempty Zariski open set, and the allowed perturbations are
Zariski dense. This change is the
identity modulo $\varpi$, so the basis property is preserved.
Fix one such change for each permutation and continue to denote the
coordinates by $Z_0,\ldots,Z_N$. The morphism
\[
 p=[Z_0:\cdots:Z_d]\colon X\longrightarrow\BP_F^d,\qquad p^*\CO(1)=L
\]
is finite since it is proper and $L$ is ample. On $U=X(1/Z_0)$ put
\[
 y_i=Z_i/Z_0\quad(1\le i\le d),\qquad
 u_r=Z_{d+r}/Z_0\quad(1\le r\le N-d).
\]
Then $p(y,u)=y$ is \'etale at $x$. The ball $B_n(x)$ is given by
congruence of $(y,u)$ modulo $\varpi^n$. We shall invert $p$ on this
ball over the polydisc of radius $q^{-n}$ about $p(x)$.

\smallskip\noindent\emph{The local inverse of $p$.}
Let $R_1,\ldots,R_r\in\CO_F[y,u]$ generate the ideal of $U$ in $F[y,u]$.
We write the differentials as column vectors
\[
 dy=(dy_1,\ldots,dy_d)^{\rm t},\quad
 du=(du_1,\ldots,du_{N-d})^{\rm t},\quad
 dR=(dR_1,\ldots,dR_r)^{\rm t}.
\]
Near $x$ the $dy_i$ form a basis of $\Omega^1_U$, and the $dR_i$
generate the kernel of $\Omega^1_{\BA_F^N}|_U\to\Omega^1_U$. Expressing
the $du_i$ in this basis and clearing denominators gives in
$\Omega^1_{\BA_F^N}|_U$
\[
 (aI_{N-d})\,du-C\,dy=H\,dR,\qquad a(x)\ne0.
\]
Here $aI_{N-d}=\operatorname{diag}(a,\ldots,a)$, and the matrices
$C$ and $H$ have sizes $(N-d)\times d$ and $(N-d)\times r$, respectively.
All entries lie in $\CO_F[y,u]$. In $\Omega^1_U$ we have $dR=0$, hence
$a\,du=C\,dy$. Since each $du_i$ has norm at most one at $x$, we have
$|C(x)|\le |a(x)|$.

For each of our finitely many coordinate systems, the locus in the
closed unit chart of $X^{\an}$ where the $dy_i$ form such a basis is
compact. Indeed, it is the closed set where $dy_1\wedge\cdots\wedge dy_d$
has maximal norm among the coordinate wedges. Cover it by finitely
many opens $a\ne0$ as above. Taking a common positive lower bound $c$
for $\max |a|$ on these compact sets, we can choose coordinates and
a relation at each $x$ with $|a(x)|\ge c$.

To construct the local analytic inverse of $p$, take $x=(y,u)$ and
$p(x)=y$ as origins in the two affine charts over $\BC_F$. In the
translated coordinates $z=y'-y$, $w=u'-u$ we have $x=0$ and
$p(z,w)=z$. Put $R_x(z,w)=R(y+z,u+w)$.
Since $R_x(0,0)=0$, the Taylor expansion at the origin gives
\[
 H(x)R_x(z,w)=a(x)w-C(x)z+Q(x,z,w).
\]
Here we retain the original center $x=(y,u)$ in the coefficients.
Each entry of $Q$ belongs to $(z,w)^2\CO_F[y,u,z,w]$.

For $|z|\le q^{-n}<c$, the map
\[
 w\longmapsto\bigl(C(x)z-Q(x,z,w)\bigr)/a(x)
\]
is a contraction of $|w|\le q^{-n}$ into itself with constant $q^{-n}/c$.
Its unique fixed point $w(z)$ is analytic by successive substitution.
The $N-d$ equations $H(x)R_x=0$ cut out the germ of $X$ at the origin,
since their matrix of derivatives with respect to $w$ there is
$a(x)I_{N-d}$. Thus $R_x(z,w(z))$ vanishes as a power series
at the origin, hence on the whole polydisc. By uniqueness the inverse
of $p$ on $B_n(x)$ in the translated coordinates is
\[
 \gamma_x\colon z\longmapsto(z,w(z)),\qquad
 |z|\le q^{-n}.
\]

\smallskip\noindent\emph{The Gauss point of $B_n(x)$.}
Let $\xi_{x,n}$ be the image under $\gamma_x$ of the Gauss point of
this polydisc.
It depends only on the ball, since on regular functions in the chart
its seminorm is the supremum on the ball.

Since $\rho(x,x')\le q^{-n}<1$ for $x'\in B_n(x)$, the points $x,x'$
have the same reduction. Thus $Z_0$ has norm one throughout $B_n(x)$.
In this frame, by the Gauss norm formula we have \eqref{eq:pol-norming} for
Weil weights, using the density of the geometric points for the second
equality. The general case follows by uniform approximation.

\smallskip\noindent\emph{A uniform lower bound for $\widehat b_n$.}
We write $[\xi_{x,n}]$ for the Dirac measure at $\xi_{x,n}$, and
$|\cdot|_0$ for the norm induced by $h_{L,0}$. For $\ell\ge1$ and
$0\ne s\in H^0(X,\ell L)$, by the Gauss norm formula in the frame
$Z_0^\ell$ we have $|s(\xi_{x,n})|_0=\|s\|_{0,\sup,B_n(x)}$. Thus by
\eqref{eq:pol-norming} and Proposition~\ref{prop:uniform-integrability},
\[
 \sup_X b-\widehat b_n(x)=\sup_X b-b(\xi_{x,n})
 \le\RE_{\sup,h_{L,0}}([\xi_{x,n}])
 =\sup_{\ell,s}\frac1\ell\log\frac{\|s\|_{0,\sup}}{\|s\|_{0,\sup,B_n(x)}}.
\]
Now fix $\ell\ge1$ and a nonzero $s\in H^0(X,\ell L)$. Let $h_p$ be the pullback of the standard metric on $\CO(1)$ under the projection $p$. By
the choice of the sections defining $p$,
\[
 |s|_p=\frac{|s|_0}{(\max_{0\le i\le d}|Z_i|_0)^\ell}\ge |s|_0,
\]
Here the inequality holds since $\max_{0\le i\le N}|Z_i|_0=1$. We have
$|Z_0|_0=1$ on $B_n(x)$, as shown in the construction of the Gauss point
$\xi_{x,n}$. Hence $|s|_p=|s|_0$ on $B_n(x)$. 
Thus
$$\log\frac{\|s\|_{0,\sup}}{\|s\|_{0,\sup,B_n(x)}}\le \log\frac{\|s\|_{p,\sup}}{\|s\|_{p,\sup,B_n(x)}}.$$

We bound the last ratio for this $s$,
uniformly in $\ell$ and $s$, by taking the norm $N_p(s)\in H^0(\BP_F^d,\CO(e\ell))$ of $s$ under the standard norm $\|\cdot\|$.
Put  $e=\deg p$. Let $y=p(x)$, and denote $B_n(y)=p(B_n (x))$. The $p$ has inverse $\gamma _x$ on on  $B_n (y)$.
Thus 
\[
 \|N_p(s)\|_{\sup,B_n(y)}\le \|s\|_{p,\sup}^{e-1} \|s\|_{p,\sup,B_n(x)}.
\]
It follows that
\[
 \log\frac{\|s\|_{p,\sup}}{\|s\|_{p,\sup,B_n(x)}}
 \le\log\frac{\|s\|_{p,\sup}^e}{\|N_p(s)\|_{\sup,B_n(y)}}
 =\log\frac{\|N_p(s)\|_{\sup}}{\|N_p(s)\|_{\sup,B_n(y)}}
  +\log\frac{\|s \|_{p, \sup}^e}{\|N_p(s)\|_{\sup}}.
\]

For the first term, we use the affine coordinates $z_i=Z_i/Z_0$. Then then $B_n (y)$ is given by 
\[
 B_n(y)=\{y'\in\BC_F^d:|y'-y|\le q^{-n}\}.
\]
Put
\[
 P=N_p(s)/Z_0^{e\ell}\in F[z_1,\ldots,z_d].
\]
For $y'\in B_n(y)$ we have $|y'|\le1$, hence $|Z_0(y')|=\max_i|Z_i(y')|=1$
and $|N_p(s)(y')|=|P(y')|$. Expand $P$ at $y$ in the translated
coordinate $z=y'-y$,
\[
 P(y+z)=\sum_{|\alpha|\le e\ell}b_\alpha z^\alpha,\qquad
 P(y+\varpi^nz)=\sum_{|\alpha|\le e\ell}b_\alpha\varpi^{n|\alpha|}z^\alpha.
\]
Since $|y|\le1$, translation by $y$ preserves the unit polydisc and
hence its Gauss norm. Thus
\[
 \|N_p(s)\|_{\sup,B_n(y)}=\|P\|_{\sup,B_n(y)}=\max_\alpha |b_\alpha|q^{-n|\alpha|}
 \ge q^{-ne\ell}\max_\alpha |b_\alpha|
 =q^{-ne\ell}\|N_p(s)\|_{\sup}.
\]

For the second term, let $\zeta$ be the Gauss point of $\BP^d$.
As $p$ is generically \'etale, we have
\[
 \mu_p:=\frac{c_1(L,h_p)^d}{L^d}
 =\frac1e p^*[\zeta]=\frac1e\sum_{w\mid\zeta}e_w[w],
 \qquad e_w=[\kappa(w):\kappa(\zeta)],
\]
where $\kappa(w)$ and $\kappa(\zeta)$ are the completed residue fields.
Since $\|N_p(s)\|_{\sup}=|N_p(s)(\zeta)|$, by the norm formula and
Proposition~\ref{prop:uniform-integrability} with reference metric $h_p$ we have
\[
 \log\frac{\|s\|_{p,\sup}^e}{\|N_p(s)\|_{\sup}}
 =e\log\|s\|_{p,\sup}-\sum_{w\mid\zeta}e_w\log|s(w)|_p
 =e\ell\,D_{\mu_p}(s)\le e\ell\,\RE_{\sup,h_p}(\mu_p).
\]
This energy is finite by the \hyperref[par:submean-bound]{submean
inequality} of \S\ref{ss:ma-energy}. Together the two bounds give
\[
 \frac1\ell\log\frac{\|s\|_{0,\sup}}{\|s\|_{0,\sup,B_n(x)}}\le
 e\bigl(n\log q+\RE_{\sup,h_p}(\mu_p)\bigr).
\]
The right hand side does not depend on $\ell$ and $s$. Taking the supremum over $\ell$
and $s$, we obtain
\[
 \RE_{\sup,h_{L,0}}([\xi_{x,n}])\le e\bigl(n\log q+\RE_{\sup,h_p}(\mu_p)\bigr)\le C_1n,
\]
since there are only finitely many choices of $p$.
\end{proof}

\noindent\emph{Remark.}
For $b$ as in \eqref{eq:pol-weil} and $n$ as in Lemma~\ref{lem:pol-balls},
$\widehat b_n$ is a continuous weight since the uniform contraction
makes the Gauss norms continuous in the center. For fixed $b$ we have
$\widehat b_n=b$ for $n\gg_b1$. In general $\widehat b_n$ need not be
a Weil weight, or even semipositive.

Indeed, on $X=\{UT=VS\}\subset\BP^2_{[U:V:W]}\times\BP^1_{[S:T]}$
with the Segre embedding take $r=q^{-n}$ and $b=\log\max\{|UT|_0,r^2\}$.
On the exceptional line $U=V=0$ with $t=T/S$, $\widehat b_n$ equals
$2\log r$ on the discs $D_0,D_\infty$ of radius $r$ about $0,\infty$
and $\log r$ at $1$. This contradicts the inequality
\[
 w(1)\le\sup_{D_0\cup D_\infty}w-\tfrac12\log r
\]
for semipositive weights on $\CO(1)$. Indeed, for Weil weights it
follows by multiplying the two Gauss norm bounds for each coefficient,
and the general case follows by \hyperref[par:weil-approximation]{uniform approximation}.

\begin{lemma}[Regularization]\label{lem:pol-taylor}
There are integers $m\ge2$ and $n_0\ge1$ such that for every
$n\ge n_0$ and every normalized Weil weight $b$ on $L$ there is a
normalized Weil weight $A_nb$ on $L$ with
\begin{equation}\label{eq:pol-sandwich}
 \widehat b_{mn}(x)\le (A_nb)(x)\le\widehat b_n(x)
 \qquad(x\in X(\BC_F)).
\end{equation}
In particular $A_nb\ge b$ on $X^{\an}$ and $A_nb=b$ on $T_n$.
\end{lemma}

\begin{proof}
Choose $n_0$ so that Lemma~\ref{lem:pol-balls} holds for all
$n\ge n_0$ and fix such an $n$.

\smallskip\noindent\emph{Rescaling the local parameters.}
We rescale the local parameters so that the Taylor coefficients of the
local parametrization of $X$ become polynomials in the center $x$ with
integral coefficients. Without rescaling, solving for $w$ as in
Lemma~\ref{lem:pol-balls} divides by $a(x)$ at every step.
Fix coordinates and a relation $(a,C,H)$ as in Lemma~\ref{lem:pol-balls}.
On $U=X(1/Z_0)$ we have
$y_i=Z_i/Z_0$ and $u_r=Z_{d+r}/Z_0$.
At $x=(y,u)\in U(\BC_F)$ with \mbox{$a=a(x)\ne0$} take
coordinates $(t,W)$ on $\BA^d\times\BA^{N-d}$ centered at $(y,u)$ by
putting $z=y'-y=a^2t$, $w=u'-u=aW$. The equation becomes
\[
 W=Ct-a^{-2}Q(x,a^2t,aW),\qquad W(x,0)=0.
\]
We first solve this equation formally. Each term of $Q(x,a^2t,aW)$
is divisible by $a^2$ and has order at least two in $(t,W)$. After
cancellation we obtain recursively a unique formal power series
\[
 W(x,t)=\sum_{|\beta|\ge1}W_\beta(x)t^\beta
 \in\CO_F[y,u][[t_1,\ldots,t_d]]^{N-d}.
\]

Let $h\in\BZ_{>0}$ bound the degrees in $x$ of $a$ and of the coefficients
of $Ct-a^{-2}Q(x,a^2t,aW)$ for all choices. Then $\deg_x W_\beta\le(2k-1)h$ for
$k=|\beta|\ge1$. Indeed, the linear term is $Ct$, and a term of order
$r\ge2$ contributes by induction at most
$h+\sum_{i=1}^r(2k_i-1)h=(2k-r+1)h$, where $k_i\ge1$ and $\sum_i k_i=k$.

We now fix $x=(y,u)$ and put $R=\max\{1,|y|,|u|\}$ and $B=2h$.
Since $W_\beta$ has integral coefficients,
\[
 |W_\beta(x)t^\beta|\le R^{(2k-1)h}|t|^k=R^{-h}(R^B|t|)^k.
\]
Thus the series converges for $|t|<R^{-B}$, in particular for $|t|<1$
on the unit chart. If $a(x)\ne0$, the implicit function theorem gives
$X$ near $x$ as the graph of an analytic map of $t$. By uniqueness of
the formal solution its Taylor series at $0$ is $W(x,t)$. Thus
$x(t)=(y+a^2t,u+aW(x,t))$ lies on $X$ throughout this polydisc
by the power series identity. For $a(x)=0$ the map is constant.

For the displacements $z=a^2t$ and $w=aW$ we have
\[
 \deg_x a^2\le 2h=B,\qquad
 \deg_x(aW_\beta)\le h+(2k-1)h=2kh=Bk.
\]
Thus the coefficient of $t^\beta$ in each component of $z$ and $w$
is a polynomial in $x=(y,u)$ of degree at most $B|\beta|$.

\smallskip\noindent\emph{Taylor coefficients as global sections.}
For $s\in H^0(X,\ell L)$ we define $D_\beta(s)$ on $U$ by
\[
 (s/Z_0^\ell)(x(t))
 =\sum_\beta\frac{D_\beta(s)(x)}{Z_0(x)^{\ell+B|\beta|}}t^\beta .
\]
The construction of $D_\beta$ uses only the formal series.
We claim that for $k=|\beta|$ the section $D_\beta(s)$ extends uniquely
to a section of $(\ell+Bk)L$ on $X$ and that
\[
 D_\beta(s)\in Z_0 H^0(X,(\ell+Bk-1)L)\qquad\text{if } k>0.
\]

Indeed, $D_0(s)=s$. For the coordinate sections we have
\[
 \begin{aligned}
 (Z_0/Z_0)(x(t))&=1,\\
 (Z_i/Z_0)(x(t))&=y_i+a^2t_i\qquad(1\le i\le d),\\
 (Z_{d+r}/Z_0)(x(t))&=u_r+a\sum_{|\beta|\ge1}(W_\beta(x))_r t^\beta
 \qquad(1\le r\le N-d).
 \end{aligned}
\]
Comparing coefficients of $t^\beta$ in the defining expansion for
$\ell=1$ gives, for $k=|\beta|>0$,
\[
 D_\beta(Z_0)=0,\quad
 D_\beta(Z_i)=\one_{\beta=e_i}Z_0^{1+Bk}a^2,\quad
 D_\beta(Z_{d+r})=Z_0^{1+Bk}a(W_\beta)_r,
\]
where $e_i$ is the $i$-th standard basis vector.
By the degree bounds, substituting $y_i=Z_i/Z_0$ and $u_r=Z_{d+r}/Z_0$
introduces at most $Bk$ powers of $Z_0$ in the denominator. Thus these
are forms over $\CO_F$ of degree $1+Bk$ divisible by $Z_0$.
By projective normality every $s\in H^0(X,\ell L)$ is a linear combination
of products
\[
 V_1\cdots V_\ell,\qquad
 V_i\in\{Z_0,\ldots,Z_N\},
\]
with repetitions allowed. Comparing coefficients on $U$ gives the product rule
\[
 D_\beta(V_1\cdots V_\ell)=
 \sum_{\beta_1+\cdots+\beta_\ell=\beta}\,
 \prod_{i=1}^{\ell}D_{\beta_i}(V_i).
\]
Each summand has degree $\sum_i(1+B|\beta_i|)=\ell+Bk$.
If $k>0$, some $\beta_i\ne0$, so the corresponding factor is divisible
by $Z_0$. The extension is unique since $U$ is dense in $X$.
For $s_i$ in \eqref{eq:pol-weil} put
$S_{i,\beta}=D_\beta(s_i)\in \Gamma (X, (\ell+B|\beta|)L)$.

\smallskip\noindent\emph{The upper bound.}
The proof of Lemma~\ref{lem:pol-balls} uses finitely many changes of
coordinates $\tau\in\GL_{N+1}(\CO_F)$, each with a relation $(a,C,H)$.
Let $\tau$ run through them. Write $Z_i^\tau$, $D_\beta^\tau$
and $S_{i,\beta}^\tau$ for the corresponding coordinates, operators
and sections.

Now we fix $x\in X(\BC_F)$. We claim that for every $\tau$, every $i$
and every $\beta$,
\begin{equation}\label{eq:pol-cauchy}
 |S_{i,\beta}^\tau(x)|_0\, q^{-n|\beta|}\le \exp(\ell\widehat b_n(x)).
\end{equation}
To prove the claim, fix $\eta_x\in L_x$ with $|\eta_x|_0=1$. For each $\tau$ and each $s\in H^0(X,\ell L)$, define the
power series
\[
 s_x^\tau(t)=\sum_\beta\frac{D_\beta^\tau(s)(x)}{\eta_x^{\ell+B|\beta|}}t^\beta
 \in\BC_F[[t_1,\ldots,t_d]].
\]
By the product rule for $D_\beta^\tau$ we have
$(ss')_x^\tau(t)=s_x^\tau(t)\,(s')_x^\tau(t)$. Thus $s\mapsto s_x^\tau$ is linear and multiplicative. 

We show that the power series $(Z_i^\tau)_x^\tau$ have coefficients in
$\CO_{\BC_F}$. Put
\[
 v(t)=\bigl((Z_0^\tau)_x^\tau(t),\ldots,(Z_N^\tau)_x^\tau(t)\bigr).
\]
Its constant term is $v(0)=(Z_0^\tau(x),\ldots,Z_N^\tau(x))/\eta_x$. Since
$\tau\in\GL_{N+1}(\CO_F)$ and $|\eta_x|_0=1$, we have
$|v(0)|=\max_i|Z_i^\tau(x)|_0=1$. The
other coefficients are the values at $x$ of the forms $D_\beta^\tau(Z_i^\tau)$
over $\CO_F$, divided by powers of $\eta_x$. Hence they have norm at most
one. This holds even if $Z_0^\tau(x)=0$.

Thus, for $|t|<1$, we have $|v(t)-v(0)|\le|t|$, and hence $|v(t)|=1$.
Since $s\mapsto s_x^\tau$ is linear and multiplicative, $v(t)$ satisfies the homogeneous equations of $X$. Thus $v(t)$
represents a point $x^\tau(t)\in X(\BC_F)$. Since
$v(t)\wedge v(0)=(v(t)-v(0))\wedge v(0)$, we obtain
\[
 \rho(x^\tau(t),x)=|v(t)\wedge v(0)|\le|v(t)-v(0)|\le|t|.
\]
For a general $\tau$ we know nothing more about the map
$t\mapsto x^\tau(t)$. It need not be injective. For instance, if $Z_0^\tau(x)\ne0$ and
$a(x)=0$ for the relation of $\tau$, it is constant. For the upper bound we only use that
it maps the polydisc $|t|\le q^{-n}$ into $B_n(x)$. For $\tau=\tau_x$ it
is injective, as we shall see in the lower bound.

Let $s\in H^0(X,\ell L)$, and write $s=P(Z_0^\tau,\ldots,Z_N^\tau)$ with $P$
homogeneous of degree $\ell$ over $F$. Since $s\mapsto s_x^\tau$ is linear
and multiplicative, $s_x^\tau(t)=P(v(t))$. Since $|Z_i^\tau|_0$ is
$|x_i'|/\max_j|x_j'|$ in any homogeneous coordinates $x'$ of the point,
and $|v(t)|=1$, we obtain
\[
 |s_x^\tau(t)|=|s(x^\tau(t))|_0\qquad(|t|<1).
\]
Finally, the coefficient of $t^\beta$ in $s_{i,x}^\tau(t)$ has absolute
value $|S_{i,\beta}^\tau(x)|_0$. For $|t|\le q^{-n}$ we have
$x^\tau(t)\in B_n(x)$, so
$|s_{i,x}^\tau(t)|=|s_i(x^\tau(t))|_0\le\exp(\ell\widehat b_n(x))$ by
\eqref{eq:pol-weil}. Taking the Gauss norm on $|t|\le q^{-n}$ gives the
claim \eqref{eq:pol-cauchy}.

Put $\lambda=\log q$ and choose integers $m>A\ge2$ with
$(A-1)\lambda\ge BC_1$ and $q^{A-m}\le c^2$. For each $\tau$ set
$F_{i,\beta}^\tau(x)=\log|S_{i,\beta}^\tau(x)|_0-An|\beta|\lambda$. By
\eqref{eq:pol-cauchy} and Lemma~\ref{lem:pol-balls},
\[
 F_{i,\beta}^\tau(x)\le \ell\widehat b_n(x)-(A-1)n|\beta|\lambda
                   \le (\ell+B|\beta|)\widehat b_n(x).
\]

\smallskip\noindent\emph{The lower bound.}
Choose $\tau_x$ adapted to $x$ as in the
proof of Lemma~\ref{lem:pol-balls}, and take $\eta_x=Z_0^{\tau_x}(x)$, and the
relation $a\,du-C\,dy=H\,dR$ for $\tau_x$ satisfies $|a(x)|\ge c$, where
$c>0$ is independent of $x$.  Let $p$ and $x(t)$ be defined by the
coordinates $Z_i^{\tau_x}$. For $\beta\ne0$ we have
$D_\beta^{\tau_x}(Z_0^{\tau_x})=0$. Thus the series for
$Z_i^{\tau_x}/Z_0^{\tau_x}$ are the coordinates of $x(t)$. Hence
$x^{\tau_x}(t)=x(t)$ and $p(x^{\tau_x}(t))=p(x)+a(x)^2t$. For $x'\in B_{mn}(x)$ take
\[
 t=\frac{p(x')-p(x)}{a(x)^2},\qquad |t|\le q^{-mn}/c^2\le q^{-An}.
\]
Then $x^{\tau_x}(t)=x'$ by injectivity of $p$ on $B_n(x)$. Thus
$B_{mn}(x)\subseteq\{x^{\tau_x}(t):|t|\le q^{-An}\}$. By \eqref{eq:pol-weil}
and the Gauss norm formula,
\[
 \begin{aligned}
 \ell\widehat b_{mn}(x)
 &=\log\max_i\|s_i\|_{0,\sup,B_{mn}(x)}\le\log\max_i\sup_{|t|\le q^{-An}}|s_{i,x}^{\tau_x}(t)|\\
 &=\log\max_{i,\beta}\bigl(|S_{i,\beta}^{\tau_x}(x)|_0\,q^{-An|\beta|}\bigr)=\max_{i,\beta}F_{i,\beta}^{\tau_x}(x).
 \end{aligned}
\]
By normalization and Lemma~\ref{lem:pol-balls}, we have
$-C_1mn\le\widehat b_{mn}(x)\le\widehat b_n(x)\le0$.

For $|\beta|>m\ell$, our choice of $A$ with $(A-1)\lambda\ge BC_1\ge C_1$ gives
\[
 \begin{aligned}
 F_{i,\beta}^{\tau_x}(x)
 &\le \ell\widehat b_n(x)-(A-1)n|\beta|\lambda
 \le -(A-1)n|\beta|\lambda\\
 &<-(A-1)nm\ell\lambda
 \le -\ell C_1mn\le \ell\widehat b_{mn}(x).
 \end{aligned}
\]
Thus these terms may be omitted from the maximum.

\smallskip\noindent\emph{Construction of $A_nb$.}
Taking the maximum over all $\tau$, put
\[
 (A_nb)(x)=\max_{\tau,\,i,\,|\beta|\le m\ell}
 \frac{F^\tau_{i,\beta}(x)}{\ell+B|\beta|}.
\]
Every term is bounded above by $\widehat b_n(x)$. Since
$F^{\tau_x}_{i,\beta}(x)\le0$, we have
\[
 \widehat b_{mn}(x)\le
 \max_{i,\,|\beta|\le m\ell}\frac{F^{\tau_x}_{i,\beta}(x)}{\ell}
 \le (A_nb)(x).
\]
Raising the sections $\varpi^{An|\beta|}S^\tau_{i,\beta}$ to powers giving a
common degree shows that $A_nb$ is a Weil weight. Since $S^\tau_{i,0}=s_i$,
we have $b\le A_nb\le\widehat b_n$. Thus $\sup A_nb=0$, and taking
suprema on $B_n(x)$ gives $A_nb=b$ on $T_n$ by \eqref{eq:pol-norming}.
\end{proof}

We shall choose normalized Weil weights $b_n$ within $q^{-\alpha n}$
of attaining the supremum defining $\RE_{{\rm MA},h_{L,0}}(\mu)$.
The next two lemmas show that the regularizations $A_nb_n$ converge
uniformly to a H\"older continuous weight.

\begin{lemma}[An integral estimate]\label{lem:pol-loss}
Let $v$ be a H\"older continuous semipositive weight on $L$ of
exponent $\alpha>0$, and let $n\ge n_0$ as in Lemma~\ref{lem:pol-taylor}.
If $a,b$ are Weil weights on $h_{L, 0}$ with $a\ge b$ and $a=b$ on $T_n$, then
\[
 0\le\int(a-b)\,d\mathrm{MA}_L(v)\le Cq^{-\alpha n},
\]
where $C$ is independent of $a,b,n$.
\end{lemma}

\begin{proof}
Put $f=a-b$. For continuous semipositive weights $p,v$ on $L$,
integration by parts gives
\begin{equation}\label{eq:pol-ibp}
 \left|\int f\,d(\mathrm{MA}_L(v)-\mathrm{MA}_L(p))\right|
 \le 2d\|v-p\|_{\sup} .
\end{equation}
Indeed, move $dd^c$ onto $f$ and write $dd^cf$ as the difference of
the two curvatures against each of the $d$ positive mixed products.

By \eqref{eq:pol-norming},
$\sup_X a=\sup_{T_n}a=\sup_{T_n}b=\sup_X b$. Subtracting this
common supremum from $a,b$ leaves $f$ unchanged. Thus $f$ is a
rational model function by \eqref{eq:pol-weil}.
For $\epsilon>0$ choose a Weil weight $v_0$ with
$\|v_0-v\|_{\sup}\le\epsilon$ and with $e^{-v_0}h_{L,0}$ a rational
model metric. We cannot take $v_0=v$, since
Lemma~\ref{lem:approximate-orthogonality} requires rational model metrics. This is possible by Weil approximation, since
$\BQ\log q$ is dense in $\BR$. By Lemma~\ref{lem:approximate-orthogonality}
applied to $v_0$ and $v_0+f$ there is a continuous semipositive
weight $p$ on $L$ with
\[
 v_0\le p\le v_0+f,\qquad
 \int(v_0+f-p)\,d\mathrm{MA}_L(p)\le\epsilon .
\]
Since $f=0$ on $T_n$, we have $p=v_0$ there. For $x\in X(\BC_F)$,
by \eqref{eq:pol-norming} and the H\"older continuity of $v$,
\[
 \begin{aligned}
 p(x)&\le\sup_{B_n(x)}p=p(\xi_{x,n})=v_0(\xi_{x,n})=\sup_{B_n(x)}v_0\\
     &\le\sup_{B_n(x)}v+\epsilon\le v(x)+Cq^{-\alpha n}+\epsilon
      \le v_0(x)+Cq^{-\alpha n}+2\epsilon.
 \end{aligned}
\]
Thus $0\le p-v_0\le Cq^{-\alpha n}+2\epsilon$ on $X^{\an}$ by density.
By \eqref{eq:pol-ibp} and the choice of $p$,
\[
 \begin{aligned}
 \int f\,d\mathrm{MA}_L(v)
 &\le \int f\,d\mathrm{MA}_L(p)+C\|p-v\|_{\sup}\\
 &= \int(v_0+f-p)\,d\mathrm{MA}_L(p)
    +\int(p-v_0)\,d\mathrm{MA}_L(p)+C\|p-v\|_{\sup}\\
 &\le \epsilon+\|p-v_0\|_{\sup}+C\|p-v\|_{\sup}
 \le C'(\epsilon+q^{-\alpha n}).
 \end{aligned}
\]
Letting $\epsilon\to0$ and using $f=a-b\ge0$, we obtain
\[
 0\le\int f\,d\mathrm{MA}_L(v)\le C'q^{-\alpha n}.
\]
\end{proof}

Write $\RF_{{\rm MA},L}=\RF_{{\rm MA},h_{L,0}}$ and
$\RE_{{\rm MA},L}=\RE_{{\rm MA},h_{L,0}}$ as in \S\ref{ss:ma-energy}. Put
\[
 \RG_\mu(b)=\RF_{{\rm MA},L}(b)-\int b\,d\mu,\qquad \RJ_\mu(b)=\RE_{{\rm MA},L}(\mu)-\RG_\mu(b).
\]
Here $\RE_{{\rm MA},L}(\mu)$ is finite. Indeed, by Proposition~\ref{prop:MA-local-energy}
applied to $\rho=\nu$, and since $\mu\le C_0\nu$, there is a constant $C$ with
\[
 \int(-b)\,d\mu\le C_0\int(-b)\,d\nu\le C
\]
for every normalized continuous semipositive weight $b$ on $L$. Since
$\RF_{{\rm MA},L}(b)\le\sup b=0$, we obtain $\RG_\mu(b)\le C$. In particular
$\mu$ has finite super dual energy.
For a continuous semipositive weight $p$ we write $\RJ_p=J_{\mathrm{MA}_L(p)}$. By the
tangent inequality $\RE_{{\rm MA},L}(\mathrm{MA}_L(p))=\RG_{\mathrm{MA}_L(p)}(p)$, so
$\RJ_p(q)=\RF_{{\rm MA},L}(p)-\RF_{{\rm MA},L}(q)+\int(q-p)\,d\mathrm{MA}_L(p)$, as in
\S\ref{ss:big-nef-calabi}.
Since $A_nb\ge b$, the functional $\RF_{{\rm MA},L}$ is monotone, and
$\mu\le C_0\nu$, Lemma~\ref{lem:pol-loss} gives
\[
 0\le \RJ_\mu(A_nb)\le \RJ_\mu(b)+\int(A_nb-b)\,d\mu
 \le\RJ_\mu(b)+C_0\int(A_nb-b)\,d\nu\le \RJ_\mu(b)+Cq^{-\alpha n}.
\]
By uniform approximation,  the infimum of $\RJ_\mu$ over normalized Weil
weights is zero.

\begin{lemma}[Convergence]\label{lem:pol-limit}
For each $n\ge n_0$ choose a normalized Weil weight $b_n$ with
$\RJ_\mu(b_n)\le q^{-\alpha n}$ and put $a_n=A_nb_n$. For $\gamma=2^{-d}$ we have
\begin{equation}\label{eq:pol-conv}
 \|a_{n+1}-a_n\|_{\sup}+
 \sup_{\rho(x,y)\le q^{-m(n+1)}}|a_n(x)-a_n(y)|
 \le Cn^{1-\gamma}q^{-\alpha\gamma n}.
\end{equation}
In particular $a_n$ converges uniformly to a H\"older continuous weight.
\end{lemma}

\begin{proof}
The idea is to translate the energy estimates $\RJ_\mu(b_n)\le q^{-\alpha n}$ into estimates of values
on $T_s$. The Dirac mass at a point of $T_s$ has energy at most $C_1s$ by Lemma~\ref{lem:pol-balls}.
So the H\"older estimate of Boucksom and Jonsson bounds the values of differences of weights on $T_s$
by their energy. By \eqref{eq:pol-norming} and \eqref{eq:pol-sandwich}, the values on $T_s$ control the
regularizations $a_n$.

We first prove a comparison claim. Let $b,b'$ be normalized Weil weights
such that $\RJ_\mu(b)$ and $\RJ_\mu(b')$ are bounded by some $\eta\in[0,1]$.
We claim that for all sufficiently large $s$,
\begin{equation}\label{eq:pol-compare}
 \|b-b'\|_{\sup,T_s}\le C\eta^\gamma s^{1-\gamma},
\end{equation}
where $C$ is independent of $\eta$, $b$, $b'$ and $s$.
Indeed, in the notation of \cite[(2.4), (2.5)]{BJ25} with
$\omega=c_1(L,h_{L,0})$, we have
\[
 J_\omega(\mu,b')=\RJ_\mu(b'),\qquad
 J_\omega(b,b')=\RJ_b(b').
\]
By \cite[(2.7)]{BJ25} we have the quasi-triangle inequality
\begin{equation}\label{eq:pol-quasi-triangle}
 \RJ_\varphi(\psi)\le C\bigl(\RJ_\mu(\varphi)+\RJ_\mu(\psi)\bigr)
\end{equation}
for continuous semipositive weights $\varphi,\psi$ on $L$, where $C$ depends only on $d$.
Thus, if two weights almost solve the equation for $\mu$, then they are close to each other.
Applying \eqref{eq:pol-quasi-triangle} to $(b,b')$, $(0,b)$ and $(0,b')$, we obtain
\[
 \begin{aligned}
 \RJ_b(b')
 &\le C\bigl(\RJ_\mu(b)+\RJ_\mu(b')\bigr)\le 2C\eta,\\
 \RJ_0(b)+\RJ_0(b')
 &\le 2C\bigl(\RJ_\mu(0)+\eta\bigr).
 \end{aligned}
\]
We now use the H\"older estimate \cite[Lemma~2.25, (2.27)]{BJ25}. It holds
in our setting, since orthogonality holds by \cite[Example~2.20]{BJ25}. Thus
\[
 \begin{aligned}
 \left|(b-b')(\xi)-\int(b-b')\,d\mathrm{MA}_L(0)\right|
 &\le C \RJ_b(b')^\gamma
       \RJ_{[\xi]}(0)^{1/2}R^{1/2-\gamma}\\
 &\le C'\eta^\gamma s^{1-\gamma}.
 \end{aligned}
\]
Here the constant $c=\int(b-b')\,d\mathrm{MA}_L(0)$ and the bound do not depend on
$\xi\in T_s$. Thus $|(b-b')(\xi)-c|\le C'\eta^\gamma s^{1-\gamma}$ for all $\xi\in T_s$, and for
$\xi_1,\xi_2\in T_s$ we obtain
\[
 |(b-b')(\xi_1)-(b-b')(\xi_2)|\le 2C'\eta^\gamma s^{1-\gamma}.
\]
So the oscillation of $b-b'$ on $T_s$ is at most $2C'\eta^\gamma s^{1-\gamma}$. By
\eqref{eq:pol-norming} we have $\sup_{T_s}b=\sup_{T_s}b'=0$. Hence
$\inf_{T_s}(b-b')\le0\le\sup_{T_s}(b-b')$, and $\|b-b'\|_{\sup,T_s}$ is at
most this oscillation. This proves \eqref{eq:pol-compare}.

By Lemmas~\ref{lem:pol-balls} and~\ref{lem:pol-taylor} we have
$-C_1mn\le a_n\le0$. Thus it suffices to prove
\eqref{eq:pol-conv} for $n$ sufficiently large. Put $s=m(n+1)$.
For $j=n,n+1$ we have $s\ge mj$, hence
$B_s(x)\subseteq B_{mj}(x)$. By \eqref{eq:pol-norming} and
\eqref{eq:pol-sandwich},
\[
 b_j(\xi_{x,s})=\sup_{B_s(x)}b_j
 \le\sup_{B_{mj}(x)}b_j\le a_j(x)\le a_j(\xi_{x,s}).
\]
By the choice of $b_j$ we have $\RJ_\mu(b_j)\le q^{-\alpha j}\le q^{-\alpha n}$ for
$j=n,n+1$. Since $a_j=A_jb_j$, the estimate preceding the lemma, applied with $j$ in place
of $n$, gives
\[
 \RJ_\mu(a_j)\le\RJ_\mu(b_j)+Cq^{-\alpha j}\le(1+C)q^{-\alpha n}.
\]
Thus
\[
 \max\{\RJ_\mu(b_j),\RJ_\mu(a_j)\}\le(1+C)q^{-\alpha n},
 \qquad j=n,n+1.
\]
For $n$ large we have $(1+C)q^{-\alpha n}\le1$. We apply
\eqref{eq:pol-compare} with $\eta=(1+C)q^{-\alpha n}$ and $s=m(n+1)$.
For example, with $b=a_{n+1}$ and $b'=b_n$ we obtain
\[
 a_{n+1}(x)-a_n(x)\le(a_{n+1}-b_n)(\xi_{x,s})
 \le C\eta^\gamma s^{1-\gamma}\le C'n^{1-\gamma}q^{-\alpha\gamma n}.
\]
Interchanging $n$ and $n+1$ with $s$ fixed and using density gives
the first bound in \eqref{eq:pol-conv}. The same comparison gives
the second since $\xi_{x,s}=\xi_{y,s}$ for $y\in B_s(x)$.

Since $q>1$, the right hand side of \eqref{eq:pol-conv} is summable.
Thus $a_n$ converges uniformly to a weight $u$ with
\[
 \|u-a_n\|_{\sup}\le\sum_{j\ge n}\|a_{j+1}-a_j\|_{\sup}
 \le C\sum_{j\ge n}j^{1-\gamma}q^{-\alpha\gamma j}
 \le C'n^{1-\gamma}q^{-\alpha\gamma n}.
\]
For distinct $x,y$ sufficiently close, choose $n$ so that
$q^{-m(n+2)}<\rho(x,y)\le q^{-m(n+1)}$. For $0<\beta<\alpha\gamma/m$,
by \eqref{eq:pol-conv} we have
\[
 \begin{aligned}
 |u(x)-u(y)|&\le 2\|u-a_n\|_{\sup}+|a_n(x)-a_n(y)|\\
 &\le C''n^{1-\gamma}q^{-\alpha\gamma n}
 \le C_\beta q^{-m\beta(n+2)}\le C_\beta\rho(x,y)^\beta,
 \end{aligned}
\]
since $\sup_{n\ge1}n^{1-\gamma}q^{-(\alpha\gamma-m\beta)n}<\infty$.
\end{proof}

\begin{proof}[Completion of the proof of Theorem~\ref{thm:main-polarization}]
The limit $u$ in Lemma~\ref{lem:pol-limit} is semipositive. Since $a_n=A_nb_n$,
by the bound for $\RJ_\mu(A_nb)$ above we have
\[
 0\le \RJ_\mu(a_n)\le \RJ_\mu(b_n)+Cq^{-\alpha n}
 \le (1+C)q^{-\alpha n}\longrightarrow0.
\]
Thus $\mathrm{MA}_L(a_n)\to\mu$ weakly by
\cite[Example~2.20 and Theorem~2.23]{BJ25}. By uniform convergence, we have $\mathrm{MA}_L(u)=\mu$. Since $u$ is H\"older continuous by
Lemma~\ref{lem:pol-limit}, we have $\mu\in\CM_{\rm h}(L)$.
\end{proof}

\noindent\emph{Remark.}
For continuous $v$ put $\omega_n=\sup_{\rho(x,y)\le q^{-n}}|v(x)-v(y)|$.
By Weil approximation $\omega_n\to0$. In Lemma~\ref{lem:pol-loss}
we can replace $q^{-\alpha n}$ by $\omega_n$.
Taking $\RJ_\mu(b_n)\le\omega_n+q^{-n}$ gives the bound
$C(1+n)^{1-\gamma}(\omega_n+q^{-n})^\gamma$ in \eqref{eq:pol-conv}.
Continuity alone gives no summable bound of this form.

\subsubsection*{Measures supported on skeleta}

The proof above uses the domination $\mu\le C_0\nu$ only to bound
$\int(A_nb-b)\,d\mu$ by Lemma~\ref{lem:pol-loss}. For
a measure supported on a skeleton, this integral vanishes for $n$ large, and we obtain the following result.

\begin{corollary}\label{cor:skeletal-holder}
Let $F$ be nonarchimedean, and let $\CX$ be a regular projective model of $X$ over
$\CO_F$ whose special fiber has simple normal crossings. Let $\mu$ be a Radon
probability measure supported on the skeleton $\Delta$ of $\CX$. Then
$\mu\in\CM_{\rm h}(L)$ for every ample line bundle $L$ on $X$. In particular,
$\mu\in\Prob_{\rm h}(X)$. Moreover, the solution $u$ of $\mathrm{MA}_L(u)=\mu$ is H\"older
continuous for every exponent; in particular it is Lipschitz for $\rho$.
\end{corollary}

\begin{proof}
We keep the notation above. Let $r:X^{\an}\to\Delta$ be the retraction; see
\cite[(3.1.5)]{MN15}. We first show that for all sufficiently large $n$ and every normalized Weil weight $b$ on
$L$ we have
\begin{equation}\label{eq:skeletal-regularization}
 A_nb=b\qquad\text{on }\Delta .
\end{equation}

Let $x\in X(\BC_F)$, and let $\tilde x$ be its reduction. Let $E_1,\ldots,E_k$ be
the components of the special fiber $\sum_EN_EE$ which contain $\tilde x$. Since $\CX$
is regular, each $E_i$ has a local equation $f_i$ at $\tilde x$, and
\[
 \varpi=u\prod_{i=1}^kf_i^{N_{E_i}}
\]
with a unit $u$ of the local ring of $\CX$ at $\tilde x$. Then $r(x)$
depends only on these components and on the numbers $|f_i(x)|$. Since $|u(x)|=1$
and $|f_i(x)|\le1$, we have $|f_i(x)|\ge|\varpi|$. The chordal distances of two projective embeddings are
comparable on small balls. Hence for $n$ large and $x'\in B_n(x)$, the points
$x$ and $x'$ have the same reduction and $|f_i(x')-f_i(x)|<|\varpi|$. It follows
that $|f_i(x')|=|f_i(x)|$. Thus $r$ is constant on $B_n(x)$.

Since $\CX$ is regular, $L$ extends to a line bundle on $\CX$. Let $h_\CX$ be the
corresponding model metric. By Musta\c{t}\u{a} and Nicaise
\cite[Proposition~3.1.6]{MN15}, we have $|s(x)|_{h_\CX}\le|s(r(x))|_{h_\CX}$ for
every section $s$ of a positive multiple of $L$.

Write $h_{L,0}=e^{-g}h_\CX$. The function $g$ is continuous, and it is constant on
$B_n(x)$ for $n$ large. By this inequality, $b\le(b+g)\circ r-g$ on
$X(\BC_F)$. Since $r$ and $g$ are constant on $B_n(x)$, by \eqref{eq:pol-sandwich}
we have
\[
 (A_nb)(x)\le\widehat b_n(x)\le(b+g)(r(x))-g(x)\qquad(x\in X(\BC_F)).
\]
Both ends are continuous on $X^{\an}$, so the inequality holds on $X^{\an}$ by density.
On $\Delta$ the right hand side is $b$. Since $A_nb\ge b$, this proves
\eqref{eq:skeletal-regularization}.

By \eqref{eq:skeletal-regularization} we have $\int(A_nb-b)\,d\mu=0$ for $n$
large. Fix one such $n$. For every normalized Weil weight $b$ on $L$,
Lemma~\ref{lem:pol-balls} and Lemma~\ref{lem:pol-taylor} give
$A_nb\ge\widehat b_{mn}\ge-C_1mn$, hence
\[
 \int(-b)\,d\mu=-\int A_nb\,d\mu\le C_1mn .
\]
Here $m$ and $n$ are fixed, so the right hand side is a constant independent of $b$.
By \hyperref[par:weil-approximation]{uniform approximation}, the bound
$\int(-b)\,d\mu\le C_1mn$ holds for every normalized continuous semipositive weight
$b$ on $L$. Thus $\mu$ has finite super dual energy. Since $\RF_{{\rm MA},L}(b)\le\sup b=0$, we also
have $\RE_{{\rm MA},L}(\mu)\le C_1mn$.
Moreover, we have $\RJ_\mu(A_nb)\le\RJ_\mu(b)$. Indeed, the first inequality in the display
before Lemma~\ref{lem:pol-limit} uses only $A_nb\ge b$ and the monotonicity of
$\RF_{{\rm MA},L}$, not the domination of $\mu$. It gives
\[
 \RJ_\mu(A_nb)\le\RJ_\mu(b)+\int(A_nb-b)\,d\mu=\RJ_\mu(b).
\]
Fix $K\ge1$. Now we check that the proof of Lemma~\ref{lem:pol-limit} applies to $\mu$ with
$\alpha=K$. That proof uses $\mu$ only through the following three facts.
\begin{enumerate}
\item $\RE_{{\rm MA},L}(\mu)<\infty$. This was shown above. It is needed for the comparison
claim \eqref{eq:pol-compare}, which otherwise uses only Lemma~\ref{lem:pol-balls} and
\cite{BJ25}.
\item For each $j$ there is a normalized Weil weight $b_j$ with $\RJ_\mu(b_j)\le q^{-Kj}$. This holds
since the infimum of $\RJ_\mu$ over normalized Weil weights is zero, by uniform approximation.
\item For $a_j=A_jb_j$ we have $\RJ_\mu(a_j)\le q^{-Kj}$ for $j$ large. This follows from
$\RJ_\mu(A_jb)\le\RJ_\mu(b)$ above. It replaces the bound
$\RJ_\mu(a_j)\le(1+C)q^{-\alpha j}$, which was the only place where the domination of $\mu$
entered.
\end{enumerate}
Hence \eqref{eq:pol-conv} holds with $\alpha=K$, and $a_j$ converges uniformly to a weight $u$.
As at the end of the proof of Lemma~\ref{lem:pol-limit}, $u$ is H\"older continuous for every
exponent $\beta<K\gamma/m$. Since $\RJ_\mu(a_j)\le q^{-Kj}\to0$, the end of the proof of
Theorem~\ref{thm:main-polarization} gives $\mathrm{MA}_L(u)=\mu$. Thus $\mu\in\CM_{\rm h}(L)$.
By uniqueness up to constants, the solution does not depend on $K$. Since $K$ is arbitrary, it is
H\"older continuous for every exponent. The last assertion follows by taking one term in the
definition of $\Prob_{\rm h}(X)$.
\end{proof}

\subsection{Big and nef classes}\label{ss:big-nef-calabi}

\smallskip\noindent\emph{Plan of the proof of Theorem~\ref{thm:main-calabi}.}
In this subsection and the next we prove Theorem~\ref{thm:main-calabi}. For ample
$L$ the proof is the variational method of \cite{BBGZ13} and \cite{BFJ15}. A
solution of the equation is a minimizer of $\Phi_\mu(h_0,\cdot)$. For a minimizing
sequence, the local Hodge index theorem bounds the functional $\RI$ of two members
by the distances of their values to the minimum, so the sequence is Cauchy. A limit
exists by compactness, and orthogonality shows that it solves the equation. When
$L$ is only nef and big, these tools are not available directly in the class of
$L$. We choose an ample $H$, work in the ample classes $L+sH$,
and let $s$ tend to zero. The point is to keep all constants independent of $s$.

In this subsection we give the definitions in the class of $L$: plurisubharmonic
weights, the Monge--Amp\`ere measures of bounded weights as limits in total
variation, the non-pluripolar product and the variational value. Then we compare
the class of $L$ with the ample classes $L+sH$. The estimate
\eqref{eq:energy-ample-perturbation} transfers the continuity of the energy along
monotone sequences (Lemma~\ref{lem:monotone-energy}), and the inequalities
\eqref{eq:fixed-class-IJ} and \eqref{eq:fixed-class-model-test} hold with constants
independent of $s$ because $(L+sH)^d\ge L^d>0$; this is where the bigness of $L$ is
used. Since a nef class has few continuous weights, we also show that bounded tests
give the same dual energy as continuous ones.

In \S\ref{ss:calabi-equation}, for a measure supported on a skeleton, we solve the
equation in $L+sH$ by Corollary~\ref{cor:skeletal-holder} and let $s$ tend to zero. A
general measure of finite dual energy is approximated by its retractions to skeleta
(Proposition~\ref{prop:skeletal-finite-functional}). For uniqueness we cannot use the
theorem of Yuan and Zhang, which concerns continuous metrics. Instead we apply the
H\"older estimate of Boucksom and Jonsson in the classes $L+\delta H$ and let $\delta$
tend to zero. Finally, condition (iii) rests on the fact that the finiteness of the energy of a
weight depends only on the class $[M]$ (Lemmas~\ref{lem:class-mixed},
\ref{lem:class-sum} and~\ref{lem:class-scaling}).

\phantomsection\label{par:big-nef-calabi}
Let $X$ be as in \S\ref{ss:ma-energy}, and let $L$ be a nef line
bundle on $X$ with a continuous semipositive reference metric $h_0$.
We first consider the unnormalized equation and functional, allowing
$L^d=0$. Let $H$ be an ample rational line bundle on $X$ with a
continuous semipositive metric $h_H$, and put
$\theta=c_1(L,h_0)$, $\eta=c_1(H,h_H)$ and $\theta_\delta=\theta+\delta\eta$.
We call an upper semicontinuous weight $\psi:X^{\rm an}\to[-\infty,+\infty)$,
finite at some point, \emph{$\theta$-plurisubharmonic} if the metric
$e^{-\psi}h_0\otimes h_H^\delta$ on the ample bundle $L+\delta H$ is
semipositive, possibly singular, for every rational $\delta>0$.
With the convention of \S\ref{ss:nef-bundles-classes}, this is the condition
$\theta+dd^c\psi=c_1(L,e^{-\psi}h_0)\ge0$ over any complete valued field.
If $\psi$ is continuous, then
$e^{-\psi}h_0=(e^{-\psi}h_0\otimes h_H^\delta)\otimes h_H^{-\delta}$ is
integrable, and its Monge--Amp\`ere measure $c_1(L,e^{-\psi}h_0)^d$ is
defined as for any integrable metric; see
\cite[\S1.3]{CL10}.

Continuous weights need nothing new, since their Monge--Amp\`ere measures are
defined as for any integrable metric. A new treatment is needed for bounded weights
which are not continuous, such as the truncations $\max\{\varphi,-t\}$ of solutions
in \S\ref{ss:calabi-equation}. Let $\psi$ be such a weight, and put
$\alpha_\delta=\theta_\delta+dd^c\psi$ for $\delta>0$.

Over $\BC$ the current $\theta+dd^c\psi$ is positive with bounded local potentials,
so $(\theta+dd^c\psi)^d$ is defined as a Bedford--Taylor measure without any
ampleness; see \cite[\S1]{BEGZ10}. By multilinearity of the Bedford--Taylor product,
\[
 \alpha_\delta^d=\sum_{j=0}^d\binom dj\delta^j\eta^j(\theta+dd^c\psi)^{d-j},
\]
so $\alpha_\delta^d$ converges to $(\theta+dd^c\psi)^d$ in total variation as
$\delta\downarrow0$.

At a nonarchimedean place there is no such direct definition in the class of $L$.
Instead we note that $\psi$ is $\theta_\delta$-plurisubharmonic for every $\delta>0$,
and that $\alpha_\delta^d$ is defined in the ample class $L+\delta H$ by
\cite[Theorem~2.22]{Wu26}, writing $\psi$ relative to a semipositive model metric in
that class. For $0<s<\delta$ we have
\[
 \alpha_\delta^d-\alpha_s^d
 =(\delta-s)\eta\sum_{j=0}^{d-1}\alpha_\delta^j\alpha_s^{d-1-j}\ge0 .
\]
Hence, writing $\|\cdot\|_{\rm TV}$ for the total variation norm of a signed measure,
\[
 \|\alpha_\delta^d-\alpha_s^d\|_{\rm TV}
 =(L+\delta H)^d-(L+sH)^d .
\]
Here the total variation of the positive measure $\alpha_\delta^d-\alpha_s^d$ is its total mass.
Thus $\alpha_\delta^d$ converges in total variation as $\delta\downarrow0$. We take
this limit as the definition of $(\theta+dd^c\psi)^d$. The same argument, changing
one factor at a time, applies to mixed products. For continuous $\psi$ the limit is
the product of integrable metrics, by the same multilinearity. Since restriction to
a Borel set
preserves convergence in total variation, the locality of the maximum
\cite[Theorem~2.23(1)]{Wu26} passes to the nef class.

For an arbitrary $\theta$-plurisubharmonic weight $\varphi$ put
$\varphi_t=\max\{\varphi,-t\}$.
By locality the measures
$\mathbf 1_{\{\varphi>-t\}}(\theta+dd^c\varphi_t)^d$ increase with $t$,
and the \emph{non-pluripolar product}
$\langle(\theta+dd^c\varphi)^d\rangle=\langle c_1(L,e^{-\varphi}h_0)^d\rangle$
is their limit as $t\to\infty$. It has mass at most $L^d$ and puts no
mass on $\{\varphi=-\infty\}$. Over $\BC$ this is
\cite[Definition~1.1]{BEGZ10}, and at a nonarchimedean place, for weights
of finite energy in an ample class, \cite[Definition~6.4]{BFJ15}.

\phantomsection\label{par:unnormalized-variational-value}
For a bounded $\theta$-plurisubharmonic weight $\varphi$ we define the height
functional by the same formula \eqref{eq:H-functional}, with the mixed products
defined above:
\[
 \Phi_\mu(h_0,e^{-\varphi}h_0)
   =L^d\int\varphi\,d\mu
     -\frac1{d+1}\sum_{i=0}^d\int\varphi\,(\theta+dd^c\varphi)^i\theta^{d-i}.
\]
For continuous weights this is the height functional of \S\ref{ss:local-metrics}.
For a possibly unbounded weight $\varphi$ of this class, its \emph{variational value}
relative to $h_0$ is
\[
 \Phi_\mu(h_0,e^{-\varphi}h_0)=\lim_{t\to\infty}\Phi_\mu(h_0,e^{-\varphi_t}h_0),
 \qquad \varphi_t=\max\{\varphi,-t\},
\]
whenever this limit exists.

If $L^d=0$, the mixed measures are positive of mass zero. Thus
$\Phi_\mu(h_0,e^{-\varphi_t}h_0)=0$ for every $t$ and the variational value
is zero even when $\int\varphi\,d\mu=-\infty$. The non-pluripolar
product likewise vanishes.

Henceforth in this subsection assume $L^d>0$, so $L$ is big and nef.
For a possibly singular $\theta$-plurisubharmonic weight $u$ put
$\mathrm{MA}_L(u)=\langle(\theta+dd^cu)^d\rangle/L^d$.
We write $\RF_\delta=\RF_{{\rm MA},h_0\otimes h_H^\delta}$
and $\RE_\delta=\RE_{{\rm MA},h_0\otimes h_H^\delta}$ for the
Monge--Amp\`ere functional and dual energy in the ample class
$L+\delta H$, normalized by $(L+\delta H)^d$. For a
$\theta$-plurisubharmonic $u$ with $\sup u=0$, we write
$e^{-u}h_0\in\CE^1(L)$ if
$\inf_{t>0}\RF_{{\rm MA},h_0}(u_t)>-\infty$, where $u_t=\max\{u,-t\}$.
When $e^{-u}h_0\in\CE^1(L)$ and $u\in L^1(\mu)$, its variational
value is $L^d(\int u\,d\mu-\RF_{{\rm MA},h_0}(u))$, by the
definition of the energy by truncation and monotone convergence.
\phantomsection\label{par:fixed-class-dual-energy}%
For a Radon probability measure $\mu$, its \emph{Monge--Amp\`ere dual energy
in the class of $L$} is
\[
 \RE_{{\rm MA},h_0}(\mu)=
 \sup_\varphi\left(\RF_{{\rm MA},h_0}(\varphi)-\int\varphi\,d\mu\right),
\]
where $e^{-\varphi}h_0$ runs over the continuous semipositive metrics on $L$.
Under the local hypotheses the same supremum is obtained with bounded
$\theta$-plurisubharmonic weights; see
Lemma~\ref{lem:bounded-tests} below.
From now on in this subsection we assume that $X$ satisfies the
\hyperref[par:local-calabi-hypotheses]{local hypotheses}, and we choose $H$ very
ample, with the Fubini--Study metric $h_H$ over $\BC$ or the standard model metric at
a nonarchimedean place. Put $\theta=c_1(L,h_0)$, $\eta=c_1(H,h_H)$ and
$\theta_s=\theta+s\eta$. For rational $s\ge0$, let $\RF_s$ and
$\mathrm{MA}_{L+sH}$ denote the
normalized Monge--Amp\`ere functional and measure in $L+sH$ with
reference metric $h_0\otimes h_H^s$.
Write $\RF=\RF_0$ and $\RE(\nu)=\RE_{{\rm MA},h_0}(\nu)$.
For $0\le s\le\delta$ and a $\theta_s$-plurisubharmonic weight $|w|\le B$ we have
\begin{equation}\label{eq:energy-ample-perturbation}
 \big|(L+\delta H)^d \RF_\delta(w)-(L+sH)^d \RF_s(w)\big|
 \le B\big((L+\delta H)^d-(L+sH)^d\big).
\end{equation}
Indeed, put $\alpha_r=\theta_r+dd^cw$ for $s\le r\le\delta$. Then
$(L+rH)^d\RF_r(w)=\frac1{d+1}\sum_{i=0}^d\int w\,\alpha_r^i\theta_r^{d-i}$, and
differentiating in $r$ we obtain
\[
 \frac{d}{dr}\Bigl((L+rH)^d\RF_r(w)\Bigr)=\int w\,\eta\wedge\sum_{j=0}^{d-1}\alpha_r^j\theta_r^{d-1-j},
\]
since the coefficient of $\alpha_r^j\theta_r^{d-1-j}\eta$ is $\frac{(j+1)+(d-j)}{d+1}=1$. The measure on
the right is positive of mass $d\,H\cdot(L+rH)^{d-1}=\frac{d}{dr}(L+rH)^d$. Integrating from $s$ to
$\delta$ gives \eqref{eq:energy-ample-perturbation}.

For bounded $\theta_s$-plurisubharmonic weights $p,q$ write
\[
 \RJ^s_p(q)=\RF_s(p)-\RF_s(q)+\int(q-p)\,d\mathrm{MA}_{L+sH}(p),\qquad
 \RI_s(p,q)=\RJ^s_p(q)+\RJ^s_q(p).
\]
Write $\alpha_p=\theta_s+dd^cp$, and define $\alpha_q$ similarly. Put $f=q-p$. Then
\[
 \begin{aligned}
 \RI_s(p,q)&=-\frac{1}{(L+sH)^d}\int f\,dd^cf\wedge\sum_{j=0}^{d-1}\alpha_p^j\alpha_q^{d-1-j},\\
 \RJ^s_p(q)&=-\frac{1}{(d+1)(L+sH)^d}\int f\,dd^cf\wedge\sum_{j=0}^{d-1}(j+1)\,\alpha_p^j\alpha_q^{d-1-j}.
 \end{aligned}
\]
By the local Hodge index theorem \cite[Theorem~2.1]{YZ17}, each integral
$-\int f\,dd^cf\wedge\alpha_p^j\alpha_q^{d-1-j}$ is nonnegative. Since the
coefficients $j+1$ lie between $1$ and $d$, we obtain
\begin{equation}\label{eq:fixed-class-IJ}
 0\le \RJ^s_p(q)\le \RI_s(p,q)\le(d+1)\RJ^s_p(q).
\end{equation}
For $s=0$ the same identities follow from the ample case by
multilinearity. We omit the superscript and subscript $s$ on $\RJ$ and $\RI$
when $s=0$.

At a nonarchimedean place, for every model function $g$ we also have
\begin{equation}\label{eq:fixed-class-model-test}
 \left|\int g\,d(\mathrm{MA}_{L+sH}(p)-\mathrm{MA}_{L+sH}(q))\right|\le C_g \RI_s(p,q)^{1/2}
 \qquad (0\le s\le1).
\end{equation}
To see the uniformity in $s$, expand the difference of the two powers,
integrate by parts and apply Cauchy--Schwarz against the positive mixed
products $S=\alpha_q^j\alpha_p^{d-1-j}$. The Dirichlet terms for $q-p$ sum to
$\RI_s(p,q)$ by the formula above. Choose a semipositive
model form $\kappa$ with $dd^cg\ge-\kappa$, by adding a sufficiently
ample model bundle. The Dirichlet term for $g$ is
$-\int(g-\inf g)\,dd^cg\wedge S\le(\sup g-\inf g)\int\kappa\wedge S$.
Let $K$ be the line bundle on $X$ underlying $\kappa$. Since $K$, $L$ and $H$
are nef, for $0\le s\le1$ we have
\[
 \int\kappa\wedge S=K\cdot(L+sH)^{d-1}\le K\cdot(L+H)^{d-1},\qquad
 (L+sH)^d\ge L^d>0 .
\]
Thus $C_g$ may be chosen independently of $s$, $p$ and $q$.
For the bounded mixed products, integration by parts and locality in
ample classes we use \cite[\S\S3--6]{BFJ15}, with \cite[\S9]{GJKM19}
and \cite[\S8]{FGK25} under our hypotheses in positive residue characteristic.

\smallskip\noindent\emph{Monotone continuity of the energy.}
We now show that the energy is continuous along bounded monotone sequences. At a
nonarchimedean place we use the following facts about uniformly bounded
plurisubharmonic weights on an ample line bundle $M$.
\begin{enumerate}[label=\textup{(\alph*)},itemsep=0pt,topsep=2pt]
\item If $w_n$ increases and $w=(\sup_nw_n)^*$, then $w_n$ converges to $w$ on each
skeleton; see \cite[Theorems~7.10--7.11]{BFJ16}.
\item The energy $\RF_{{\rm MA},M}$ is upper semicontinuous for convergence on
skeleta; see \cite[Proposition~6.2]{BFJ15}.
\item The energy $\RF_{{\rm MA},M}$ and the integrals of these weights against mixed
Monge--Amp\`ere measures are continuous along decreasing nets; see
\cite[Theorem~3.1 and Proposition~6.2]{BFJ15}.
\end{enumerate}
In positive residue characteristic, see also \cite[\S9]{GJKM19} and
\cite[\S8]{FGK25}.

\begin{lemma}\label{lem:increasing-integrals}
Let $M$ be ample over a nonarchimedean field, and let $w_n$ be a uniformly bounded
increasing sequence of plurisubharmonic weights on $M$. Put $w=(\sup_nw_n)^*$. Then
for every bounded plurisubharmonic weight $u$ on $M$ we have
\[
 \int(w-w_n)\,d\mathrm{MA}_M(u)\longrightarrow0 .
\]
\end{lemma}

\begin{proof}
By fact (a), $w_n$ converges to $w$ on each skeleton. Let
$u_j$ be uniformly bounded semipositive model weights which decrease to $u$. The
measure $\mathrm{MA}_M(u_j)$ is supported on finitely many divisorial points, so for
fixed $j$ we have $\int(w-w_n)\,d\mathrm{MA}_M(u_j)\to0$.

To replace $u_j$ by $u$, we use the Cauchy--Schwarz inequality as in
\eqref{eq:fixed-class-model-test}. Put $f=w-w_n$, and let $T=\alpha_u^k\alpha_{u_j}^{d-1-k}$ be
one of the mixed products that appear, where $\alpha_v$ is the curvature of the metric with weight $v$. Suppose that
$|w_n|\le B$ for all $n$, so that $|w|\le B$ and $|f|\le2B$. Since
$dd^cf=\alpha_w-\alpha_{w_n}$, the Dirichlet term of $f$ against $T$ satisfies
\[
 0\le-\int f\,dd^cf\wedge T=\int f\,(\alpha_{w_n}-\alpha_w)\wedge T
 \le\int|f|\,(\alpha_{w_n}+\alpha_w)\wedge T\le4B\,M^d,
\]
where the first inequality is the local Hodge index theorem and the last holds because
$\alpha_{w_n}\wedge T$ and $\alpha_w\wedge T$ are positive measures of mass $M^d$. The
Dirichlet terms of $u-u_j$ against the same mixed products add up to $M^d\,\RI(u_j,u)$.
Hence by integration by parts and the Cauchy--Schwarz inequality there is a constant
$C$, depending only on $B$, $d$ and $M^d$, such that
\[
 \Bigl|\int(w-w_n)\,d\bigl(\mathrm{MA}_M(u)-\mathrm{MA}_M(u_j)\bigr)\Bigr|
 \le C\,\RI(u_j,u)^{1/2},
\]
with $\RI$ taken in the class of $M$. By fact (c), we have $\RI(u_j,u)\to0$. The lemma follows by letting
first $n$ and then $j$ tend to infinity.
\end{proof}

\begin{lemma}\label{lem:monotone-energy}
Let $w_n$ be a uniformly bounded sequence of $\theta$-plurisubharmonic weights which
decreases to $w$, or increases with $w=(\sup_nw_n)^*$. Then $\RF(w_n)\to\RF(w)$.
\end{lemma}

\begin{proof}
We first reduce to ample classes. Suppose that $|w_n|\le B$. For rational $\delta>0$
the weights $w_n$ and $w$ are also $\theta_\delta$-plurisubharmonic. By
\eqref{eq:energy-ample-perturbation} with $s=0$, if $\RF_\delta(w_n)\to\RF_\delta(w)$,
then
\[
 \limsup_n L^d\,|\RF(w_n)-\RF(w)|\le2B\big((L+\delta H)^d-L^d\big).
\]
The right hand side tends to zero with $\delta$. Hence it suffices to prove the lemma
for weights on an ample bundle $M$ with normalized energy $\RF_{{\rm MA},M}$.

Over $\BC$ the lemma follows from Bedford--Taylor theory; see
\cite[\S\S1--2]{BEGZ10}. At a nonarchimedean place, if $w_n$ decreases, the lemma is
fact (c). Suppose that $w_n$ increases. Fact (c) does not apply, and we reduce the
assertion in two steps to Lemma~\ref{lem:increasing-integrals}.

First, since $\RJ_{w_n}(w)\ge0$, we have
\[
 0\le\RF_{{\rm MA},M}(w)-\RF_{{\rm MA},M}(w_n)\le\int(w-w_n)\,d\mathrm{MA}_M(w_n)
 =\RI(w_n,w)+\int(w-w_n)\,d\mathrm{MA}_M(w).
\]
The last integral tends to zero by Lemma~\ref{lem:increasing-integrals} with $u=w$. So it
suffices to show that $\RI(w_n,w)\to0$.

Second, by \eqref{eq:fixed-class-IJ} we have $\RI(w_n,w)\le(d+1)\RJ_{w_n}(w)$. So it suffices
to show that $\RJ_{w_n}(w)\to0$. For this we want to study the limit of $\RJ_{w_n}(w_m)$ using the formula
$$\RJ_{w_n}(w_m)=\RF_{{\rm MA},M}(w_n)-\RF_{{\rm MA},M}(w_m)+\int(w_m-w_n)\,d\mathrm{MA}_M(w_n).$$
Put $e=\lim_n\RF_{{\rm MA},M}(w_n)$, which exists and satisfies $e\le\RF_{{\rm MA},M}(w)$ by
monotonicity of the energy, and use $\int w_m\,d\mathrm{MA}_M(w_n)\to\int w\,d\mathrm{MA}_M(w_n)$
by Lemma~\ref{lem:increasing-integrals} with $u=w_n$. Thus $\RJ_{w_n}(w_m)$ tends to
$\RJ_{w_n}(w)+\RF_{{\rm MA},M}(w)-e\ge\RJ_{w_n}(w)$. Therefore it suffices to prove that
$$\lim _{n\to\infty}\lim _{m\to \infty }\RJ_{w_n}(w_m)=0.$$

Let $m\ge n$. Since $w_n-w_m\le0$, by
the definition of $\RJ$ we have
\[
 \RJ_{w_m}(w_n)\le\RF_{{\rm MA},M}(w_m)-\RF_{{\rm MA},M}(w_n).
\]
Since $\RI$ is symmetric, by \eqref{eq:fixed-class-IJ} we obtain
\[
 \RJ_{w_n}(w_m)\le \RI(w_n,w_m)\le(d+1)\RJ_{w_m}(w_n)
 \le(d+1)\bigl(\RF_{{\rm MA},M}(w_m)-\RF_{{\rm MA},M}(w_n)\bigr).
\]
Letting $m\to\infty$ and then $n\to \infty$, we see
$$\lim _{n\to\infty}\lim _{m\to \infty }\RJ_{w_n}(w_m)=0.$$
\end{proof}

\phantomsection\label{par:fixed-class-bounded-tests}
\smallskip\noindent\emph{Continuous and bounded tests.}
The dual energy $\RE$ is defined with continuous test weights. The weights that occur
in \S\ref{ss:calabi-equation} are only bounded, or in $\CE^1(L)$, so we need the
following lemma.

\begin{lemma}\label{lem:bounded-tests}
Let $\nu$ be a Radon probability measure on $X^{\rm an}$. For every bounded
$\theta$-plurisubharmonic weight $v$ we have
\[
 \RE(\nu)\ge\RF(v)-\int v\,d\nu .
\]
Thus the supremum defining $\RE(\nu)$ is the same over bounded
$\theta$-plurisubharmonic weights. Moreover, if $\RE(\nu)<\infty$, then every weight
$v$ with $e^{-v}h_0\in\CE^1(L)$ lies in $L^1(\nu)$ and satisfies the same inequality.
\end{lemma}

\begin{proof}
Let $v$ be a bounded $\theta$-plurisubharmonic weight. Both sides of the inequality
change by the same constant when we add a constant to $v$, so we may assume that
$-T\le v\le0$. By Kodaira's lemma we may write $L=cH+D$ as $\BQ$-line bundles, with
$c>0$ rational and $D$ an effective $\BQ$-divisor. Write $\bar L=(L,h_0)$ and $\bar H=(H,h_H)$, and give $\CO(D)$ the metric of
$\bar D=\bar L-c\bar H$. Let $s_D$ be the canonical section of $\CO(D)$, and put
$\rho=\log|s_D|$. Then
$\rho=-\infty$ exactly on $D$, and $\rho$ is $\theta$-plurisubharmonic with
$\theta+dd^c\rho\ge c\eta$. Adding a constant to $\rho$, we may assume that $\rho\le-T$.
For rational $0<t<1$ put $\delta=tc/(1-t)$ and
\[
 v_t=\max\{(1-t)v+t\rho,-T\}.
\]
This is a bounded $\theta$-plurisubharmonic weight, and $v_t\le v$ since
$\rho\le-T\le v$. We reduce the inequality in two steps.

First, as $t\downarrow0$, $v_t$ increases to $v$ off $D$. Over $\BC$ the regularized
limit is $v$, since plurisubharmonic weights are determined off a divisor. At a
nonarchimedean place equality holds at every divisorial point, so the same conclusion
follows from the order criterion on skeleta after ample perturbation. Hence
$\RF(v_t)\to\RF(v)$ by the increasing case of Lemma~\ref{lem:monotone-energy}. Since $\int v_t\,d\nu\le\int v\,d\nu$,
it suffices to prove that $\RE(\nu)\ge\RF(v_t)-\int v_t\,d\nu$ for every $t$.

Second, fix $t$. Regularize $v$ from above by continuous $\theta_\delta$-plurisubharmonic
weights $v_j$ in the ample class $L+\delta H$ \cite{BK07}, \cite[\S8]{BFJ16},
\cite[\S9]{GJKM19}, \cite[\S8]{FGK25}, and put
\[
 v_{t,j}=\max\{(1-t)v_j+t\rho,-T\}.
\]
We show below that the $v_{t,j}$ are weights of continuous semipositive metrics on $L$.
Then they are allowed tests in the definition of $\RE(\nu)$, so
$\RE(\nu)\ge\RF(v_{t,j})-\int v_{t,j}\,d\nu$. Since $v_{t,j}$ decreases to $v_t$ as
$j\to\infty$, the energies converge by the decreasing case of
Lemma~\ref{lem:monotone-energy}, which transfers fact (c) to the class of $L$, and the
integrals converge by monotone convergence. This gives the inequality for $v_t$.

It remains to show that the $v_{t,j}$ are weights of continuous semipositive metrics on
$L$. For a weight $\varphi$ write $\bar L(\varphi)=\bar L+\overline{\CO}(\varphi)$ for $L$ with
the metric $e^{-\varphi}h_0$, and similarly for $\bar H$ and $\bar D$. Since $(1-t)\delta=tc$
and $\bar D=\bar L-c\bar H$, we have
\begin{equation}\label{eq:bounded-tests-product}
 \bar L\bigl((1-t)v_j+t\rho\bigr)
 =(1-t)\bigl(\bar L+\delta\bar H\bigr)(v_j)+t\,\bar D(\rho).
\end{equation}
Here $(\bar L+\delta\bar H)(v_j)$ is a continuous semipositive metrized bundle on $L+\delta H$,
and $\bar D(\rho)$ is $\CO(D)$ with the singular metric in which $|s_D|=1$. The second entry
$-T$ of the maximum defining $v_{t,j}$ gives $\bar L(-T)$.

Over $\BC$ the left hand side of \eqref{eq:bounded-tests-product} has positive curvature
as a current, since both terms on the right do, and $\bar L(-T)$ is continuous and semipositive. The maximum is plurisubharmonic,
and it is continuous across $D$ since the first entry tends to $-\infty$ there.

At a nonarchimedean place, approximate the metric of weight $v_j$ uniformly by
\hyperref[par:weil-approximation]{Weil metrics}, with weights
\[
 w=\frac1m\max_i\log|\sigma_i|,\qquad \sigma_i\in H^0\bigl(X,m(L+\delta H)\bigr).
\]
Choose $n$ such that $n(1-t)/m$ is an integer and $ntD$ is an integral divisor, and put
$s_i=\sigma_i^{\,n(1-t)/m}s_D^{\,nt}$, a section of $n(1-t)(L+\delta H)+ntD=nM$. By
\eqref{eq:bounded-tests-product},
\[
 \frac1n\max_i\log|s_i|=(1-t)w+t\rho ,
\]
which differs from the first entry by $(1-t)(w-v_j)$, hence approximates it uniformly.
Approximate $\bar L(-T)$ by nef model
metrics, given by a nef model $\mathcal L$ of $nM$. The maximum metric is then defined
by the fractional sheaf
\[
 \mathcal L+\sum_i\CO\cdot s_i ,
\]
which becomes invertible after blowing up its base ideal. It is a quotient of the
pullback of $\mathcal L\oplus\CO^{\oplus N}$, where $N$ is the number of the $s_i$, hence
it is nef on the special fiber. These maximum metrics converge uniformly to the metric of
weight $v_{t,j}$, which is continuous across $D$ by truncation.

Finally, suppose that $\RE(\nu)<\infty$, and let $e^{-v}h_0\in\CE^1(L)$ with $\sup v=0$.
For $k>0$ put $v^{(k)}=\max\{v,-k\}$. By the first part applied to the bounded weight
$v^{(k)}$, and by monotonicity of $\RF$,
\[
 \int(-v^{(k)})\,d\nu\le\RE(\nu)-\RF(v^{(k)})\le\RE(\nu)-\RF(v)<\infty .
\]
Letting $k\to\infty$, by monotone convergence $v\in L^1(\nu)$, and since
$\RF(v^{(k)})\to\RF(v)$ we obtain $\RE(\nu)\ge\RF(v)-\int v\,d\nu$.
\end{proof}

\subsection{Monge--Amp\`ere equations for nef and big line bundles}\label{ss:calabi-equation}

We work under the hypotheses of Theorem~\ref{thm:main-calabi}, with the notation of
\S\ref{ss:big-nef-calabi}.

\begin{proposition}\label{prop:skeletal-finite-functional}
In the nonarchimedean case, assume that $\RE(\mu)<\infty$. Then
there is a metric $e^{-u}h_0\in\CE^1(L)$ with $\mathrm{MA}_L(u)=\mu$.
If $\mu$ is supported on the skeleton of a regular projective model with simple
normal crossings, $u$ may be chosen bounded.
\end{proposition}

\begin{proof}
Let us explain the strategy. We first assume that $\mu$ is supported on a
skeleton. In this case we solve the equation in the ample classes $L+sH$ by
Corollary~\ref{cor:skeletal-holder} and let $s$ tend to zero. For a general measure $\mu$, we approximate $\mu$
by its retractions to skeleta. The finiteness of $\RE(\mu)$ then controls
the convergence of the corresponding solutions.

\smallskip\noindent\emph{A measure supported on a skeleton.}
Suppose first that $\mu=\nu$ is supported on one skeleton $\Delta$.
For rational $s\downarrow0$, by Corollary~\ref{cor:skeletal-holder} applied to a
multiple of the ample class $L+sH$, there is a continuous $\theta_s$-plurisubharmonic
weight $u_s$ with $\sup u_s=0$ and $\mathrm{MA}_{L+sH}(u_s)=\nu$. We show that a
limit $u$ of the $u_s$ as $s\to0$ solves $\mathrm{MA}_L(u)=\nu$, in four steps.
\begin{enumerate}
\item The $u_s$ are uniformly bounded: $-T\le u_s\le0$ for a constant $T$.
\item A subnet of the $u_s$ converges, in a compact space of plurisubharmonic weights, to a
bounded weight $u$ which is $\theta_\delta$-plurisubharmonic for every $\delta>0$.
\item The energies converge. By the perturbation estimate \eqref{eq:energy-ample-perturbation}
and upper semicontinuity, $\RJ^s_{u_s}(u)\to0$.
\item By \eqref{eq:fixed-class-IJ} and \eqref{eq:fixed-class-model-test}, this gives
$\int g\,d(\mathrm{MA}_{L+sH}(u)-\nu)\to0$ for every model function $g$. Since
$\mathrm{MA}_{L+sH}(u)\to\mathrm{MA}_L(u)$ by multilinearity, we obtain $\mathrm{MA}_L(u)=\nu$.
\end{enumerate}

For step (1), note that for $s\le1$ these
weights are $\theta_1$-plurisubharmonic. By the compactness of normalized
$\theta_1$-plurisubharmonic weights on the skeleton $\Delta$ \cite[Theorem~7.10]{BFJ16},
there is a constant $T>0$ such that
\[
 u_s>-T\quad\text{on }\Delta\qquad\text{for all }s\le1 .
\]

We extend this bound to $X^{\rm an}$ by truncation. The truncation $\max\{u_s,-T\}$ is again $\theta_s$-plurisubharmonic with supremum zero,
and it equals $u_s$ on the open set $\{u_s>-T\}$, which contains $\Delta$. By locality,
\[
 \mathrm{MA}_{L+sH}\bigl(\max\{u_s,-T\}\bigr)=\nu\quad\text{on }\{u_s>-T\}.
\]
Since $\nu$ is supported on $\Delta$, the right hand side has total mass $1$ on this set.
Both measures are probabilities, so they are equal on $X^{\rm an}$. Replacing $u_s$ by
$\max\{u_s,-T\}$, we may thus suppose that $-T\le u_s\le0$ on $X^{\rm an}$ for all $s\le1$.

For step (2), we use the following space. For rational $\delta>0$, let
\[
 \mathrm{PSH}_0(L+\delta H)
\]
be the set of $\theta_\delta$-plurisubharmonic weights $u$ with $\sup u=0$, with the
topology of uniform convergence on each skeleton. No energy condition is imposed, so
$\mathrm{PSH}_0(L+\delta H)$ is not contained in $\CE^1$.

We use three facts from \cite{BFJ16}. First, a weight in this space is determined by its
values on skeleta. Indeed, it is the decreasing limit of its compositions with the
retractions onto finer and finer skeleta \cite[Proposition~7.6]{BFJ16}. Second,
$\mathrm{PSH}_0(L+\delta H)$ is compact for the topology of pointwise convergence on
quasimonomial points \cite[Theorem~7.10]{BFJ16}. Third, on each skeleton these weights form an
equicontinuous family \cite[Corollary~7.8]{BFJ16}. So pointwise convergence on quasimonomial
points agrees with uniform convergence on each skeleton, and the space is compact.

These results are stated in \cite{BFJ16} for a model reference metric. They also hold for the
continuous reference $h_0\otimes h_H^\delta$. Indeed, the change of weight $b$ between the two
references is continuous. So it is a uniform limit of model functions, by the theorem of
Gubler \cite[\S A.6.2]{YZ26}. Hence $u\mapsto u+b$ preserves the topology, and $\sup u=0$
remains a closed condition.

For $\delta\le\delta'$, every $\theta_\delta$-plurisubharmonic weight is
$\theta_{\delta'}$-plurisubharmonic. So
$\mathrm{PSH}_0(L+\delta H)\subset\mathrm{PSH}_0(L+\delta' H)$, and the topologies agree.
The weights $u_s$ with $s\le1$ lie in the compact space $\mathrm{PSH}_0(L+H)$. So a subnet
converges in it to a weight $u$. Retain the index $s$ for this subnet.

For each rational $\delta>0$, the tail of the subnet with $s\le\delta$ lies in the compact,
hence closed, subspace $\mathrm{PSH}_0(L+\delta H)$. So $u\in\mathrm{PSH}_0(L+\delta H)$.
Thus $u$ is $\theta_\delta$-plurisubharmonic for every $\delta>0$, and $\sup u=0$. Moreover
$-T\le u\le0$ on each skeleton, since this holds for the $u_s$. Since $u$ is determined by
its values on skeleta, this holds on $X^{\rm an}$. In particular $u$ is bounded, and
$e^{-u}h_0\otimes h_H^\delta\in\CE^1(L+\delta H)$ for every $\delta>0$.

For step (3), fix $\delta>0$. Apply \eqref{eq:energy-ample-perturbation} to $u_s$, and use
upper semicontinuity of $\RF_\delta$ along the subnet. This gives
\[
 L^d\limsup_{s\downarrow0}\RF_s(u_s)
 \le (L+\delta H)^dF_\delta(u)+T\big((L+\delta H)^d-L^d\big).
\]
Letting $\delta\downarrow0$ yields $\limsup_s \RF_s(u_s)\le \RF(u)$. Since $u_s\to u$
uniformly on $\Delta$ and $\RF_s(u)\to \RF(u)$, we obtain
\[
 0\le \RJ^s_{u_s}(u)=\RF_s(u_s)-\RF_s(u)+\int(u-u_s)\,d\nu\longrightarrow0.
\]

For step (4), \eqref{eq:fixed-class-IJ} gives $\RI_s(u_s,u)\to0$. Then
\eqref{eq:fixed-class-model-test} gives $\int g\,d(\mathrm{MA}_{L+sH}(u)-\nu)\to0$ for every
model function $g$. Since $u$ is a fixed bounded weight,
$\mathrm{MA}_{L+sH}(u)\to\mathrm{MA}_L(u)$ by multilinearity. Density of model functions gives
$\mathrm{MA}_L(u)=\nu$. This argument applies to every probability measure supported
on $\Delta$.

\smallskip\noindent\emph{An arbitrary measure of finite dual energy.}
We approximate $\mu$ by its push-forwards to skeleta in the class of $L$.
Choose a model metric $h'_L$ on $L$ such that $h'_L\otimes h_H$ is
semipositive on $L+H$, and write $h_0=e^{-b}h'_L$. Order by domination
the regular projective models with simple normal crossings dominating a
common model of $h'_L$ and $h_H$. Denote
their retractions by $r_i:X^{\rm an}\to\Delta_i$ and put $\mu_i=(r_i)_*\mu$.
Model functions factor through sufficiently high retractions and are
uniformly dense in $C^0(X^{\rm an})$, so $\mu_i\to\mu$ weakly. The
preceding case gives a bounded
$\theta$-plurisubharmonic weight $u_i$ of supremum zero with
$\mathrm{MA}_L(u_i)=\mu_i$.

For each $\theta$-plurisubharmonic $v$, the weight $v+b$ is
plurisubharmonic for the model reference on $L+H$. By \cite[Propositions~7.5(ii) and 7.6]{BFJ16}, for $j\ge i$,
\[
 (v+b)\circ r_i\ge(v+b)\circ r_j\ge v+b .
\]
Since $\mu_i=(r_i)_*\mu$, integrating against $\mu$ gives, for every bounded
$\theta$-plurisubharmonic $v$ and $j\ge i$,
\[
 \int(v+b)\,d\mu_i\ \ge\ \int(v+b)\,d\mu_j\ \ge\ \int(v+b)\,d\mu .
\]
Writing
\[
 a_i=\RE(\mu_i)-\int b\,d\mu_i=\sup_v\Bigl(\RF(v)-\int(v+b)\,d\mu_i\Bigr),
\]
where $v$ runs over the tests, and taking the supremum over $v$, we get
\[
 a_i\le a_j\le \RE(\mu)-\int b\,d\mu .
\]
Write $a=\sup_i a_i$. By concavity and Lemma~\ref{lem:bounded-tests} applied to the
bounded test $u_i$, we have $\RE(\mu_i)=\RF(u_i)-\int u_i\,d\mu_i$. Since
$\mathrm{MA}_L(u_j)=\mu_j$, the definition of $\RJ$ gives
\[
 \RJ_{u_j}(u_i)=\RE(\mu_j)-\RF(u_i)+\int u_i\,d\mu_j
 =\RE(\mu_j)-\RE(\mu_i)+\int u_i\,d(\mu_j-\mu_i).
\]
Substituting $\RE(\mu_j)-\RE(\mu_i)=a_j-a_i+\int b\,d(\mu_j-\mu_i)$, and applying the
comparison of integrals above to $v=u_i$, we obtain
\[
 \RJ_{u_j}(u_i)=a_j-a_i+\int(u_i+b)\,d(\mu_j-\mu_i)\le a_j-a_i .
\]
Hence by \eqref{eq:fixed-class-IJ} we have $\RI(u_i,u_j)\le(d+1)(a_j-a_i)$.

As in the skeletal case, a subnet of the $u_j$ converges uniformly on
each skeleton to a $\theta$-plurisubharmonic weight $u$ of supremum zero.
On bounded normalized weights $\RF$ is upper semicontinuous by
\eqref{eq:energy-ample-perturbation} and upper semicontinuity in each
ample class. For a general normalized weight $w$ use
$\RF(w)=\inf_t \RF(\max\{w,-t\})$, since truncation is continuous on each
skeleton. Fix $i$. For $j\ge i$, by \eqref{eq:fixed-class-IJ} and the estimate above,
\[
 \RJ_{u_i}(u_j)=\RE(\mu_i)-\RF(u_j)+\int u_j\,d\mu_i\le\RI(u_i,u_j)\le(d+1)(a-a_i).
\]
As $j\to\infty$ along the subnet, $\int u_j\,d\mu_i\to\int u\,d\mu_i$, since $\mu_i$ is
supported on $\Delta_i$, and $\RF(u)\ge\limsup_j\RF(u_j)$ by upper semicontinuity. Hence
\[
 \RJ_{u_i}(u)=\RE(\mu_i)-\RF(u)+\int u\,d\mu_i\le(d+1)(a-a_i).
\]
Since $u$ is bounded on $\Delta_i$, this gives in particular $\RF(u)>-\infty$.

Put $u_t=\max\{u,-t\}$. For fixed $i$ we have $u_t=u$ on $\Delta_i$
for large $t$, so $\RJ_{u_i}(u_t)\to \RJ_{u_i}(u)$. Also
\[
 t\,\mathrm{MA}_L(u_t)\{u\le-t\}\le\int(-u_t)\,d\mathrm{MA}_L(u_t)\le -(d+1)\RF(u).
\]
The last bound follows from the top term in $-\RF(u_t)$ and
$\RF(u_t)\ge \RF(u)$. By locality and the definition of the non-pluripolar
product, $\mathrm{MA}_L(u_t)\to \mathrm{MA}_L(u)$ with full mass. Now fix a model function $g$. Applying \eqref{eq:fixed-class-model-test} and then
\eqref{eq:fixed-class-IJ} to the bounded weights $u_i$ and $u_t$, we get
\[
 \left|\int g\,d(\mathrm{MA}_L(u_t)-\mu_i)\right|
 \le C_g\,\RI(u_i,u_t)^{1/2}\le C_g\bigl((d+1)\RJ_{u_i}(u_t)\bigr)^{1/2}.
\]
As $t\to\infty$, the right hand side tends to $C_g((d+1)\RJ_{u_i}(u))^{1/2}$, which is at
most $C_g(d+1)(a-a_i)^{1/2}$ by the bound on $\RJ_{u_i}(u)$ above. On the left hand side,
$\mathrm{MA}_L(u_t)=\mathrm{MA}_L(u)$ on $\{u>-t\}$ by locality, and the masses of
$\{u\le-t\}$ for both measures tend to zero, so $\int g\,d\mathrm{MA}_L(u_t)\to\int
g\,d\mathrm{MA}_L(u)$. Therefore
\[
 \left|\int g\,d(\mathrm{MA}_L(u)-\mu_i)\right|
 \le C_g(d+1)(a-a_i)^{1/2}.
\]
Since $\mu_i\to\mu$ weakly and model functions are uniformly dense,
$\mathrm{MA}_L(u)=\mu$.
\end{proof}

\begin{proof}[Proof of Theorem~\ref{thm:main-calabi}, conditions \textup{(i)} and \textup{(ii)}]
We prove here the equivalence of (i) and (ii) and the last assertion of the
theorem. We treat condition (iii) at the end of this subsection.

Condition (i) is the variational side: since
$\Phi_\mu(h_0,e^{-\varphi}h_0)=L^d\bigl(\int\varphi\,d\mu-\RF(\varphi)\bigr)$, it says that
$\Phi_\mu(h_0,\cdot)$ is bounded below on $\CE^1(L)$. Condition (ii) is the side of the
equation. The proof proceeds as follows. First, (i) implies the existence of a solution,
by the variational method. Next, in the paragraph on solutions and the minimum, we show
that a solution $\varphi$ satisfies $e^{-\varphi}h_0\in\CE^1(L)$ and $\varphi\in L^1(\mu)$
under either of two additional assumptions: that $e^{-\varphi}h_0\in\CE^1(L)$, which will
give (ii)$\Rightarrow$(i), or that $\RE(\mu)<\infty$, which shows that under (i) every
solution has finite energy. In both cases we then show that $\varphi$ is a minimizer.
Finally, we show that every minimizer is a solution, and that the solution is unique up to
scaling.

Suppose first that $\RE(\mu)<\infty$. Over $\BC$,
Lemma~\ref{lem:bounded-tests} allows us to apply \cite[Theorem~A and \S4]{BBGZ13} in the class of $L$.
This gives a solution in $\CE^1(L)$, unique up to scaling. In the
nonarchimedean case existence follows from
Proposition~\ref{prop:skeletal-finite-functional}.

\phantomsection\label{par:big-nef-minimum}
\smallskip\noindent\emph{Solutions and the minimum.}
Now let $\mu$ be arbitrary and suppose
$\mathrm{MA}_L(\varphi)=\mu$ with $\sup\varphi=0$. Put
$\varphi_t=\max\{\varphi,-t\}$ and $\nu_t=\mathrm{MA}_L(\varphi_t)$.
By locality $\nu_t=\mu$ on $\{\varphi>-t\}$. Both measures are
probabilities and $\varphi_t$ is constant on the complement. Thus
$\int\varphi_t\,d\nu_t=\int\varphi_t\,d\mu$. By concavity and the
mixed intersection formula,
\[
 -\RF(\varphi_t)\le\int(-\varphi_t)\,d\mu\le-(d+1)\RF(\varphi_t).
\]
If $e^{-\varphi}h_0\in\CE^1(L)$, the last term is bounded above
by $-(d+1)\RF(\varphi)$. Hence $\varphi\in L^1(\mu)$ without any
assumption on $\RE(\mu)$.

Suppose instead that we only know $\RE(\mu)<\infty$, without assuming
$e^{-\varphi}h_0\in\CE^1(L)$. Put $b=\varphi_t$, so that $\mathrm{MA}_L(b)=\nu_t$ and
$\int b\,d\nu_t=\int b\,d\mu$.
By \eqref{eq:fixed-class-IJ} and Lemma~\ref{lem:bounded-tests},
\[
 \int(-b)\,d(\mu-\mathrm{MA}_L(0))
 =\RI(b,0)\le(d+1)\RJ_b(0)
 =(d+1)\left(\RF(b)-\int b\,d\mu\right)\le(d+1)\RE(\mu).
\]
Since $\mathrm{MA}_L(0)=\theta^d/L^d$, Proposition~\ref{prop:MA-local-energy}
applied in the ample class $\theta+\eta$, by decreasing regularization
of $b$, bounds $\int(-b)\,d\mathrm{MA}_L(0)$ independently of $t$.
Thus $\varphi\in L^1(\mu)$ by monotone convergence, and the bound
on $-\RF(\varphi_t)$ gives $e^{-\varphi}h_0\in\CE^1(L)$.

In either case, by locality we have
\[
 \|\nu_t-\mu\|_{\rm TV}\le 2\mu\{\varphi\le-t\}\longrightarrow0.
\]
For any bounded $\theta$-plurisubharmonic weight $\psi$, by the inequality $\RJ_{\varphi_t}(\psi)\ge0$ in
\eqref{eq:fixed-class-IJ} we have
\[
 \RF(\psi)-\int\psi\,d\nu_t
 \le \RF(\varphi_t)-\int\varphi_t\,d\nu_t
 = \RF(\varphi_t)-\int\varphi_t\,d\mu .
\]
Letting $t\to\infty$ and taking the supremum over continuous tests
gives
\[
 \RE(\mu)\le \RF(\varphi)-\int\varphi\,d\mu<\infty .
\]
Thus a finite-energy solution implies $\RE(\mu)<\infty$. Applying the
dual bound to $\varphi$ gives equality. Hence $e^{-\varphi}h_0$ minimizes
$\Phi_\mu(h_0,\cdot)$ on $\CE^1(L)$.

\smallskip\noindent\emph{Minimizers.}
Over $\BC$ every minimizer in $\CE^1(L)$ solves the equation
by \cite[Theorem~4.1]{BBGZ13}. At a nonarchimedean
place let $u$ be the weight of a minimizer and $\varphi$ the weight of
a solution, both of supremum zero. Put $u_t=\max\{u,-t\}$ and retain
the notation $\varphi_t$ and $\nu_t=\mathrm{MA}_L(\varphi_t)$ above. The two
weights give the same value of $\RF(w)-\int w\,d\mu$. Hence
\[
 A_t:=\RF(\varphi_t)-\RF(u_t)+\int(u_t-\varphi_t)\,d\mu\longrightarrow0
\]
by truncation and integrability. We compare $A_t$ with $\RJ_{\varphi_t}(u_t)$. Since
$\RE(\nu_t)=\RF(\varphi_t)-\int\varphi_t\,d\nu_t$ by Lemma~\ref{lem:bounded-tests}, we have
\[
 \RJ_{\varphi_t}(u_t)=\RE(\nu_t)-\RF(u_t)+\int u_t\,d\nu_t
 =\RF(\varphi_t)-\RF(u_t)+\int(u_t-\varphi_t)\,d\nu_t ,
\]
which is $A_t$ with $\mu$ replaced by $\nu_t$. Hence
\[
 \RJ_{\varphi_t}(u_t)-A_t=\int(u_t-\varphi_t)\,d(\nu_t-\mu).
\]
By locality $\nu_t-\mu$ is supported on $\{\varphi\le-t\}$, where it has total variation at
most $2\mu\{\varphi\le-t\}$. Since $|u_t-\varphi_t|\le t$, the difference is at most
\[
 2t\,\mu\{\varphi\le-t\}\le2\int_{\{\varphi\le-t\}}(-\varphi)\,d\mu
\]
in absolute value, which tends to zero since $\varphi\in L^1(\mu)$. As $A_t\to0$, we get
$\RJ_{\varphi_t}(u_t)\to0$. Thus by \eqref{eq:fixed-class-IJ} we have
$\RI(\varphi_t,u_t)\to0$, and by \eqref{eq:fixed-class-model-test} we have
$\int g\,d(\mathrm{MA}_L(u_t)-\nu_t)\to0$ for every model function $g$.
Since $u$ has finite energy, its non-pluripolar measure has full mass
and $\mathrm{MA}_L(u_t)\to \mathrm{MA}_L(u)$ weakly by locality. As $\nu_t\to\mu$ and model
functions are uniformly dense in $C^0(X^{\rm an})$, we get $\mathrm{MA}_L(u)=\mu$.

\smallskip\noindent\emph{Uniqueness at a nonarchimedean place.}
Let $\varphi,\psi$ be two normalized finite-energy solutions.
Both minimize the functional. Taking $u=\psi$ in the preceding argument, we get $\RI_\theta(\varphi_t,\psi_t):=\RI(\varphi_t,\psi_t)\to0$.
We write $\RI_{\theta_\delta}=\RI_\delta$ for the perturbed class.

For a divisorial point $x$ let $[x]$ be the Dirac measure at $x$. Since
$\theta_\delta\le\theta_1$ for $0<\delta\le1$, every continuous
$\theta_\delta$-plurisubharmonic weight $\phi$ with $\sup\phi=0$
is $\theta_1$-plurisubharmonic and $\RF_\delta(\phi)\le0$. Thus by
the \hyperref[par:submean-bound]{submean inequality} of
\S\ref{ss:ma-energy},
\[
 \RE_\delta([x])\le\RE_{\sup,h_0\otimes h_H}([x])<\infty .
\]
Fix two divisorial points $x,y$. We apply the H\"older estimate of Boucksom and Jonsson
\cite[Theorem~2.24(iv) and (2.22)--(2.25)]{BJ25} in the ample class
$\theta_\delta$, with the weights $\varphi_t,\psi_t$ and the measures
$[x],[y]$. For weights and measures whose energies are bounded by $R$, it
bounds
$\bigl|\int(\varphi_t-\psi_t)([x]-[y])\bigr|=|(\varphi_t-\psi_t)(x)-(\varphi_t-\psi_t)(y)|$
by a constant depending only on $R$ times
$\RJ^\delta_{\varphi_t}(\psi_t)^{2^{-d}}\le \RI_\delta(\varphi_t,\psi_t)^{2^{-d}}$. Bounded
weights are allowed by decreasing approximation and continuity of bounded
mixed products \cite[Theorem~2.22]{Wu26}, and a semipositive model
reference within distance one changes the relative energies by a bounded
amount. The Dirichlet energy of $\varphi_t$ relative to zero is at most
$-\RF_\delta(\varphi_t)$, which tends by multilinearity to
$-\RF_{{\rm MA},h_0}(\varphi_t)\le-\RF_{{\rm MA},h_0}(\varphi)$ as $\delta\downarrow0$. The
same holds for $\psi_t$, and
$\RI_{\theta_\delta}(\varphi_t,\psi_t)\to \RI_\theta(\varphi_t,\psi_t)$.
Taking this limit first, we obtain
\[
 |(\varphi_t-\psi_t)(x)-(\varphi_t-\psi_t)(y)|
       \le C_{x,y} \RI_\theta(\varphi_t,\psi_t)^{2^{-d}}
\]
with $C_{x,y}$ independent of $t$. Letting $t\to\infty$, we see that
$\varphi-\psi$ is constant on the divisorial points. These values
determine both weights in the ample class $\theta_1$, by
\cite[\S9]{GJKM19}, \cite[\S8]{FGK25} and \cite[Theorems~2.14--2.15]{Wu26},
so the solution is unique up to scaling.
\end{proof}

\subsubsection*{Arithmetic measures and the equation}
\begin{proposition}\label{prop:relative-measure-finite-functional}
Under the assumptions of Theorem~\ref{thm:main-functional}, for
almost every $\sigma$ the measure $\mu_\sigma$ has finite
Monge--Amp\`ere dual energy in every big and nef class $L$ on
$X_\sigma$ with a continuous semipositive reference metric $h_0$.
\end{proposition}
\begin{proof}
For every continuous semipositive test $\varphi$ we have
\[
 L^d\left(\RF_{{\rm MA},h_0}(\varphi)-\int\varphi\,d\mu_\sigma\right)
 =-\Phi_{\mu_\sigma}(h_0,e^{-\varphi}h_0).
\]
The right hand side is bounded above by Theorem~\ref{thm:main-functional}.
\end{proof}

\phantomsection\label{par:local-calabi-functional}
We note that a measure of finite super dual energy has finite Monge--Amp\`ere dual
energy in the class of $L$. Let $H$ be an ample rational line bundle with a continuous
semipositive metric $h_H$. Every continuous $\theta$-plurisubharmonic weight $\psi$ is
$\theta_1$-plurisubharmonic, and $\theta_1$ is the curvature of the continuous
semipositive metric $h_0\otimes h_H$ on the ample bundle $L+H$. Since
$\RF_{{\rm MA},h_0}(\psi)-\int\psi\,d\mu$ does not change when a constant is added to
$\psi$, we may suppose $\sup\psi=0$, and then $\RF_{{\rm MA},h_0}(\psi)\le0$. Hence
\[
 \RF_{{\rm MA},h_0}(\psi)-\int\psi\,d\mu\le\int(-\psi)\,d\mu
 \le\RE_{\sup,h_0\otimes h_H}(\mu),
\]
where the right hand side is the super dual energy in the class of $L+H$. By
Proposition~\ref{prop:uniform-integrability} it is finite when $\mu$ has finite super
dual energy for one ample bundle.

\begin{corollary}[Arithmetic measures on a projective variety]\label{cor:absolute-arithmetic-ma}
Let $X$ be a smooth geometrically integral projective variety of
dimension $d\ge1$ over a number field or a function field $K$ as in
the introduction. Let $\bar A$ be a normalized nef curve
class on $X$, and let $v$ be a place at which $X_v$ satisfies the
\hyperref[par:local-calabi-hypotheses]{local hypotheses}. For every
big and nef line bundle $L$ on $X_v$ with a continuous semipositive
metric $h_0$, there is a finite-energy semipositive metric $h_L=e^{-u}h_0$,
unique up to scaling, such that
\[
  \mathrm{MA}_L(u)=\mu_{\bar A,v}.
\]
At a real place we use the conjugation-invariant solution on the
complexification.
\end{corollary}
\begin{proof}
In the number field case we may pass to a totally imaginary quadratic
extension, split at $v$ if $v$ is finite, and pull back $\bar A$ by
the adelic norm as in \S\ref{ss:completion}. At a real place the norm
averages conjugate weights, so the measure on the complexification
is unchanged.
Apply Proposition~\ref{prop:relative-measure-finite-functional} with
$F=K$ over the resulting field, and then Theorem~\ref{thm:main-calabi}.
At a real place the solution of supremum zero on the complexification
is invariant under conjugation by uniqueness.
\end{proof}

Suppose that $L$ is ample and that $\mu_{\bar A,v}$ is supported on the
skeleton of a regular projective model with simple normal crossings. Then the
solution is H\"older continuous by Corollary~\ref{cor:skeletal-holder}.
For an arithmetic measure with nonskeletal support,
see the measure $\lambda_0$ in the
\hyperref[par:haar-equilibrium]{proof of Lemma~\ref*{lem:nonarch-bounded-height-measure}}.

\subsubsection*{Domination by measures of finite energy}\phantomsection\label{ss:domination}

We now treat condition (iii) of Theorem~\ref{thm:main-calabi}. The idea is
that finiteness of the energy of a weight does not change when we move from one
bundle to an equivalent one. This allows us to replace the different bundles
$L_{ij}$ by their sum, and then to return to $L$. The relation $[L]\ge[M]$ is
transitive: if $cL-M$ and $c'M-N$ have continuous semipositive metrics, so does
$cc'L-N=c'(cL-M)+(c'M-N)$. If $L$ is big and $M$ is equivalent to $L$, then $M$ is
big, since $(cM)^d\ge L^d>0$ for some $c>0$. We keep the hypotheses on $X$ in
Theorem~\ref{thm:main-calabi}.

For a nef bundle $M$ let $\theta_M$ be the curvature of a continuous semipositive
reference metric. If $M$ is big, let $\RF_{{\rm MA},M}$ be the normalized
Monge--Amp\`ere functional. For a bounded
$\theta_M$-plurisubharmonic weight $\varphi$ we write
$\theta_{M,\varphi}=\theta_M+dd^c\varphi$, so that
\begin{equation}\label{eq:class-energy}
 -\RF_{{\rm MA},M}(\varphi)=\frac1{(d+1)M^d}\sum_{i=0}^d
 \int(-\varphi)\,\theta_{M,\varphi}^i\theta_M^{d-i}.
\end{equation}
If $\varphi\le0$, all the terms are nonnegative.

\begin{lemma}\label{lem:class-mixed}
Let $M$ be nef and big, and let $N$ be nef with $[M]\ge[N]$. There is a constant $C$
such that for every bounded $\theta_M$-plurisubharmonic weight $\varphi$ with
$\sup\varphi=0$ and every $0\le i\le d$ we have
\[
 \int(-\varphi)\,\theta_{M,\varphi}^i\theta_N^{d-i}\le C(1-\RF_{{\rm MA},M}(\varphi)).
\]
\end{lemma}

\begin{proof}
Choose $c>0$ and a continuous semipositive metric on $cM-N$ with curvature
$\theta'$. Comparing the two metrics on $cM$, we have
$\theta_N+\theta'=c\theta_M+dd^cv$ with $v$ continuous. By positivity,
\[
 \int(-\varphi)\,\theta_{M,\varphi}^i\theta_N^{d-i}
 \le\int(-\varphi)\,\theta_{M,\varphi}^i(c\theta_M+dd^cv)^{d-i}.
\]
We replace the factors $c\theta_M+dd^cv$ by $c\theta_M$ one at a time. Let $S$
be the product of the other $d-1$ factors. It is a product of semipositive
curvatures, and its intersection numbers with $M$ are fixed. Integrating by
parts, we obtain
\[
 \Bigl|\int(-\varphi)\,dd^cv\wedge S\Bigr|
 =\Bigl|\int v\,(\theta_{M,\varphi}-\theta_M)\wedge S\Bigr|
 \le2\|v\|_{\sup}\int\theta_M\wedge S .
\]
Therefore the right hand side above is at most
$c^{d-i}\int(-\varphi)\theta_{M,\varphi}^i\theta_M^{d-i}$ plus a constant, and
the lemma follows from \eqref{eq:class-energy}.
\end{proof}

\begin{lemma}\label{lem:class-sum}
Let $M$ be nef and big, and let $K$ be nef with $[M]\ge[K]$. Give $M+K$ the
curvature $\theta_M+\theta_K$. There is a constant $C$ such that for every
bounded $\theta_M$-plurisubharmonic weight $\varphi$ with $\sup\varphi=0$ we have
\[
 -\RF_{{\rm MA},M+K}(\varphi)\le C(1-\RF_{{\rm MA},M}(\varphi)).
\]
\end{lemma}

\begin{proof}
Put $N=M+K$. We have $\theta_{N,\varphi}=\theta_{M,\varphi}+\theta_K$ and
$\theta_K\le\theta_N$. Hence
\[
 \int(-\varphi)\,\theta_{N,\varphi}^i\theta_N^{d-i}
 \le\sum_{l=0}^i\binom il
 \int(-\varphi)\,\theta_{M,\varphi}^l\theta_N^{d-l}.
\]
We have $[M]\ge[N]$: if $cM-K$ has a continuous semipositive metric, then so does
$(c+1)M-N=cM-K$. So we may apply Lemma~\ref{lem:class-mixed} to each term.
\end{proof}

We also need the following criterion, which allows an arbitrary multiple of
the energy on the right hand side. It is obtained by scaling the weights.

\begin{lemma}\label{lem:class-scaling}
Let $L$ be nef and big, and let $\mu$ be a Radon probability measure. Suppose that
there is a constant $A$ such that
\[
 \int(-\varphi)\,d\mu\le A(1-\RF_{{\rm MA},L}(\varphi))
\]
for every continuous $\theta_L$-plurisubharmonic weight $\varphi$ with
$\sup\varphi=0$. Then $\mu$ has finite Monge--Amp\`ere dual energy in the class of
$L$.
\end{lemma}

\begin{proof}
Let $\varphi$ be such a weight and let $0<s\le1$. Then
$\theta_{L,s\varphi}=(1-s)\theta_L+s\theta_{L,\varphi}$. We expand
\eqref{eq:class-energy} for $s\varphi$. The terms without $\theta_{L,\varphi}$
contribute at most $s\int(-\varphi)\theta_L^d/L^d$. The other terms contain
at least one more factor $s$. Hence there is a constant $C$ depending only on $d$
such that
\[
 -\RF_{{\rm MA},L}(s\varphi)\le\frac s{L^d}\int(-\varphi)\theta_L^d-Cs^2\RF_{{\rm MA},L}(\varphi).
\]
Let $H$ be ample with a continuous semipositive metric. Since $\varphi$ is also a
weight for $L+H$, Proposition~\ref{prop:MA-local-energy} bounds the first integral
independently of $\varphi$. After enlarging $C$ we get
$-\RF_{{\rm MA},L}(s\varphi)\le C(s-s^2\RF_{{\rm MA},L}(\varphi))$. We apply the hypothesis to
$s\varphi$ and divide by $s$. We obtain
\[
 \int(-\varphi)\,d\mu\le\frac As+AC-ACs\,\RF_{{\rm MA},L}(\varphi).
\]
Put $r=\max\{1,-\RF_{{\rm MA},L}(\varphi)\}$ and take $s=r^{-1/2}$. Then
\[
 \RF_{{\rm MA},L}(\varphi)-\int\varphi\,d\mu\le 1-r+A(1+C)r^{1/2}+AC .
\]
The right hand side is bounded above for $r\ge1$. Since the left hand side does not
change when we add a constant to $\varphi$, the lemma follows.
\end{proof}

\begin{proof}[End of the proof of Theorem~\ref{thm:main-calabi}]
If (ii) holds, we take one term with all $\bar L_{1j}$ equal to the metrized
bundle giving $\mu$, and (iii) follows. Conversely, let
$\mu\in\Prob_{\rm f}(X,[L])$. We prove (i). By Lemma~\ref{lem:class-scaling}, it suffices
to find a constant $A$ with
\[
 \int(-\varphi)\,d\mu\le A(1-\RF_{{\rm MA},L}(\varphi))
\]
for every continuous $\theta_L$-plurisubharmonic weight $\varphi$ with $\sup\varphi=0$.
Write $\mu\le\sum_ia_i\nu_i$ as in the definition of $\Prob_{\rm f}(X,[L])$, with products
$\nu_i$. Since $-\varphi\ge0$, if each $\nu_i$ satisfies such a bound with a constant $A_i$,
then $\mu$ satisfies it with $A=\sum_ia_iA_i$. So it suffices to consider one product. Thus let $L_1,\ldots,L_d\in[L]$ have finite energy metrics
with weights $\varphi_1,\ldots,\varphi_d$, relative to continuous reference metrics
with curvatures $\theta_1,\ldots,\theta_d$, and normalize them by
$\sup\varphi_j=0$. Put
$\nu=\langle c_1(\bar L_1)\cdots c_1(\bar L_d)\rangle$. We need to find
a constant $A$ such that
\begin{equation}\label{eq:domination-goal}
 \int(-\varphi)\,d\nu\le A(1-\RF_{{\rm MA},L}(\varphi))
\end{equation}
for every continuous $\theta_L$-plurisubharmonic weight $\varphi$ with
$\sup\varphi=0$.

\smallskip\noindent\emph{Reduction to one bundle.}
Put $N=L_1+\cdots+L_d$ with curvature $\theta_N=\theta_1+\cdots+\theta_d$. This
bundle belongs to $[L]$, since $[L]$ is closed under sums. For $t>0$ put $\varphi_{j,t}=\max\{\varphi_j,-t\}$ and
\[
 a_t=\frac1d\sum_{j=1}^d\varphi_{j,t},\qquad
 \nu_t=\prod_{j=1}^d(\theta_j+dd^c\varphi_{j,t}).
\]
Since $[L_j]\ge[N-L_j]$, by Lemma~\ref{lem:class-sum} applied to $M=L_j$ and $K=N-L_j$
we have
\[
 -\RF_{{\rm MA},N}(\varphi_{j,t})\le C(1-\RF_{{\rm MA},L_j}(\varphi_{j,t}))
 \le C(1-\RF_{{\rm MA},L_j}(\varphi_j)).
\]
Each $\varphi_{j,t}$ is $\theta_N$-plurisubharmonic, since $\theta_N\ge\theta_j$, and $a_t$
is their average. By the concavity of $\RF_{{\rm MA},N}$ and the bound above,
\[
 -\RF_{{\rm MA},N}(a_t)\le\frac1d\sum_{j=1}^d\bigl(-\RF_{{\rm MA},N}(\varphi_{j,t})\bigr)\le R,
 \qquad R=C\max_j\bigl(1-\RF_{{\rm MA},L_j}(\varphi_j)\bigr),
\]
for all $t$. The constant $R$ is finite since the weights $\varphi_j$ have finite energy. Moreover,
\[
 \theta_N+dd^ca_t
 =\sum_{j=1}^d\Bigl(\bigl(1-\tfrac1d\bigr)\theta_j
   +\tfrac1d(\theta_j+dd^c\varphi_{j,t})\Bigr)
 \ge\frac1d\sum_{j=1}^d(\theta_j+dd^c\varphi_{j,t}).
\]
Taking the $d$-th power, we obtain
\begin{equation}\label{eq:domination-sum}
 \nu_t\le\frac{d^d}{d!}\,N^d\,\mathrm{MA}_N(a_t).
\end{equation}

\smallskip\noindent\emph{Estimate in $N$.}
Let $\psi$ be a bounded $\theta_N$-plurisubharmonic weight. By the concavity of
$\RF_{{\rm MA},N}$ at $a_t$, see \eqref{eq:fixed-class-IJ}, we have
\[
 \RF_{{\rm MA},N}(\psi)-\int\psi\,d\mathrm{MA}_N(a_t)
 \le\RF_{{\rm MA},N}(a_t)-\int a_t\,d\mathrm{MA}_N(a_t).
\]
Since $a_t\le0$, the first term on the right is at most $0$. By
\eqref{eq:class-energy}, the second is at most $-(d+1)\RF_{{\rm MA},N}(a_t)\le(d+1)R$. Hence
\begin{equation}\label{eq:sum-estimate}
 \int(-\psi)\,d\mathrm{MA}_N(a_t)\le(d+1)R-\RF_{{\rm MA},N}(\psi).
\end{equation}

\smallskip\noindent\emph{Return to $L$.}
Since $[N]\ge[L]$, there is an integer $c>0$ such that $K=cN-L$ has a continuous
semipositive metric, with curvature $\theta_K$. We write
$\theta_L+\theta_K=c\theta_N+dd^cv$ with $v$ continuous. We also have
$[L]\ge[K]$: if $c'L-N$ has a continuous semipositive metric, then so does
\[
 cc'L-K=c(c'L-N)+L .
\]
Let $\varphi$ be a weight as in \eqref{eq:domination-goal}. Then
$\psi=(\varphi+v)/c$ is a continuous $\theta_N$-plurisubharmonic weight. By the
cocycle relation for the Monge--Amp\`ere functional and by homogeneity,
$\RF_{{\rm MA},N}(\psi)$ differs from $c^{-1}\RF_{{\rm MA},L+K}(\varphi)$ by a constant independent of
$\varphi$. By Lemma~\ref{lem:class-sum} we therefore have
$-\RF_{{\rm MA},N}(\psi)\le C(1-\RF_{{\rm MA},L}(\varphi))$. We apply \eqref{eq:sum-estimate} to
$\psi$. Since $-\varphi=-c\psi+v$, we obtain a constant $C$ independent of $t$ and
$\varphi$ such that
\[
 \int(-\varphi)\,d\mathrm{MA}_N(a_t)\le C(1-\RF_{{\rm MA},L}(\varphi)).
\]

By \eqref{eq:domination-sum} the same bound holds for $\nu_t$ with another constant.
By definition of the non-pluripolar product, $\nu$ is the increasing limit of the
restrictions of $\nu_t$ to the sets $\{\min_j\varphi_j>-t\}$. Since
$-\varphi\ge0$, letting $t\to\infty$ proves \eqref{eq:domination-goal}.
\end{proof}

\subsection{Arithmetic measures}\label{ss:one-place}

In this subsection we determine which measures come from nef curve
classes. The answer is a bound for the integrals of $\log|s|$ in terms of
the heights of the sections $s$ (Theorem~\ref{thm:one-place}).

Let $K$ be as in the introduction and let $X_K$ be a
geometrically integral projective variety of dimension $d$ with
structure map $g:X_K\to\Spec K$, and put $X_v=X_K\otimes_K K_v$.
For any set $S$ of places of $K$, let $\mu_S=(\mu_v)_{v\in S}$ be a
family of Radon probability measures on $X_v^{\rm an}$, invariant under
conjugation on the complexification at real places. We call $\mu_S$
\emph{arithmetic} if a single normalized class
$\bar A\in\widehat N_1(X_K)_{\rm nef}$ gives $\mu_v=\mu_{\bar A,v}$
for every $v\in S$. Write $\operatorname{Prob}_{\rm arith}(X_K/K,S)$
for the set of such families. We omit $S$ when it consists of all
places and write $v$ for $\{v\}$.

Fix an ample line bundle $H$ on $X_K$ with an integrable adelic
structure $\bar H$. For $m\ge1$ and $0\ne s\in H^0(X_K,mH)$ we write
$h_{\sup}(s)$ for the \emph{sup-height} of $s$ and $D_{\mu_v}(s)$ for
its local deviation as in \S\ref{ss:ma-energy}. Thus
\[
 h_{\sup}(s)=\frac1m\sum_v\log\|s\|_{v,\sup},\qquad
 D_{\mu_v}(s)=\frac1m\Bigl(\log\|s\|_{v,\sup}-\int_{X_v^{\rm an}}\log|s|_v\,d\mu_v\Bigr).
\]
Both are unchanged if $s$ is replaced by a power of $s$.
Here $\|s\|_{v,\sup}=\sup_{X_v^{\rm an}}|s|_v$ equals $1$ for all but finitely many
$v$ by the proof of Lemma~\ref{lem:one-place-local}. By the product formula, we have $h_{\sup}(\alpha s)=h_{\sup}(s)$ for $\alpha\in K^\times$.
Since $D_{\mu_v}(s)\ge0$, the following definition of the
\emph{arithmetic dual energy} makes sense even for infinite $S$.
\[
 \widehat\RE_S(\mu_S)=\sup_{m\ge1}\ \sup_{0\ne s\in H^0(X_K,mH)}
 \Bigl(\sum_{v\in S}D_{\mu_v}(s)-h_{\sup}(s)\Bigr).
\]

\begin{theorem}\label{thm:one-place}
The family $\mu_S$ is an arithmetic family of measures over $S$ if and only if
$\widehat \RE_S(\mu_S)<\infty$. In particular, a Radon probability measure
$\mu$ on $X_v^{\rm an}$, conjugation-invariant at a real place, belongs to
$\operatorname{Prob}_{\rm arith}(X_K/K,v)$ if and only if
$\widehat \RE_v(\mu)<\infty$. Moreover, if $\mu_v=\mu_{\bar A,v}$ for every
$v\in S$ and a normalized nef curve class $\bar A$, then
$\widehat\RE_S(\mu_S)\le\bar A\cdot\bar H$.
\end{theorem}

Thus finiteness of the arithmetic dual energy is independent of $\bar H$.
For $S=\{v\}$ and $\varphi_s=\frac1m(\log|s|_v-\log\|s\|_{v,\sup})$ we have
\[
 \widehat\RE_v(\mu)=\sup_{m,s}
 \left(-h_{\sup}(s)-\int\varphi_s\,d\mu\right).
\]
Here the tests come from sections over $K$ and $-h_{\sup}(s)$
plays the role of the Monge--Amp\`ere energy of $\varphi_s$ in
\S\ref{ss:ma-energy}.

For $K=\BQ(i)$ arithmetic measures need not be weakly closed.
The Weil metrics on $\CO_{\BP^1}(1)$ given by $(x,ny)$ yield normalized
arc length on $|y/x|=1/n$. The limit $\delta_{[1:0]}$ has infinite
local deviation for $y$, hence is not arithmetic by Theorem~\ref{thm:one-place}.

We first prove a global criterion by the Hahn--Banach theorem
(Proposition~\ref{thm:global-criterion}). Lemma~\ref{lem:one-place-local}
will then supply the measures at the places outside $S$.

\subsubsection*{The basic inequality}

Let $\bar L$ be an integrable adelic line bundle on $X_K$, and let $s$ be
a nonzero section of $L$. At each place $v$, the function $-\log|s|_v$ is
continuous on $X_v^{\rm an}$ with values in $(-\infty,+\infty]$. Outside a
finite set of places, the metrics of $\bar L$ are induced by one
projective model over an open subset of $\Spec O_K$, or of $T$ in the
function field case, to which $s$ extends; hence $|s|_v\le1$ for all but
finitely many $v$. For a family of probability measures $\mu$ we may
therefore define
\[
 \pair{\mu,s}=\sum_v\int_{X_v^{\rm an}}-\log|s|_v\,d\mu_v
 \ \in(-\infty,+\infty],
\]
since each term is $>-\infty$ and only finitely many terms are negative.
If $s'$ is a nonzero section of another $\bar L'$, then $ss'$ is a nonzero
section of $\bar L+\bar L'$ because $X_K$ is integral, and
$\pair{\mu,ss'}=\pair{\mu,s}+\pair{\mu,s'}$.

For a normalized class $\bar A\in\widehat N_1(X_K)_{\rm nef}$ we write
$\mu_{\bar A}=(\mu_{\bar A,v})_v$.

\begin{lemma}\label{lem:one-place-basic}
Let $\bar A\in\widehat N_1(X_K)_{\rm nef}$ be normalized. For every
integrable adelic line bundle $\bar L$ and every nonzero section $s$ of
$L$, we have $\bar A\cdot\bar L\ge\pair{\mu_{\bar A},s}$.
\end{lemma}

\begin{proof} For each non-zero section $s$ of $L$,
let $T_s$ be the finite set of places at which $|s|_v\le1$ fails
somewhere. Fix a finite set $S\supseteq T_s$ of places and numbers
$N,\epsilon>0$. For $v\in S$, the function $\min\{-\log|s|_v,N\}$ is
continuous. By the uniform density of the integrable weights
\cite[\S A.6.2]{YZ26}, we choose integrable weights $\psi_v$,
conjugation-invariant at real places, with
\[
 \min\{-\log|s|_v,N\}-\epsilon\le\psi_v\le\min\{-\log|s|_v,N\}.
\]
In $\bar L-\sum_{v\in S}\overline{\mathcal O}_{X,v}(\psi_v)$ the section $s$
satisfies $-\log|s|_v-\psi_v\ge0$ for $v\in S$, and $-\log|s|_v\ge0$ for
$v\notin S$. So this bundle is effective, and by nefness of $\bar A$ together with
\eqref{eq:nef-functional-local-measure} we have
\[
 \bar A\cdot\bar L\ge\sum_{v\in S}\int\psi_v\,d\mu_{\bar A,v}
 \ge\sum_{v\in S}\int\min\{-\log|s|_v,N\}\,d\mu_{\bar A,v}
   -\epsilon\,\#S .
\]
We let $\epsilon\to0$, and then $N\to\infty$. The integrands increase and
are bounded below by the continuous functions $\min\{-\log|s|_v,0\}$, so
monotone convergence applies. Finally we let $S$ increase; the terms with
$v\notin T_s$ are nonnegative, so the right side increases to
$\pair{\mu_{\bar A},s}$.
\end{proof}

\subsubsection*{The global criterion}

Let $V=\widehat{\Pic}(X_K)_{\rm int}\otimes_\BZ\BQ$. For $x\in V$, we say
that a triple $(m,\bar L,s)$ \emph{represents} $x$ if $m\ge1$ is an
integer, $\bar L$ is an integrable adelic line bundle with image $mx$ in
$V$, and $s$ is a nonzero section of $L$. Let $\Sigma\subset V$ be the set
of elements which have a representative. For a family of probability
measures $\mu$ and $x\in\Sigma$ we put
\[
 \RF_\mu(x)=\sup_{(m,\bar L,s)}\frac1m\pair{\mu,s}\ \in(-\infty,+\infty],
\]
where the supremum runs over the representatives of $x$.

\begin{lemma}\label{lem:one-place-cone}
\begin{enumerate}
\item The set $\Sigma$ is closed under addition and under multiplication
by positive rational numbers, and $\RF_\mu$ is superadditive and
$\BQ_{>0}$-homogeneous on $\Sigma$.
\item Let $\bar H\in \widehat{\Pic}(X_K)_{\rm int}$ be integrable with $H$ ample. Then for every $y\in V$ there
is $\epsilon>0$ such that $\bar H+ty\in\Sigma$ for all
$t\in\BQ\cap[-\epsilon,\epsilon]$.
\item If $\RF_\mu(\bar H)<\infty$ for one such $\bar H$, then $\RF_\mu$ is
finite on $\Sigma$.
\item For $\bar H$ as in (2), we have
\[
 \RF_\mu(\bar H)=\sup_{m\ge1}\ \sup_{0\ne s\in H^0(X_K,mH)}\frac1m\pair{\mu,s},
\]
where each $s$ is measured with the metrics of $m\bar H$.
\end{enumerate}
\end{lemma}

\begin{proof}
For (1), if $(m,\bar L,s)$ and $(m',\bar L',s')$ represent $x$ and $y$,
then $(mm',m'\bar L+m\bar L',s^{m'}s'^{m})$ represents $x+y$, and
\[
 \frac1{mm'}\pair{\mu,s^{m'}s'^{m}}=\frac1m\pair{\mu,s}+\frac1{m'}\pair{\mu,s'}.
\]
Taking suprema gives superadditivity. For a positive rational number
$p/q$, the triple $(qm,p\bar L,s^p)$ represents $(p/q)x$ with value
$\frac pq\cdot\frac1m\pair{\mu,s}$. This gives
$\RF_\mu((p/q)x)\ge(p/q)\RF_\mu(x)$, and applying it to $q/p$ gives equality.

For (2), let $y=\bar L_y/N$ with $\bar L_y$ integrable and $N\ge1$. For
$k\gg0$, both $kNH\pm L_y$ are very ample, so they have nonzero sections,
and division by $kN$ gives $\bar H\pm y/k\in\Sigma$. By convexity
$\bar H+ty\in\Sigma$ for $t\in\BQ$ with $|t|\le1/k$.

For (3), let $x\in\Sigma$. By (2) applied to $y=-x$, there is an integer
$k\ge1$ with $k\bar H-x\in\Sigma$. By (1),
$k\RF_\mu(\bar H)\ge \RF_\mu(x)+\RF_\mu(k\bar H-x)$, and the last term is
$>-\infty$, so $\RF_\mu(x)<\infty$.

For (4), the triples $(m,m\bar H,s)$ represent $\bar H$, so the left side
is at least the right side. Conversely, let $(m,\bar L,s)$ represent
$\bar H$. The kernel of $\widehat{\Pic}(X_K)_{\rm int}\to V$ is torsion,
so there are $k\ge1$ and an isometry $k\bar L\simeq km\bar H$. Under this
isometry $s^k$ becomes a nonzero section of $kmH$, and
$\frac1{km}\pair{\mu,s^k}=\frac1m\pair{\mu,s}$.
\end{proof}

The function $\RF_\mu$ is only defined on the cone $\Sigma$, and we need to
dominate it by a linear functional on all of $V$. This is a version of the
Hahn--Banach theorem over $\BQ$.

\begin{lemma}\label{lem:one-place-HB}
Let $V$ be a $\BQ$-vector space, $\Sigma\subset V$ a subset closed under
addition and under multiplication by positive rational numbers, and
$\RF:\Sigma\to\BR$ a superadditive and $\BQ_{>0}$-homogeneous function.
Assume that there is $e\in\Sigma$ such that for every $y\in V$ there is
a rational $\epsilon_y>0$ with $e+ty\in\Sigma$ for all
$t\in\BQ\cap[-\epsilon_y,\epsilon_y]$. Then there is a $\BQ$-linear map
$\ell:V\to\BR$ with $\ell\ge \RF$ on $\Sigma$. Moreover, we may take
$\ell(e)=\RF(e)$.
\end{lemma}

\begin{proof}
Put $q=-\RF$ on $\Sigma$ and $q=+\infty$ on $V\setminus\Sigma$. Then $q$ is
subadditive and $\BQ_{>0}$-homogeneous, and hence convex along rational
segments. For $y\in V$, the function $t\mapsto q(e+ty)$ is finite and
convex for rational $|t|\le\epsilon_y$, so the slope
$(q(e+ty)-q(e))/t$ is nondecreasing in $t\in\BQ\cap(0,\epsilon_y]$ and
bounded below by $(q(e)-q(e-\epsilon_yy))/\epsilon_y$. Therefore
\[
 p(y)=\inf_{t\in\BQ\cap(0,\epsilon_y]}\frac{q(e+ty)-q(e)}t
\]
is a real number, and it is the limit of the slope as $t\to0^+$. In
particular it does not depend on $\epsilon_y$, and $p$ is
$\BQ_{>0}$-homogeneous. By convexity,
$$q(e+t(y+z))\le\frac12q(e+2ty)+\frac12q(e+2tz).$$ Subtracting $q(e)$,
dividing by $t$ and letting $t\to0^+$ gives $p(y+z)\le p(y)+p(z)$. Thus
$p$ is sublinear. By the algebraic Hahn--Banach theorem, whose proof by
Zorn's lemma works verbatim for $\BQ$-vector spaces and real-valued
sublinear functions, there is a $\BQ$-linear map $\ell'$ with $\ell'\le p$.
On the other hand, $q(e+ty)\le q(e)+tq(y)$ by subadditivity and
homogeneity, so $p\le q$. Hence $\ell:=-\ell'$ satisfies $\ell\ge-q=\RF$ on
$\Sigma$. Finally, since $q(e+te)=(1+t)q(e)$ for rational $|t|<1$, we
have $p(e)=q(e)$ and $p(-e)=-q(e)$. By the inequality $\ell'\le p$ at $e$ and at $-e$, we then have $\ell'(e)=q(e)$, that is, $\ell(e)=\RF(e)$.
\end{proof}

\begin{proposition}\label{thm:global-criterion}
Let $\mu$ be a family of probability measures, and let $\bar H$ be an
integrable adelic line bundle with $H$ ample. Then
$\mu\in\operatorname{Prob}_{\rm arith}(X_K/K)$ if and only if
$\RF_\mu(\bar H)<\infty$. Moreover, in this case a normalized class
$\bar A\in\widehat N_1(X_K)_{\rm nef}$ with $\mu_{\bar A,v}=\mu_v$ for every
$v$ can be chosen with $\bar A\cdot\bar H=\RF_\mu(\bar H)$.
\end{proposition}

In particular, the condition $\RF_\mu(\bar H)<\infty$ does not depend on the
choice of $\bar H$. The proof also shows that every such $\bar A$
satisfies $\bar A\cdot x\ge \RF_\mu(x)$ for $x\in\Sigma$, so the value
$\RF_\mu(\bar H)$ is the minimum of $\bar A\cdot\bar H$ over these classes.

\begin{proof}
Suppose that $\bar A$ exists. If $(m,\bar L,s)$ represents $x\in\Sigma$,
then by Lemma~\ref{lem:one-place-basic} we have $m\,\bar A\cdot x=\bar A\cdot\bar L
\ge\pair{\mu,s}$. Hence $\bar A\ge \RF_\mu$ on $\Sigma$, and
$\RF_\mu(\bar H)\le\bar A\cdot\bar H<\infty$.

Conversely, suppose that $\RF_\mu(\bar H)<\infty$. By
Lemma~\ref{lem:one-place-cone}, $\RF_\mu$ is real-valued, superadditive and
homogeneous on $\Sigma$, and $e=\bar H$ satisfies the hypothesis of
Lemma~\ref{lem:one-place-HB}. By that lemma, there is a $\BQ$-linear map
$\ell:V\to\BR$ with $\ell\ge \RF_\mu$ on $\Sigma$ and
$\ell(\bar H)=\RF_\mu(\bar H)$. Since
$\widehat{\Pic}(X_K)_{\rm int,\BR}=V\otimes_\BQ\BR$, the map $\ell$ extends
uniquely to a real-linear functional $\bar A$ on
$\widehat{\Pic}(X_K)_{\rm int,\BR}$. We check that $\bar A$ has the
required properties.

First, if $\bar L$ is effective via $s$, then $(1,\bar L,s)$ represents
the image of $\bar L$, so $\bar A\cdot\bar L\ge\pair{\mu,s}\ge0$. Second,
let $\varphi$ be an integrable weight at a place $v$. The section $1$ of
$\pm\overline{\mathcal O}_{X,v}(\varphi)$ satisfies $-\log|1|_v=\pm\varphi$,
so both classes lie in $\Sigma$, and
\[
 \pm\,\bar A\cdot\overline{\mathcal O}_{X,v}(\varphi)
 \ge\pm\,\int\varphi\,d\mu_v .
\]
Hence $\bar A\cdot\overline{\mathcal O}_{X,v}(\varphi)=\int\varphi\,d\mu_v$.
In particular, a change of integrable weights $\varphi_u$ at a finite set
of places changes $\bar A$ by at most $\sum_u\|\varphi_u\|_{\sup}$, and,
as in the proof of Proposition~\ref{prop:nef-class-compactness}(3), this gives
continuity for the topology of \hyperref[par:dual-nef-classes]{\S\ref*{ss:nef-bundles-classes}}. So
$\bar A\in\widehat N_1(X_K)_{\rm nef}$. Third, an adelic line on $\Spec K$
is isomorphic to a sum of lines $\overline{\mathcal O}_{K,u}(c_u)$ with
constant weights at finitely many places, so
$\bar A\cdot g^*\bar U=\sum_uc_u=\widehat{\deg}\bar U$, and $\bar A$ is
normalized. Finally, by the uniqueness in the Riesz representation
theorem, $\mu_{\bar A,v}=\mu_v$ for every $v$.
\end{proof}

\subsubsection*{A local lemma}

To apply Proposition~\ref{thm:global-criterion} we seek, at each
place $v$ outside $S$, a measure nearly attaining the lower bound
\[
 \int_{X_v^{\rm an}}-\log|s|_v\,d\mu_v\ge-\log\|s\|_{v,\sup},
\]
where $\|s\|_{v,\sup}$ denotes the supremum of $|s|_v$ on $X_v^{\rm an}$.
The error can be taken linear in the degree.

\begin{lemma}\label{lem:one-place-local}
Let $\bar H$ be an integrable adelic line bundle on $X_K$ with $H$ ample.
For every place $v$, there are a probability measure $\nu_v$ on
$X_v^{\rm an}$ and a constant $C_v\ge0$ such that
\begin{equation}\label{eq:one-place-local}
 \int_{X_v^{\rm an}}\log|s|_v\,d\nu_v\ \ge\ \log\|s\|_{v,\sup}-C_vm
\end{equation}
for all $m\ge1$ and all nonzero $s\in H^0(X_{K_v},mH)$. Moreover, we can
take $C_v=0$ for all but finitely many $v$. At any given nonarchimedean
place we may take $\nu_v=\delta_x$ for a prescribed divisorial point $x$,
with $C_v$ depending on $x$.
\end{lemma}

\begin{proof}
Both sides of \eqref{eq:one-place-local}
change by $\log|c|_v$ when $s$ is replaced by $cs$ with $c\in K_v^\times$,
so we may rescale $s$. If the metric is multiplied by $e^{-\phi}$ with
$\phi$ continuous, each side changes by at most $m\|\phi\|_{\sup}$, so we may
replace the metric by any continuous metric of $H$ and enlarge $C_v$.
Finally, we may replace $H$ by a multiple $kH$: if
\eqref{eq:one-place-local} holds for sections of $kmH$, we apply it to $s^k$
and divide by $k$.

\smallskip\noindent\emph{Good places.}
Outside a finite set of places, the metric of $\bar H$ is induced by a
projective flat model $(\CX_U,\CH_U)$ of $(X_K,H)$ over an open subset
$U$ of $\Spec O_K$ or of $T$. Since $X_K$ is geometrically integral,  we may shrink $U$ so that all fibers of
$\CX_U\to U$ are geometrically integral. Let $v\in U$, with uniformizer
$\varpi$. The special fiber is integral, and its generic point determines
a point $\xi_v\in X_v^{\rm an}$, the Shilov point of the reduction. Let
$s\ne0$ be a section of $mH$ over $K_v$. Since $\CX_U$ is flat and
projective, after rescaling we may assume that $s$ extends to a section of
$m\CH_U$ over $\CX_U\otimes O_{K_v}$ and that $s/\varpi$ does not. Since
the special fiber is reduced, a section vanishing on it is divisible by
$\varpi$; hence $s$ does not vanish identically on the special fiber.
Therefore $|s|_v\le1$ everywhere and $|s|_v(\xi_v)=1$. We take
$\nu_v=\delta_{\xi_v}$ and $C_v=0$.

\smallskip\noindent\emph{Archimedean places.}
We work on the complexification, with conjugation-invariant measures at
real places. Replacing $H$ by a multiple, we may assume that $H$ is very
ample, and we take for the metric the restriction of a Fubini--Study
metric under the corresponding embedding. Its curvature $\theta$ is
smooth and semipositive. The space $X_v(\BC)$ is irreducible, since $X_K$
is geometrically integral. Let $\rho:\wt X\to X_v(\BC)$ be a resolution of
singularities, and $\wt\omega$ a K\"ahler form on $\wt X$ with
$\wt\omega\ge\rho^*\theta$. By the Poincar\'e--Lelong formula,
$dd^c\log\|s\|^2=[\div(s)]-m\theta$. Since $|s|_v$ is
$\|s\|^2$ at a complex place and $\|s\|$ at a real place, we have
$dd^c\log|s|_v\ge-m\theta$ in either case. Thus the function
\[
 \varphi_s=\frac1m\left(\log|s|_v\circ\rho-\log\|s\|_{v,\sup}\right)
\]
is $\wt\omega$-plurisubharmonic with $\sup\varphi_s=0$. These functions
form a relatively compact subset of $L^1(\wt X)$ by
\cite[Proposition~1.7]{GZ05}, so $\int_{\wt X}\varphi_s\,\wt\omega^{\,d}\ge-C$ for a constant $C$
independent of $s$ and $m$. We take $\nu_v=\rho_*\wt\omega^{\,d}/\int\wt\omega^{\,d}$,
averaged with its conjugate at a real place.

\smallskip\noindent\emph{A prescribed divisorial point.}
Let $x$ be a divisorial point at a nonarchimedean place $v$ and
give $H$ a semipositive model metric $h_H$. By
Proposition~\ref{prop:uniform-integrability} and the
\hyperref[par:submean-bound]{submean inequality} following it,
\[
 \log\|s\|_{v,\sup}-\log|s|_v(x)
 \le m\,\RE_{\sup,h_H}(\delta_x)<\infty .
\]
This gives \eqref{eq:one-place-local} for $\nu_v=\delta_x$ by the
change of metric above.
\end{proof}

If $d>0$, a Dirac mass at a point above a closed point of $X_{K_v}$
cannot satisfy \eqref{eq:one-place-local}. Indeed, for $m$ large some
nonzero section of $mH$ over $K_v$ vanishes at that closed point.

\begin{proof}[Proof of Theorem~\ref{thm:one-place}]
For every $v\in S$ and every nonzero $s\in H^0(X_K,mH)$, by the definition of $D_{\mu_v}(s)$ we have
\begin{equation}\label{eq:one-place-identity}
 \int_{X_v^{\rm an}}-\log|s|_v\,d\mu_v=m\,D_{\mu_v}(s)-\log\|s\|_{v,\sup}.
\end{equation}

Suppose first that $\mu_v=\mu_{\bar A,v}$ for every $v\in S$ and a
normalized nef class $\bar A$. For $u\notin S$, the measure $\mu_{\bar A,u}$
is a probability measure, so
$\int-\log|s|_u\,d\mu_{\bar A,u}\ge-\log\|s\|_{u,\sup}$. By
Lemma~\ref{lem:one-place-basic} applied to $m\bar H$, and by
\eqref{eq:one-place-identity},
\[
 m\,\bar A\cdot\bar H\ge\pair{\mu_{\bar A},s}
 \ge m\sum_{v\in S}D_{\mu_v}(s)-\sum_u\log\|s\|_{u,\sup}
 =m\Bigl(\sum_{v\in S}D_{\mu_v}(s)-h_{\sup}(s)\Bigr).
\]
Here the sums may be rearranged, since $\log\|s\|_{u,\sup}=0$ for all but
finitely many $u$ and all other terms are nonnegative.
Hence $\widehat \RE_S(\mu_S)\le\bar A\cdot\bar H<\infty$.

Conversely, suppose that $\widehat \RE_S(\mu_S)<\infty$. Let $\nu_u$ and
$C_u$ be as in Lemma~\ref{lem:one-place-local}, and consider the family of
probability measures $\mu$ with $\mu_v$ at $v\in S$ and $\mu_u=\nu_u$ for
$u\notin S$. By \eqref{eq:one-place-local} and
\eqref{eq:one-place-identity}, every nonzero $s\in H^0(X_K,mH)$ satisfies
\[
 \begin{aligned}
 \pair{\mu,s}
 &\le\sum_{v\in S}\bigl(m\,D_{\mu_v}(s)-\log\|s\|_{v,\sup}\bigr)
   -\sum_{u\notin S}\bigl(\log\|s\|_{u,\sup}-C_um\bigr)\\
 &=m\Bigl(\sum_{v\in S}D_{\mu_v}(s)-h_{\sup}(s)+\sum_{u\notin S}C_u\Bigr).
 \end{aligned}
\]
The last sum is finite, since $C_u=0$ for all but finitely many $u$; the
rearrangement is justified as before. By Lemma~\ref{lem:one-place-cone}(4), it follows
that $\RF_\mu(\bar H)\le\widehat \RE_S(\mu_S)+\sum_{u\notin S}C_u<\infty$, and
by Proposition~\ref{thm:global-criterion} there is a normalized nef class
$\bar A$ with $\mu_{\bar A,u}=\mu_u$ for every place $u$; in particular
$\mu_{\bar A,v}=\mu_v$ for every $v\in S$.
\end{proof}

\subsubsection*{A lower bound for sup-heights}

\begin{lemma}\label{lem:one-place-hsup}
There is a constant $C'$ such that $h_{\sup}(s)\ge-C'$ for all $m\ge1$
and all nonzero $s\in H^0(X_K,mH)$.
\end{lemma}

\begin{proof}
Let $\bar H_1$ be a nef adelic line bundle with $H_1$ ample, and let
$\bar A_0=\bar H_1^d/(H_1^d)$, which is a normalized nef class by
\cite[Lemma~5.2.13(b)]{YZ26}. Its measures are probability measures, so by Lemma~\ref{lem:one-place-basic} applied to $m\bar H$ we have
\[
 m\,\bar A_0\cdot\bar H\ge\pair{\mu_{\bar A_0},s}
 \ge-\sum_u\log\|s\|_{u,\sup}=-m\,h_{\sup}(s).
\]
So we may take $C'=\bar A_0\cdot\bar H$.
\end{proof}

\subsubsection*{Comparison of the energies}

\begin{lem}\label{lem:super-arithmetic}
Let $\mu$ be a Radon probability measure on $X_v^{\rm an}$,
conjugation-invariant at a real place. Assume that $\mu$ has finite super
dual energy with respect to a continuous semipositive metric on an ample
line bundle on $X_v$. Then $\mu\in\operatorname{Prob}_{\rm arith}(X_K/K,v)$.
Moreover, if the metric $h_{H,v}$ of $\bar H$ at $v$ is semipositive, then
$$
\widehat \RE_v(\mu)\le \RE_{\sup,h_{H,v}}(\mu)+C',
$$
where $C'$ is the constant of Lemma~\ref{lem:one-place-hsup}.
\end{lem}

\begin{proof}
Finiteness of $\widehat \RE_v(\mu)$ is unchanged if we change the metric
of $\bar H$ at $v$ by a bounded amount, and finiteness of the super dual
energy depends neither on the metric nor on the ample bundle
(Proposition~\ref{prop:uniform-integrability}). So it suffices to prove the
inequality when $h_{H,v}$ is semipositive. By the first half of the proof of
Proposition~\ref{prop:uniform-integrability}, we have
$D_\mu(s)\le\RE_{\sup,h_{H,v}}(\mu)$ for the sections $s$ of $mH$ over $K_v$, and
in particular for those over $K$. By Lemma~\ref{lem:one-place-hsup},
$-h_{\sup}(s)\le C'$. This gives the inequality. Finally,
$\mu\in\operatorname{Prob}_{\rm arith}(X_K/K,v)$ by Theorem~\ref{thm:one-place}.
\end{proof}

The hypothesis of the lemma involves only the place $v$, and it is
invariant under a bounded change of the metric of $\bar H$ at $v$. By
Lemma~\ref{lem:one-place-local}, it holds for a Dirac mass at a divisorial
point at a nonarchimedean place. By Proposition~\ref{prop:MA-local-energy},
when $X_v$ is smooth it also holds for
every probability measure dominated by a multiple of a mixed
Monge--Amp\`ere measure of continuous semipositive metrics.

We can now compare the three dual energies of \S\ref{ss:ma-energy} and of this
subsection.

\begin{corollary}\label{cor:energy-implications}
Suppose that $\bar H$ is nef and that its metric $h_{H,v}$ at $v$ is semipositive.
Let $\mu$ be a Radon probability measure on $X_v^{\rm an}$, conjugation-invariant at a
real place. Then
\[
 \RE_{\sup,h_{H,v}}(\mu)<\infty\ \Longrightarrow\ \widehat\RE_v(\mu)<\infty
 \ \Longrightarrow\ \RE_{{\rm MA},h_{H,v}}(\mu)<\infty .
\]
\end{corollary}

\begin{proof}
The first implication is Lemma~\ref{lem:super-arithmetic}. For the second, suppose that
$\widehat\RE_v(\mu)<\infty$. By Theorem~\ref{thm:one-place}, there is a normalized class
$\bar A\in\widehat N_1(X_K)_{\rm nef}$ with $\mu=\mu_{\bar A,v}$. By
Proposition~\ref{prop:nef-measure-finite-functional} applied to $\bar L_0=\bar H$, we have
\[
 \RE_{{\rm MA},h_{H,v}}(\mu)\le\frac{I_{\bar A}(\bar H)}{H^d}<\infty .
\]
\end{proof}

\begin{example}\label{ex:exceptional-embedding}
Let $v$ be a complex place of a number field $K$.
By Theorem~\ref{thm:one-place}, $\delta_0$ is not arithmetic on
$\BP^1_K$, since the section vanishing at $0$ has infinite local
deviation. For a $K$-embedding $\sigma:K(t)\hookrightarrow K_v=\BC$
put $\tau=\sigma(t)$ and $S=\BP^1_{t,K}$. We construct the normalized
globally nef class on $\BP^1_x\times S$ over $S$ with measure
$\delta_0$ at $\tau$.

Write $h$ for the absolute logarithmic Weil height and $\rho_a$ for
the uniform probability on the $K$-conjugates of $a\in\BP^1(\bar K)$
at $v$. With ordinary complex moduli put
\[
 \psi(s)=\log\max\{1,|s|\},\qquad
 g_\tau(s)=\log\frac{(1+|\tau|)\max\{1,|s|\}}{|s-\tau|}.
\]
We claim that
\begin{equation}\label{eq:fixed-orbit}
 \lim_{T\to\infty}\sup_a\frac{\rho_a\{g_\tau\ge T\}}{1+h(a)}=0 .
\end{equation}
For the distinct conjugates $a_1,\ldots,a_k$ of a finite $a$,
by the product formula we have
\[
 \frac{2}{[K:\BQ]}\sum_{i\ne j}\log^+\frac1{|a_i-a_j|}
 \le\sum_{i\ne j}h(a_i-a_j)
 \le k(k-1)(2h(a)+\log 2).
\]
Indeed, in a normal splitting field the sum on the left is the same
at all places above $v$. If $m$ conjugates lie in $\{g_\tau\ge T\}$,
their mutual distances are $O_\tau(e^{-T})$, so
\[
 m(m-1)(T-O_\tau(1))\le C_Kk(k-1)(1+h(a)).
\]
Large heights contribute at most $1/(1+h(a))$ to \eqref{eq:fixed-orbit}.
At bounded height it follows that $m/k\to0$ as $T,k\to\infty$.
For bounded $k$ use Northcott's theorem and the transcendence of $\tau$.

Choose integers $0=L_0<L_1<\cdots$ with nondecreasing gaps so that
the supremum in \eqref{eq:fixed-orbit} at $T=L_j$ is at most $2^{-j}$.
Let $G$ be linear between the points $(L_j,j)$ and put
\[
 r=\exp(-G(g_\tau)),\qquad r_n=\max\{r,e^{-n}\},\qquad u_n=\log r_n.
\]
Then $r_n\to r$ uniformly, $r(\tau)=0$, and
$G(y)\le1+\sum_{j\ge1}{\bf1}_{y\ge L_j}$ gives
\begin{equation}\label{eq:fixed-radius}
 \int -u_n\,d\rho_a\le 2(1+h(a)).
\end{equation}

On $\CO(1,3)$ take the product Weil metrics and replace the weight
at $v$ by
\[
 2\bigl(3\psi(s)+\log\max\{|x|,r_n(s)\}\bigr).
\]
Here $x,s$ are affine coordinates and we use the squared norm.
The slopes of $G$ lie in $[0,1]$ and decrease. Thus $\psi+u_n$ is a
maximum of functions $(1-b)\psi+b\log|s-\tau|+c$ with $0\le b\le1$,
so the weight is plurisubharmonic.
Add a fixed constant twist of normalized degree $3$ and denote the
result by $\bar B_n$. Since $\log\max\{|x|,r_n(s)\}\ge\psi(x)+u_n(s)$,
by \eqref{eq:fixed-radius} we have
\[
 h_{\bar B_n}(x,a)\ge h(x)+3h(a)+3
    +\frac{2}{[K:\BQ]}\int u_n\,d\rho_a
 \ge h(x)+h(a)+1 .
\]
Thus $\bar B_n$ is nef as in \hyperref[par:height-inequality]{\S\ref*{ss:nef-bundles-classes}}.

For each base change $p:U\to S$ of Definition~\ref{def:relative-nef-class}
let $q:\BP^1_x\times U\to U$ be the projection. We put
\[
 \langle\bar M,\bar A\rangle_U
   =\lim_{n\to\infty}\langle\bar M,\bar B_{n,U}\rangle_q .
\]
To see convergence, write $M=mH_x+q^*D$ with $H_x=\CO_{\BP^1_x}(1)$
by the projective bundle formula. For the Weil metric on $H_x$ the
pairing with $m\bar H_x+q^*\bar D$ is independent of $n$, since the
weights agree on $|x|=1$ and the fiber degree is one. The curvature
of $\bar B_n$ on the fiber at $s$ is Haar probability on $|x|=r_n(s)$.
Thus a change of weight $\varphi$ at a place above $v$ contributes
\[
 \int_0^{2\pi}\varphi\bigl(r_n(p(u))e^{i\theta},u\bigr)
                                  \frac{d\theta}{2\pi}.
\]
This converges uniformly on $U(\BC)$, and the metrics at all other
places are independent of $n$.

The limit commutes with base change and is normalized. It takes nef
bundles to nef bundles by \cite[Theorem~4.1.3]{YZ26} and closedness
under uniform limits, hence integrable bundles to integrable bundles.
Nonnegativity on effective bundles on arithmetic fibers passes to the
limit. Integration against probabilities contracts the sup norm, giving
continuity first on nef bundles and then on their differences.
Thus $\bar A$ is globally nef. At $s=\tau$ the circle means tend to
evaluation at $x=0$.

Let $h_0$ be the Fubini--Study metric on $\CO_{\BP^1_x}(1)$. For
$0<r<1$ put
\[
 \varphi_r(x)=\log\frac{|x|^2+r^2}{1+|x|^2},\qquad
 h_r=e^{-\varphi_r}h_0,\qquad \omega_i=c_1(\CO(1),h_i)\quad(i=0,r).
\]
The involution $x\mapsto r/x$ interchanges $\omega_0$ and $\omega_r$
and takes $\varphi_r$ to $2\log r-\varphi_r$. Thus $h_r$ is
semipositive and
\[
 \Phi_{\delta_0}(h_0,h_r)
 =\varphi_r(0)-\frac12\int_{\BP^1_x}\varphi_r(\omega_0+\omega_r)
 =\log r\longrightarrow-\infty .
\]
\end{example}

\end{document}